\documentclass[11pt,a4paper]{article}
\usepackage[T1]{fontenc}
\usepackage[utf8]{inputenc}
\usepackage{lmodern}
\ifdefined\pdfmapfile
  \pdfmapfile{=lm.map}
  \pdfmapfile{+symbols.map}
\fi
\usepackage[margin=28mm]{geometry}
\usepackage{xcolor}
\usepackage{amsmath,amssymb,amsthm,mathtools}
\usepackage{dsfont}
\usepackage{mathrsfs} 
\usepackage{bbm}
\usepackage{esint}
\usepackage{enumitem}
\usepackage{microtype}
\usepackage{mathrsfs}
\usepackage[hidelinks]{hyperref}
\hypersetup{
    colorlinks,
    linkcolor={red!50!black},
    citecolor={blue!50!black},
    urlcolor={blue!80!black},
}
\usepackage[nameinlink,noabbrev]{cleveref}
\hypersetup{
  pdftitle={Failure of finite-dimensional curvature-dimension bounds for arbitrary sub-Finsler Heisenberg groups},
  pdfsubject={Revised mathematical manuscript},
  pdfkeywords={Heisenberg group, sub-Finsler geometry, curvature-dimension, optimal transport}
}
\allowdisplaybreaks[2]
\numberwithin{equation}{section}
\newtheorem{theorem}{Theorem}[section]
\newtheorem{proposition}[theorem]{Proposition}
\newtheorem{lemma}[theorem]{Lemma}
\newtheorem{corollary}[theorem]{Corollary}
\theoremstyle{definition}
\newtheorem{definition}[theorem]{Definition}
\theoremstyle{remark}
\newtheorem{remark}[theorem]{Remark}
\newcommand{\R}{\mathbb R}
\newcommand{\N}{\mathbb N}
\newcommand{\di}{\mathsf d}
\newcommand{\m}{\mathfrak m}
\newcommand{\g}{\mathfrak g}
\newcommand{\Hh}{\mathbb H}
\newcommand{\Leb}{\mathcal L}
\newcommand{\Haus}{\mathcal H}
\newcommand{\CD}{\mathsf{CD}}
\newcommand{\Id}{\mathrm{Id}}
\newcommand{\dd}{\,\mathrm d}

\newcommand{\dis}{\mathcal D}
\newcommand{\Ent}{S}
\newcommand{\normdot}{{\|\!\cdot\!\|}}
\newcommand{\Ac}{\mathcal A}

\newcommand{\Prob}{\mathcal P}
\newcommand{\Adm}{\mathsf{Adm}}
\newcommand{\Opt}{\mathsf{Opt}}

\newcommand{\push}{\#}

\newcommand{\BVloc}{\BV_{\mathrm{loc}}}
\newcommand{\BV}{BV}
\newcommand{\upden}[1]{\Theta_{#1}^*[\m]}
\newcommand{\loden}[1]{\Theta^{#1}_{*}[\m]}
\DeclareMathOperator{\diver}{div}
\DeclareMathOperator{\tr}{tr}
\DeclareMathOperator{\supp}{supp}

\DeclareMathOperator{\rank}{rank}
\DeclareMathOperator{\im}{im}

\mathtoolsset{showonlyrefs}

\title{Sub-Finsler Carnot groups do not satisfy the curvature-dimension condition} 

\author{Mattia Magnabosco\thanks{
University of Notre Dame. E-mail:
\href{mailto:mmagnabo@nd.edu}{\texttt{mmagnabo@nd.edu}}.}
\ and Tommaso Rossi\thanks{Universit\`a degli Studi dell'Aquila. E-mail:
\href{mailto:tommaso.rossi1@univaq.it}{\texttt{tommaso.rossi1@univaq.it}}.}}

\date{\today}
\begin{document}
\maketitle
\begin{abstract}
We prove that the curvature-dimension condition $\CD(K,N)$ fails in every non-abelian sub-Finsler Carnot group endowed with a Haar measure, for any $K\in\R$ and $N\in(1,\infty)$.
The proof combines a quotient argument reducing the problem to $n$-Heisenberg groups with a new strategy establishing the failure of the $\CD(0,N)$ condition on these groups for arbitrary reference norms. 
As an application, under suitable density assumptions, we
characterize the rectifiability of $\CD(K,N)$ spaces in terms
of the almost everywhere uniqueness of their metric tangents.
\end{abstract}
\tableofcontents

\section{Introduction}
\label{sec:introduction}

The synthetic curvature-dimension condition $\CD(K,N)$ for metric measure spaces has been introduced in the early 2000s by Lott--Sturm--Villani \cite{sturm2006-1,sturm2006,lott--villani2009}.\ They observed that, in Riemannian manifolds, having a uniform lower bound $K\in\R$ on the Ricci curvature and an upper bound $N\in (1,\infty)$ on the dimension can be equivalently characterized by a $(K,N)$-convexity of a suitable entropy functional along geodesics in the Wasserstein space, see \cite{zbMATH01777215, MR2142879, sturm2006} (after \cite{McCannThesis,OttoVillani}). While the definition of Ricci tensor requires the smooth structure of a Riemannian manifold, entropy convexity can be formulated using the language of optimal transport, and relying solely upon a distance and a measure. Therefore, entropy convexity can be formulated in the setting of metric measure spaces and taken as a coherent definition of a curvature-dimension bound. An analogous consistency result in the Finsler setting was later established by Ohta \cite{NoCDOhta2009}, who proved that, on a complete smooth Finsler manifold the $\CD(K,N)$ condition is equivalent to a lower bound on the Ricci curvature.

The $\CD(K,N)$ condition is stable with respect to the (pointed) measured Gromov-Hausdorff convergence, therefore limits of smooth (Riemannian or Finsler) spaces with the same curvature-dimension bounds provide further examples of $\CD(K,N)$ spaces. For metric measure spaces for which no such approximation is known, however, determining whether the $\CD(K,N)$ condition holds remains challenging, and the available results in this direction are limited (see for instance \cite{MR3495420,MR4402722,MR5152404}). Investigating whether the $\CD(K,N)$ condition holds on other natural model metric measure spaces is therefore a fundamental and important problem.

Sub-Finsler Carnot groups are a natural class of spaces in which to study the validity of the $\CD(K,N)$ condition. They are connected and simply connected nilpotent Lie groups with a stratified Lie algebra, equipped with a reference norm on the first layer of the algebra. The group's left translations induce a left-invariant distribution endowed with a left-invariant norm, which allow to determine the length of horizontal curves, namely
curves tangent to the distribution. The sub-Finsler distance $\di_{SF}$ between any two points is then obtained by minimizing the lengths of horizontal curves joining them.
Sub-Finsler Carnot groups are characterized as the only locally compact geodesic spaces that are isometrically homogeneous and admit a nontrivial dilation \cite{NoCDLeDonneCharacterization2015}.
Moreover, they naturally arise as (unique) Gromov--Hausdorff tangents of metric spaces, as shown in \cite{NoCDLeDonneTangents2011}.

\medskip

Any abelian sub-Finsler Carnot group is a finite-dimensional normed vector space, and, calling $n$ its dimension, it satisfies the $\CD(0,n)$ condition when endowed with the Lebesgue measure $\Leb^n$, see \cite{Villani}. The main result of this paper shows instead that the $\CD(K,N)$ condition fails in any non-abelian sub-Finsler Carnot group, endowed with an Haar measure.

\begin{theorem}\label{thm:main}
       Let $(G,\di_{SF})$ be a non-abelian sub-Finsler Carnot group, endowed with an Haar measure $\m$. Then, the metric measure space $(G,\di_{SF},\m)$ does not satisfy the $\CD(K,N)$ condition for any $K\in\R$ and $N\in(1,\infty)$.
\end{theorem}

 The first result in the direction of Theorem~\ref{thm:main} was obtained by Juillet \cite{NoCDJuillet2009}, who proved the failure of the $\CD(K,N)$ condition for the Heisenberg groups $\Hh^n$ (see Section \ref{sec:prelim} for the definition) equipped with a sub-Riemannian distance. Here, a sub-Finsler structure is called sub-Riemannian when its reference norm is induced by an inner product.
As a consequence of a later paper by Juillet \cite{NoCDJuillet2021}, this result was extended to all non-abelian sub-Riemannian Carnot groups.
Further developments led to general result for complete sub-Riemannian manifolds that are not Riemannian at every point, see \cite{NoCDMagnaboscoRossiAlmost2023,NoCDRizziStefani2023,MR5124085}.

The genuinely sub-Finsler setting presents substantial additional difficulties, due to the potential lack of smoothness or strict convexity of the reference norm, which prevents to adapt the sub-Riemannian strategies. A previous paper by the authors \cite{NoCDMagnaboscoRossiSubFinsler2026} proves Theorem~\ref{thm:main} under the additional assumption on the reference norm to be strongly convex and analytic. A result for general reference norms was later obtained for the Heisenberg group $\Hh^1$, in a work by the authors in collaboration with Borza and Tashiro \cite{NoCDBMRT2024}. For related literature about the $\CD(K,N)$ condition and the related measure contraction property $\mathsf{MCP}(K,N)$ in sub-Riemannian and sub-Finsler setting, we refer the reader to \cite{juillet2010,MR3110060,MR3502622,MR3774461,MR3848070,NoCDAmbrosioStefani2020,MR4245620,panwei,Pan23,borzatashiro,MR4927105,MR5038044,NoCDMagnaboscoRossiTangents2026,albert2026measurecontractionpropertygrushin}.

\medskip

Theorem~\ref{thm:main} also yields a remarkable result on the rectifiability of $\CD(K,N)$ spaces, which is one of the main open problems in the $\CD$ theory.
Indeed, our theorem proves Conjecture~3.19 of
\cite{NoCDMMR2025}, and, combining it with Theorem~3.20 therein, allows to improve \cite[Thm.~1.1]{NoCDMMR2025} removing the dimensional restriction.

\begin{theorem}\label{cor:rectifiability}
Let $(X,\di,\m)$ be a $\CD(K,N)$ space, with $K\in\R$ and
$N\in(1,\infty)$, and suppose that there exists $n >0$ such that $0<\loden{n}(x)\leq \upden{n}(x)<\infty$, for $\m$-a.e.~$x\in X$ $($see \cite[Eq.~(7)]{NoCDMMR2025} for the definition of $\loden{n}$ and $\upden{n}$$)$. Then, the following are equivalent:
\begin{enumerate}[label=\textup{(\roman*)}]
\item $(X,\di)$ has a unique pointed Gromov--Hausdorff tangent,
up to isometry, at $\m$-a.e.~$x\in X$;
\item $n$ is an integer and $(X,\di,\m)$ is $(\m,n)$-rectifiable, meaning that it can be covered by countably many Lipschitz images of Borel subsets of $\R^n$, up to an $\m$-negligible set.
\end{enumerate}
\end{theorem}

\noindent The strategy developed in \cite{NoCDMMR2025}, which allows to prove Theorem~\ref{cor:rectifiability}, combines Le Donne's structural result for metric spaces with unique metric tangents \cite{NoCDLeDonneTangents2011} and Bate's characterization of rectifiability in terms of metric tangents \cite{NoCDBate2022}. Related to Theorem~\ref{cor:rectifiability}, we mention the recent paper by Li \cite{li2026measurecontractionpropertyrectifiability} on the rectifiability of non-collapsed $\mathsf{MCP}(K,N)$ spaces.

\paragraph{Strategy of the proof.}
The proof of Theorem~\ref{thm:main} relies on two main
ingredients.
The first is a quotient argument, developed in Section~\ref{sec:central-quotients}, which shows that the $\CD(0,N)$ condition passes from a sub-Finsler Carnot group, equipped with a Haar measure, to any of its quotients by a one-dimensional, central, dilation invariant subgroup, equipped with the induced sub-Finsler distance and a Haar measure (see Theorem~\ref{thm:central-quotient}).
Related quotient results for the $\CD(K,N)$ condition and for the measure contraction property $\mathsf{MCP}(K,N)$ were obtained in \cite{NoCDGGKMS2018,NoCDBorzaRizzi2025}.
Our proof develops a different construction to lift the marginal measures, relying on the properties of the quotient distance in sub-Finsler Carnot groups, and notably does not require any non-branching assumption.

Repeated applications of this quotient result show that, if a
non-abelian sub-Finsler Carnot group, equipped with a Haar measure, satisfies the $\CD(0,N)$ condition,
then some sub-Finsler Heisenberg group $\Hh^n$, equipped with a Haar measure, satisfies the $\CD(0,N)$ condition.
Since by homogeneity the $\CD(K,N)$ condition for some $K\in \R$ implies the $\CD(0,N)$ condition in every sub-Finsler Carnot group equipped with a Haar measure (see Remark~\ref{rmk:Homogeneity}), the proof reduces to establishing the following theorem, which is the second main ingredient.

\begin{theorem}\label{thm:main1}
Consider the $n$-Heisenberg group $\Hh^n$ endowed with any sub-Finsler distance $\di_{SF}$ and with a Haar measure $\m$. Then, the metric measure space $(\Hh^n,\di_{SF},\m)$ does not satisfy the $\CD(0,N)$ condition for any $N\in(1,\infty)$. 
\end{theorem}

The proof of Theorem~\ref{thm:main1} occupies the majority of the paper and contains the main technical difficulties.
It requires a completely new strategy, which exploits the specific structure of the Heisenberg groups and is fundamentally different from any of the approaches adopted in the literature mentioned above. 
Arguing by contradiction, we assume that $(\Hh^n,\di_{SF},\m)$ satisfies the $\CD(0,N)$ condition, and we introduce a sequence of changes of coordinates that incorporate suitable rescalings and transform the Wasserstein dynamical optimal transport problem in $(\Hh^n,\di_{SF})$ into a sequence of equivalent dynamical problems in a Euclidean space.
We then pass to a limit dynamical problem, and use the $\CD(0,N)$ condition to prove an entropy inequality for an optimal dynamical plan of this problem.
The changes of coordinates and the respective rescalings are chosen so that the limit dynamical problem can be studied explicitly. Hence, for the limit problem, we can construct marginal measures whose unique optimal dynamical plan violates the same entropy inequality, giving the desired contradiction.

\medskip

More specifically, in Section~\ref{sec:convex} we introduce the notion of blow-up system for a convex function $K:\R^{2n} \to \R$ (cf.~Definition \ref{def:blow-up-system}).
This consists of a point $p\in\R^{2n}$, an element $v$ of the subdifferential $\partial K(p)$, and two sequences of scales $(r_j)_{j\in \N}$ and $(\delta_j)_{j\in \N}$, with $r_j\to0$ as $j\to \infty$.
We say that such a blow-up system converges to $(K_\infty,\delta_\infty)$ if $\delta_j\to\delta_\infty$ and
\[
 \frac{K(p+r_j\eta)-K(p)-r_j\langle v,\eta\rangle}
      {r_j\delta_j}
 \xrightarrow{j\to\infty} K_\infty(\eta),
 \qquad\text{locally uniformly in }\eta\in\R^{2n}.
\]
In particular, the limit convex function $K_\infty$ provides an infinitesimal second-order information on $K$ around $p$. The main result of Section~\ref{sec:convex} (Proposition~\ref{prop:tangent}) shows the existence of a convergent blow-up system for the convex function $K=\|\cdot\|_*^2/2$, where $\|\cdot\|$ is any reference norm on $\R^{2n}$. Moreover, it proves that the limit convex function $K_\infty$ is either a nonnegative quadratic form or a non-affine convex function depending on a single linear coordinate.
The proof relies on a refined study of the distributional Hessian of $K$, which uses the theory of functions of bounded variation.

In Section~\ref{sec:action-tangent-transfer}, we associate to a convergent blow-up system for $K=\|\cdot\|_*^2/2$ a sequence of dynamical optimal transport problems on $\R^{2n+1}$. Each of these problems is equivalent, through a time-dependent change of coordinates, to the Wasserstein dynamical optimal transport problem on $(\Hh^n,\di_{SF})$, with the corresponding marginals.
This sequence converges to a limit dynamical problem, defined in terms of the limit convex function $K_\infty$ of the blow-up system.
The main result of Section~\ref{sec:action-tangent-transfer} (Proposition~\ref{prop:action-tangent-transfer}) shows that, if $(\Hh^n,\di_{SF},\m)$ satisfies the $\CD(0,N)$ condition, then for every pair of suitable marginals there exists an optimal dynamical plan for the limit dynamical problem for which the entropy convexity inequality holds. We stress that this procedure does not necessarily produce an optimal geodesic plan of $(\Hh^n,\di_{SF},\m)$, but nonetheless preserves the entropy convexity of the $\CD(0,N)$ condition.

Sections~\ref{kol:section} and \ref{sec:completion} are devoted to constructing two suitable marginals for the limit dynamical problem described above, for which the entropy convexity is falsified. More precisely, in Section~\ref{kol:section}, we study a model dynamical optimal transport problem in $\R^2$ and construct marginal measures admitting a unique optimal dynamical plan, which violates the entropy convexity inequality at the midpoint (cf.~Proposition~\ref{kol:obstruction}). We then extend this construction to higher dimensions by adding additional coordinates and choosing marginals for which these coordinates remain constant along the unique optimal plan.
In Section~\ref{sec:completion}, we relate these models to the limit dynamical problems of Section~\ref{sec:action-tangent-transfer} by constructing suitable time-dependent changes of coordinates.
These allow to transfer the failure of entropy convexity established in Section~\ref{kol:section} to the limit dynamical problem obtained in Section~\ref{sec:action-tangent-transfer}, providing the desired contradiction and concluding the proof of Theorem~\ref{thm:main1}.
Finally, Section~\ref{sec:central-quotients} develops the quotient argument described above and completes the proof of Theorem~\ref{thm:main}.

\paragraph{Use of artificial intelligence.}
Before using AI in this project, the authors had developed, over several years, the quotient argument and a proof of the failure of the $\CD(K,N)$ condition on $\Hh^n$ for strongly convex norms. These arguments were supplied to ChatGPT (primarily the GPT-6 Astra model), together with the question of extending the Heisenberg result to arbitrary norms.
The model produced a proof of this general case, which forms the basis of the argument presented in this paper.
ChatGPT was also used throughout the preparation of the manuscript to assist with its organization, drafting and revision. The authors checked all mathematical arguments, extensively revised and finalized the entire manuscript.
They take full responsibility for the content of the paper and the correctness of its results.

\paragraph{Acknowledgments.}
Much of this work was carried out while M.\,M.~was a Research Fellow at the University of Oxford, supported by the Royal Society through a Newton International Fellowship (award number: NIF$\backslash$R1$\backslash$231659). T.R.~is a member of the Istituto Nazionale di Alta Matematica (INdAM), Gruppo Nazionale per l’Analisi Matematica, la Probabilità e le loro Applicazioni (GNAMPA).  

During the preparation of this paper, we learned that S.~Borza has independently developed an argument for passing the $\CD(0,N)$ condition to quotients of sub-Finsler Carnot groups. 

\section{Preliminaries}\label{sec:prelim}

\paragraph{Optimal transport and the curvature-dimension condition $\CD(K,N)$.}

A metric measure space is a triple $(X,\di,\m)$ where $(X,\di)$ is a complete and separable metric space and $\m$ is a nonzero, locally finite Borel measure on $(X,\di)$. We denote by $C([0, 1], X)$ the space of continuous curves from $[0, 1]$ to $X$. For any $t \in [0, 1]$, we define the evaluation map $e_t \colon C([0, 1], X) \to X$ by setting $e_t(\gamma) := \gamma(t)$. A curve $\gamma\in C([0, 1], X)$ is a geodesic if 
\begin{equation}
    \di(\gamma(s), \gamma(t)) = |t-s| \cdot  \di(\gamma(0), \gamma(1)), \qquad \forall s,t\in[0,1],
\end{equation}
and we denote by $\operatorname{Geo}(X)$ the set of geodesics of $(X,\di)$. The metric space $(X,\di)$ is geodesic if every pair of points $x,y \in X$ can be connected with a curve $\gamma\in \operatorname{Geo}(X)$. 

We denote by $\Prob(X)$ the set of Borel probability measures on $(X,\di)$ and by $\Prob_2(X) \subset \Prob(X)$ the set of those having finite second moment. We endow $\Prob_2(X)$ with the Wasserstein distance: 
\begin{equation}
\label{eq:defW2}
    W_2(\mu_0, \mu_1) := \inf_{\pi \in \Adm(\mu_0,\mu_1)}  \left( \int \di^2(x, y) \dd \pi(x, y)\right)^{1/2},\qquad\forall\,\mu_0,\mu_1\in\mathcal P_2(X),
\end{equation}
where $\mathsf{Adm}(\mu_0, \mu_1)$ is the set of all the admissible transport plans between $\mu_0$ and $\mu_1$, namely all the measures in $\Prob(X\times X)$ having $\mu_0$ and $\mu_1$ as marginals. The infimum in \eqref{eq:defW2} is always attained and the measures in $\Adm(\mu_0, \mu_1)$ realizing the minimum are called optimal transport plans. We denote by $\Opt(\mu_0, \mu_1)$ the set of optimal transport plans between $\mu_0$ and $\mu_1$. The metric space $(\Prob_2(X),W_2)$ is itself complete and separable, moreover, if $(X,\di)$ is geodesic, then $(\Prob_2(X),W_2)$ is geodesic as well. Furthermore, every geodesic $(\mu_t)_{t\in [0,1]}$ in $(\Prob_2(X),W_2)$ can be represented with a measure $\eta \in \Prob(\operatorname{Geo}(X))$, meaning that $\mu_t = (e_t)_\# \eta$ for every $t\in[0,1]$. We call such a measure $\eta$ an optimal dynamical plan between $\mu_0$ and $\mu_1$. We refer the reader to \cite{ABSlectures} for more details.

For every dimensional parameter $N\in (1,\infty)$ we define the $N$-R\'enyi entropy functional relative to the reference measure $\m$ as  
\begin{equation}\label{eq:entropydef}
 \Ent_{N}(\cdot \,|\,\m): \Prob(X) \to [-\infty,0], \qquad \Ent_{N}(\mu\,|\,\m):=-\int_X\rho^{1-1/N'}\dd\m,
\end{equation}
where $\rho$ is the density of the absolutely continuous part of $\mu$ with respect to $\m$, i.e.~$\mu=\rho\m+\mu^{\mathrm s}$, with $\mu^{\mathrm s}\perp\m$. We sometimes omit the reference measure in the notation of the entropy, if there is no ambiguity.

For every choice of parameters $K \in \R$, $N\in (1,\infty)$ and $t\in [0,1]$, we introduce the respective distortion coefficients as

\begin{equation}\label{eq:tau}
    \tau_{K,N}^{(t)}(\theta):=t^{\frac{1}{N}}\left[\sigma_{K, N-1}^{(t)}(\theta)\right]^{1-\frac{1}{N}},\qquad\forall\,\theta\geq 0
\end{equation}
where
\begin{equation}
\sigma_{K,N}^{(t)}(\theta):= 
\begin{cases}

\displaystyle  +\infty & \textrm{if}\  N\pi^{2}\leq K\theta^{2}, \crcr
\displaystyle  \frac{\sin(t\theta\sqrt{K/N})}{\sin(\theta\sqrt{K/N})} & \textrm{if}\  0 < K\theta^{2} < N\pi^{2}, \crcr
t & \textrm{if}\ 
K =0,  \crcr
\displaystyle   \frac{\sinh(t\theta\sqrt{-K/N})}{\sinh(\theta\sqrt{-K/N})} & \textrm{if}\ K < 0.
\end{cases}
\end{equation}

\begin{definition}\label{def:CD}
Let $K\in \R$ and $N\in (1,\infty)$. A metric measure space $(X,\di,\m)$ is said to satisfy the $\CD(K,N)$ condition (or to be a $\CD(K,N)$ space) if for every pair of measures $\mu_0=\rho_0\m,\mu_1= \rho_1 \m \in \Prob_2(X)$, compactly supported and absolutely continuous with respect to $\m$, there exists a $W_2$-geodesic $(\mu_t)_{t\in [0,1]}$ connecting them and induced by $\eta \in \Prob(\operatorname{Geo}(X))$, such that $\mu_t =\rho_t \m \ll \m$ for every $t\in [0,1]$ and the following inequality holds for every $N'\geq N$ and every $t \in [0,1]$:
\begin{equation}\label{eq:CDcond}
    \Ent_{N'}(\mu_t\,|\,\m) \leq - \int_{
    X \times X} \Big[ \tau^{(1-t)}_{K,N'} \big(\di(x,y) \big) \rho_{0}(x)^{-\frac{1}{N'}} +    \tau^{(t)}_{K,N'} \big(\di(x,y) \big) \rho_{1}(y)^{-\frac{1}{N'}} \Big]    \dd\pi( x,y),
\end{equation}
where $\pi= (e_0,e_1)_\# \eta$.
\end{definition}

\noindent The definition of the $\CD(K,N)$ condition is classically formulated for pairs of absolutely continuous probability measures, without any requirement on their supports, see \cite{sturm2006}. Our definition is equivalent, see for example \cite{Magnabosco-Portinale-Rossi:2022b}. Since $\tau_{0,N'}^{(t)}\equiv t$ for every $N'\in (1,\infty)$ and every $t \in [0,1]$, when the parameter $K$ is zero, the inequality \eqref{eq:CDcond} becomes
\begin{equation}\label{eq:CDentropy}
 \Ent_{N'}(\mu_t\,|\,\m)
 \leq(1-t)\Ent_{N'}(\mu_0\,|\,\m)+t\Ent_{N'}(\mu_1\,|\,\m).
\end{equation}

\paragraph{Sub-Finsler Carnot groups.}
 
A Carnot group is a connected, simply connected Lie group $G$ whose Lie algebra $\mathfrak g$ admits a stratification 
\begin{equation}
\label{eq:stratification}
    \g = V_1 \oplus\ldots\oplus V_s, 
\end{equation} 
meaning that $V_1, \ldots , V_s\subset\g$ are subspaces in direct sum such that $V_{j+1} = [V_j , V_1]$ for $j=1,\dots, s-1$ and $[V_s , V_1] = \{0\}$. The number $s\in\N$ is called the step of the Carnot group $G$, and by definition we have $V_s\subset \mathfrak z(\mathfrak g)$, where $\mathfrak z(\mathfrak g)$ denotes the center of $\mathfrak g$.

The first layer $V_1$ induces a left-invariant distribution $\dis\subset TG$:
\begin{equation}
\label{eq:left-inv_distribution}
    \dis_g := (L_g)_*V_1,\qquad\forall\,g \in G,
\end{equation}
where $L_g:G\to G$ is the left multiplication by the element $g\in G$. Fixing a norm $\normdot$ on the vector space $V_1$, induces a norm on $\dis$ by left-translation. Indeed, if $V\in\dis_g$, then $V=(L_g)_*v$ for some $v\in V_1$, and we set
\begin{equation}
    \|V\|_g:= \|(L_g)^{-1}_*V\|=\|v\|. 
\end{equation}
The associated sub-Finsler distance is defined by length-minimization among horizontal curves. More precisely, we say that $\gamma:[0,1]\to G$ is horizontal if it is absolutely continuous (in coordinates) and $\dot\gamma(t)\in \dis_{\gamma(t)}$ for a.e.~$t\in[0,1]$. Given an admissible curve, its length is 
\begin{equation}
    \ell(\gamma):=\int_0^1\|\dot\gamma(t)\|_{\gamma(t)}\dd t.
\end{equation}
Then, for every $p,q\in G$, the sub-Finsler distance between $p$ and $q$ is
\begin{equation}
    \di_{SF}(p, q) := \inf\{ \ell(\gamma) : \gamma:[0,1]\to G,\text{ horizontal and such that } \gamma(0)=p, \gamma(1)=q\}.
\end{equation}
The metric space $(G,\di_{SF})$ is a sub-Finsler Carnot group, and it is proper and geodesic.

 Let $\tilde\delta_\lambda : \g \to \g$ be the dilation of factor $\lambda\in\R\setminus\{0\}$ associated with the stratification \eqref{eq:stratification}:
\begin{equation}
    \tilde\delta_{\lambda}v:=\lambda^iv,\qquad\forall\,v\in V_i,\,i=1,\ldots,s.
\end{equation} 
The dilation $\delta_\lambda : G \to G$ of the group of factor $\lambda$ is the only group automorphism whose differential
at the identity is $\tilde\delta_\lambda$.
The sub-Finsler distance $\di_{SF}$ is $1$-homogeneous under the action of dilations, meaning that
\begin{equation}
        \di_{SF}(\delta_\lambda(p),\delta_\lambda(q)) = |\lambda|\,\di_{SF}(p,q), \qquad\forall\,p,q \in G,\,\lambda\in\R\setminus\{0\}.       
\end{equation}

The topological dimension of $G$ is $n:=\sum_{i=1}^s \dim(V_i)$, while its homogeneous dimension is $Q:=\sum_{i=1}^s i\dim(V_i)$ and coincides with the Hausdorff dimension of $(G,\di_{SF})$. Moreover, the Hausdorff measure $\Haus^Q$ of $(G,\di_{SF})$ is a Haar measure on $G$. Furthermore, the exponential map $\exp_G:\mathfrak g\to G$ is a global diffeomorphism thus defines exponential coordinates and, in these coordinates, the Lebesgue measure $\Leb^n$ is also a Haar measure on $G$. In particular, any Haar measure on $G$, the Hausdorff measure $\Haus^Q$ and the Lebesgue measure $\Leb^n$ in exponential coordinates only differs by a multiplicative constant.

\begin{remark}\label{rmk:Homogeneity}
Let $(G,\di_{SF})$ be a sub-Finsler Carnot group having homogeneous dimension $Q$, and denote by $\Haus^Q$ its Hausdorff measure. If $(G,\di_{SF},\Haus^Q)$ satisfies the $\CD(K,N)$ condition for some $K\in\R$ and $N\in(1,\infty)$, then it also satisfies the $\CD(0,N)$ condition.
Indeed, for every $\lambda>0$, the Carnot dilation $\delta_\lambda$ satisfies
\[
 \di_{SF}(\delta_\lambda (g),\delta_\lambda (h))
 =\lambda\,\di_{SF}(g,h),
 \qquad
 (\delta_\lambda)_\#\Haus^Q=\lambda^{-Q}\Haus^Q.
\]
In particular, $\delta_\lambda$ is an isomorphism of metric measure spaces from $(G,\lambda\di_{SF},\lambda^Q \Haus^Q)$ to $(G,\di_{SF},\Haus^Q)$. From the scaling property of the curvature-dimension condition \cite[Prop.~1.4]{sturm2006}, we deduce that
\[
 (G,\di_{SF},\Haus^Q)\text{ satisfies }\CD(K/\lambda^2,N),
 \qquad\text{for every }\lambda>0.
\]
Letting $\lambda\to\infty$, the stability of the curvature-dimension condition gives that $(G,\di_{SF},\Haus^Q)$ satisfies the $\CD(0,N)$ condition.
\end{remark}

For more details on sub-Finsler Carnot groups, we refer the reader to \cite{LD25}. 

\paragraph{The $n$-Heisenberg group.}
Given any $n\geq1$, consider the Lie algebra $\mathfrak h^n$ having basis $\{X_1,\ldots,X_n,Y_1,\ldots,Y_n,Z\}$ and brackets determined by
\[
 [X_i,Y_j]=\delta_{ij}Z,
 \qquad
 [X_i,X_j]=[Y_i,Y_j]=0,
 \qquad
 [Z,X_i]=[Z,Y_j]=[Z,Z]=0,
\]
for $i,j=1,\dots,n$. Then, $\mathfrak h^n$ admits the stratification
\[
 \mathfrak h^n=V_1\oplus V_2,
 \qquad \text{where}\quad
 V_1:=\operatorname{span}\{X_1,\ldots,X_n,Y_1,\ldots,Y_n\},
 \quad
 V_2:=\R Z.
\]
The $n$-Heisenberg group $\Hh^n$ is the connected, simply
connected Lie group with Lie algebra $\mathfrak h^n$. In particular, it is a Carnot group of step $2$, its first layer $V_1$ has dimension $d:=2n$, its topological dimension is $D:=2n+1$ and its homogeneous dimension is $Q:=2n+2$. 

We will study $\Hh^n$ using its exponential coordinates
\[
 \exp_{\Hh^n}:\R^d\times\R\longrightarrow\Hh^n,
 \qquad
 ((a,b),z)\longmapsto
 \exp_{\Hh^n}\!\left(
 \sum_{i=1}^n(a_iX_i+b_iY_i)+zZ
 \right),
\]
identifying $\mathfrak h^n\cong \R^d\times\R$ via the given basis. In these coordinates, the dilations take the form $\delta_\lambda(x,z)
 =(\lambda x,\lambda^2 z)$ for $x\in \R^d$, $z\in \R$ and $\lambda\in\R\setminus\{0\}$.
For all $x=(a,b), y \in \R^d$, define 
\begin{equation}\label{eq:omegadef}
    J(x)=J((a,b)):=(-b,a),
 \qquad
 \omega(x,y):=\langle Jx,y\rangle.
\end{equation}
Then, denoting by $\cdot$ the group operation, the Baker--Campbell--Hausdorff formula gives
\begin{equation}\label{eq:grouplaw}
 (x,z)\cdot (y,w)
 =
 \left(x+y,z+w+\tfrac12\omega(x,y)\right).
\end{equation}
In particular, we have $\dis_{(x,z)}
 =\big\{(v,\tfrac12\omega(x,v)):v\in\R^d\big\}$ and therefore a curve $\gamma=(x,z)\in AC([0,1];\R^D)$ is horizontal if and only if
\begin{equation}\label{eq:horizontal}
 \dot z(t)=\tfrac12\omega(x(t),\dot x(t)),
 \qquad\text{for a.e.~}t\in[0,1].
\end{equation}

\section{Rescaling of the dual convex energy}
\label{sec:convex}

We prove that the dual energy of an arbitrary norm admits a sequence of rescalings with one of the two forms specified in Proposition~\ref{prop:tangent}. The proof uses the distributional Hessian of a convex function and the decomposition of the derivative of a $BV$ map.

\subsection{Setting and main result}

Fix $d:=2n\geq2$ and let $\|\cdot\|:\R^d\to [0,\infty)$ be a norm on $\R^d$. Denote by $\|\cdot\|_*$ its dual norm and set
\[
 L(v):=\frac12\|v\|^2,\qquad K(p):=\frac12\|p\|_*^2,
\]
for every $v,p\in\R^d$. Note that $K^*=L$. Recall that $J^T=-J$, $J^2=-\Id$, and $\omega(x,y)=\langle Jx,y\rangle$. Unless otherwise specified, in this section we only consider Euclidean balls. Given a convex function $K:\R^d\to\R$, we define its subdifferential at $p\in\R^d$ as the set
\begin{equation}
    \label{eq:subdifferential}
    \partial K(p) := \{v\in\R^d: K(\eta)\geq K(p) + \langle v,\eta-p\rangle,\ \forall\,\eta\in\R^d\}.
\end{equation}
This is a non-empty, convex set.

\begin{definition}\label{def:blow-up-system}
Let $K:\R^d\to\R$ be a convex function. A blow-up system for $K$ is a quadruple
\[
 (p,v,(r_j)_{j\in\N},(\delta_j)_{j\in\N}),
\]
where $p\in\R^d$, $v\in\partial K(p)$, and $r_j,\delta_j>0$ for every $j$, with $r_j\to0$ as $j\to \infty$. To a blow-up system, we associate the convex functions $K_j:\R^d\to \R$ defined by
\begin{equation}\label{eq:action-dual-normalization}
 K_j(\eta):= \frac{K(p+r_j\eta)-K(p)-r_j\langle v,\eta\rangle}      {r_j\delta_j},\qquad \forall\,\eta\in\R^d.
\end{equation}
We say that the system converges to $(K_\infty,\delta_\infty)$, where $K_\infty:\R^d\to\R$ and $\delta_\infty\geq0$, if $\delta_j\to\delta_\infty$ as $j\to\infty$ and
\begin{equation}\label{eq:Ktangent}
 \sup_{|\eta|\leq R}|K_j(\eta)-K_\infty(\eta)|\xrightarrow{j\to\infty}0,\qquad\text{for every }R>0.
\end{equation}
\end{definition}

Note that the functions $K_j$ are convex and nonnegative, with $K_j(0)=0$. For a convergent system, these properties also hold for $K_\infty$, since $K_j$ converges to $K$ locally uniformly on $\R^d$.

\begin{proposition}\label{prop:tangent}
There exists a convergent blow-up system $(p,v,(r_j),(\delta_j))$ for $K=\|\cdot\|_*^2/2$, with $r_j\to 0^+$, whose limit $(K_\infty,\delta_\infty)$ satisfies one of the following alternatives:
\begin{enumerate}[label=\textup{(\roman*)}]
\item $\delta_\infty=0$ and $K_\infty(\eta)=\tfrac12\langle B\eta,\eta\rangle$, where $B\in\R^{d\times d}$ such that $B=B^T\geq0$ and $BJv\ne0$;
\item $\delta_\infty\in\{0,1\}$ and $K_\infty(\eta)=\psi(\langle e,\eta\rangle)$, where $\psi:\R\to\R$ is convex and non-affine, and $e\in\R^d$, with $|e|=1$, is such that
\begin{equation}\label{eq:transverseb}
 b:=\omega(v,e)=\langle e,Jv\rangle\ne0.
\end{equation}
\end{enumerate}
\end{proposition}

The auxiliary results below apply to an arbitrary finite convex
function $K:\R^d\to\R$. We specify explicitly when we use the
additional assumption $K=\|\cdot\|_*^2/2$.

\subsection{Preliminaries on functions of bounded variations}

We recall some basic facts about functions of bounded variation in $\R^d$. We refer to \cite{AFP, EvansGariepy} for further details. 

\paragraph{Approximate limits, jump points and differentiability.}
Let $u\in L^1_{\mathrm{loc}}(\R^d;\R^m)$ and $p\in\R^d$. We say that $z\in\R^m$ is an approximate limit of $u$ at $p$ if 
\begin{equation}
\label{eq:approx_lim}
    \lim_{r\to 0^+} \fint_{B_r(p)} |u(q) - z|\dd q = 0.
\end{equation}
We denote by $S_u\subset\R^d$ the Borel set of points where $u$ does not admit an approximate limit. Define the precise representative of $u$ as the function $u^\star\in L^1_{\mathrm{loc}}(\R^d;\R^m)$ given by
\[
    u^\star(p) := \begin{cases}
        \displaystyle\lim_{r\to0^+}\fint_{B_r(p)} u(q)\dd q,&\text{if the limit exists},\\
        0,&\text{otherwise,}
    \end{cases}
\]
then, by Lebesgue differentiation theorem, $\Leb^d(S_u)=0$ and $u(p)=u^\star(p)$ for a.e.~$p\in\R^d\setminus S_u$. In such case, we say that $u$ is approximately continuous at $p$. Instead, we say that $p\in \R^d$ is an approximate jump point of $u$ if there exist $a,b\in\R^m$, $a\neq b$, and $\nu\in\mathbb S^{d-1}$ such that
\begin{equation}
\label{eq:jump_points}
    \lim_{r\to 0^+} \fint_{B^+_r(p,\nu)} |u(q) - a|\dd q = 0,\qquad \lim_{r\to 0^+} \fint_{B^-_r(p,\nu)} |u(q) - b|\dd q = 0,
\end{equation}
where $B^\pm_r(p,\nu):=\{q\in B_r(p): \pm\langle q-p,\nu\rangle> 0\}$. We denote by $J_u\subset S_u$ the Borel set of jump points of $u$. At a jump point $p\in J_u$, we also set $(u^+(p),u^-(p),\nu_u(p)):=(a,b,\nu)$, as (uniquely, up to permutation of $(a,b)$ and sign of $\nu$) defined by \eqref{eq:jump_points}. The latter assignment defines a Borel function on $J_u$. Finally, we say that $p\in\R^d$ is a point of approximate differentiability of $u$ if there is $L\in \R^{d\times m}$ such that
\[
    \lim_{r\to 0} \frac{|u(q)-u^\star(p)-L(q-p)|}{r}\dd q = 0.
\]
The (unique) matrix $L$ is the approximate differential of $u$ at $p$ and is denoted by $\nabla u(p)$. 

\paragraph{BV functions and their structure.} 
Let $u\in L^1(\R^d;\R^m)$. We say that $u$ is a function of locally bounded variation, and write $u\in\BVloc(\R^d;\R^m)$ if there exists a locally finite matrix-valued signed Radon measure $Du=(D_iu_j)$ such that
\[
     \int_{\R^d} u_j(p)\partial_i\varphi(p)\dd p = \int_{\R^d} \varphi \dd D_iu_j,
 \qquad \forall\, \varphi\in C_c^\infty(\R^d).
\]
In other terms, the distributional derivative of $u$ is represented by a locally finite measure. If $u\in \BVloc(\R^d;\R^m)$, then its total variation on a bounded measurable set $\Omega\subset\R^d$ is given by $|Du|(\Omega)$, where $|\cdot|$ is the Frobenius norm of a matrix. As a consequence of \cite[Lem.\ 3.76]{AFP}, $|Du|(B)=0$ for any Borel set $B\subset \R^d$ such that $\Haus^{d-1}(B)=0$. 
    
\begin{theorem}[{\cite[Thm.\ 3.78]{AFP}}] 
\label{thm:federer}
    Let $u\in \BVloc(\R^d;\R^m)$. Then, $S_u$ is $\Haus^{d-1}$-rectifiable and $\Haus^{d-1}(S_u\setminus J_u)=0$. In particular, $u$ has either an approximate limit or a jump $\Haus^{d-1}$-a.e.. 
\end{theorem}

The classical Radon-Nikod\'ym decomposition theorem states that there are two mutually singular locally finite matrix-valued Radon measures $D^au,D^su$ such that 
\[
    Du = D^au + D^su, \qquad D^au \ll \Leb^d,\ D^au\perp D^su. 
\]
We define the jump part and the Cantor part of $Du$ respectively as
\[
    D^ju:= D^su|_{J_u},\qquad D^cu:=D^su|_{\R^d\setminus S_u}.
\]
The latter definition is well-posed by Theorem~\ref{thm:federer}, which guarantees that $|D^su|(S_u\setminus J_u)=0$. Hence, we can further decompose the measure $Du$ into mutually singular measures:
\begin{equation}
\label{eq:bv_decomposition}
    Du = D^au + D^ju + D^cu.
\end{equation}
The structural properties of these measures are recalled below. 

\begin{theorem}[{\cite[Thm.\ 3.83, Prop.\ 3.92]{AFP}}]
\label{thm:structure_BV}
    Let $u\in \BVloc(\R^d;\R^m)$. Then, $u$ is approximately differentiable $\Leb^d$-a.e., and $D^au = \nabla u\Leb^d$. The jump part of $Du$ satisfies $D^ju=(u^+-u^-)\otimes\nu_u\Haus^{d-1}|_{J_u}$. The Cantor part of $Du$ has the property that 
    \[
        D^cu(E)=0,\qquad \forall\, E\subset \mathcal B(\R^d), \ E \text{ is $\sigma$-finite for }\Haus^{d-1}.
    \]
\end{theorem}

\paragraph{Polar decomposition and rank-one theorem.} 
Let $u\in \BVloc(\R^d;\R^m)$ and consider a polar decomposition of $Du$, i.e., 
\[
    Du = \varrho |Du|,
\]
where $\varrho: \R^d\to \R^{d\times m}$ is a matrix-valued, $|Du|$-locally integrable density. Since the measures in \eqref{eq:bv_decomposition} are mutually singular, it holds
\[
    Du = \varrho|D^au| + \varrho|D^ju| + \varrho|D^cu|. 
\]
By Theorem~\ref{thm:structure_BV}, $\varrho = \frac{\nabla u(p)}{|\nabla u(p)|} $ for $\Leb^d$-a.e.~$p\in\R^d$ such that $\nabla u(p)\neq 0$ and 
\begin{equation}
\label{eq:rank-one_jump_points}
    \varrho(p) = \frac{u^+(p)-u^-(p)}{|u^+(p)-u^-(p)|}\otimes \nu_u(p),\qquad \text{for $\Haus^{d-1}$-a.e.~}p\in J_u.
\end{equation}
Thus, $\varrho(p)$ has rank one for $|D^ju|$-a.e.~$p\in\R^d$. The next theorem is due to Alberti, see \cite{Alberti} or \cite{MV} for an elementary proof.

\begin{theorem}[{\cite[Thm.~3.94]{AFP}}]
\label{thm:rank-one}
    In the notation above, $\varrho$ has rank one $|D^cu|$-a.e., hence the density of $D^su$ with respect to $|D^su|$ has rank one at $|D^su|$-almost every point. 
\end{theorem}

\paragraph{Precise representative and derivative of a product.} Let $u\in \BVloc(\R^d;\R^m)$. We can refine the notion of precise representative of $u$, defining $u^\sharp:\R^d\to \R^m$ as 
    \[
        u^\sharp(p) := \begin{cases}
            u^\star(p), &\text{if } p\in \R^d\setminus J_u,\\[0.3em]
            \displaystyle \frac{u^+(p) +u^-(p)}2, & \text{if } p\in J_u.
        \end{cases} 
    \]
Then, by \cite[Cor.\ 3.80]{AFP}, letting $\{\vartheta_\varepsilon\}$ be a family of smooth mollifiers, $u\ast \vartheta_\varepsilon \to u^\sharp$, as $\varepsilon\to 0$, pointwise on $\R^d \setminus (S_u\setminus J_u)$.    
In particular, Theorem~\ref{thm:federer} says that $u*\vartheta_\varepsilon$ converges $\Haus^{d-1}$-a.e.~(and hence also $|Du|$-a.e.) to $u^\sharp$. 

In the case of scalar $BV$ functions, i.e., $m=1$, the precise representative can be used to describe the derivative of a product, see \cite[Ex.\ 3.97]{AFP}. More precisely, letting $f,g\in \BVloc(\R^d)$, it holds
\begin{equation}\label{eq:expanded-BV-product}
 D(fg)=f^\sharp Dg+g^\sharp Df,
\end{equation}
as measures on $\R^d$. Note that the definition is well-posed since $f^\sharp$ and $g^\sharp$ are defined $(|Df|+|Dg|)$-a.e..

\subsection{The gradient and Hessian of a convex function}

\paragraph{Subdifferential.} Let $K:\R^d\to\R$ be a convex function. Recall the definition of subdifferential \eqref{eq:subdifferential}. The function $K$ is differentiable at $p\in\R^d$ if and only if $\partial K(p)$ is a singleton, which is exactly $v=\nabla K(p)$. Since $K$ is locally Lipschitz, its subdifferential is a singleton $\Leb^d$-a.e.~and is locally bounded (with respect to the base point). 

\begin{lemma}\label{lem:convex-directional-limit}
For a fixed $p\in\R^d$ and for every $r>0$, define $h_r,h:\R^d\to\R$ by 
\[
    h_r(\eta):=\frac{K(p+r\eta)-K(p)}{r},\qquad h(\eta) := \max_{v\in\partial K(p)}\langle v,\eta\rangle.
\]
Then, $h_r\to h$ locally uniformly as $r\to 0^+$. In particular, $h$ is convex, continuous, and positively one-homogeneous, with $h(0)=0$.
\end{lemma}

\begin{proof}
Fix $\eta\in\R^d$. For $r>0$, if $v\in\partial K(p)$, then, choosing $q=p+r\eta$ in the definition of subdifferential, we get $K(p+r\eta)\geq K(p)+r\langle v,\eta\rangle$. Hence, we have
\[
    h_r(\eta)\geq\langle v,\eta\rangle,\qquad\forall\, v\in\partial K(p).
\]
Conversely, for every $r>0$, let $v_r\in\partial K(p+r\eta)$. By definition, 
\begin{equation}
\label{eq:def_subdiff_at_point}
    K(q) \geq K(p+r\eta) +\langle v_r,q-p-r\eta \rangle,\qquad\forall\,q\in\R^d.
\end{equation}
On the one hand, applying \eqref{eq:def_subdiff_at_point} at $q=p$ gives $K(p)\geq K(p+r\eta) -r\langle v_r,\eta\rangle $, or equivalently, $h_r(\eta)\leq\langle v_r,\eta\rangle$. On the other hand, if $v\in\R^d$ is a limit point of the family $\{v_r\}$ (which exists since $K$ is locally Lipschitz), \eqref{eq:def_subdiff_at_point} implies that $v\in\partial K(p)$. All in all, taking the limit as $r\to 0^+$, we deduce that $h_r(\eta)\to h(\eta)$, for every $\eta\in\R^d$, proving pointwise convergence. To show the local uniform convergence, fix a compact ball $B$ and observe that $h_r$ is Lipschitz on $B$, uniformly for every $r>0$ sufficiently small, thanks to the Lipschitz continuity of $K$ near $p$. Since the family $\{h_r\}$ is equi-Lipschitz on $B$ for small $r>0$, by Ascoli--Arzel\`a theorem, the pointwise convergence is uniform on $B$. Finally, the claimed properties of the function $h$ follows from its definition as the maximum of a family of linear functions. 
\end{proof}

For the next statement, recall that, for a convex function $K:\R^d\to\R$ we have $u:=\nabla K\in L^\infty_{\mathrm{loc}}(\R^d;\R^d)\cap \BVloc(\R^d;\R^d)$ by \cite[Thm.\ 6.8]{EvansGariepy}. In addition, the distributional derivative of $u$ is the distributional Hessian $Du=D^2K$ of $K$. The latter is a locally finite Radon measure taking values in the set of symmetric, positive semi-definite matrices. Moreover, the decomposition in mutually singular measures of \eqref{eq:bv_decomposition} holds for $Du$.

\begin{lemma}\label{lem:subdifferential}
At $|D^cu|$-a.e.~point $p\in\R^d$, $K$ is differentiable and $\nabla K(p)=u^\sharp(p)$. At $|D^ju|$-a.e.~jump point $p\in J_u$, it holds
\[
 \partial K(p)=[u^-(p),u^+(p)].
\]
\end{lemma}

\begin{proof}
Recall that $u$ has an approximate limit $D^cu$-a.e., by definition of Cantor part. Fix a point $p\in\R^d$ at which $u$ has an approximate limit $u_0\in\R^d$. By \eqref{eq:approx_lim}, for every $R>0$, it holds
\begin{equation}
\label{eq:approx_lim_applied}
    \lim_{r\to 0^+}\int_{B_R(0)}|u(p+r\eta)-u_0|\dd\eta = \lim_{r\to 0^+}\fint_{B_{Rr}(p)}|u(q)-u_0|\dd q =0.
\end{equation}
For the function $h_r$ defined in Lemma~\ref{lem:convex-directional-limit}, $\nabla h_r(\eta)=u(p+r\eta)$, for $\Leb^d$-a.e.~$\eta\in\R^d$. Thus, the distributional derivative of $h_r$ satisfies 
\[
    \langle \partial_ih_r,\varphi\rangle=-\int_{\R^d} h_r(\eta)\partial_i\varphi(\eta) \dd \eta=\int_{\R^d}u_i(p+r\eta)\varphi(\eta)\dd \eta,\qquad\forall\,\varphi\in C_c^\infty(\R^d).
\]
Since $h_r\to h$ locally uniformly as $r\to 0^+$, by Lemma~\ref{lem:convex-directional-limit}, and using \eqref{eq:approx_lim_applied}, we deduce that $\nabla h=u_0$ in the sense of distributions. Since $h(0)=0$ and $h$ is continuous, it must be
$h(\eta)=\langle u_0,\eta\rangle$. We can finally prove that $\nabla K(p) = u_0$. Indeed, let $\xi\in\R^d$, $\xi\neq 0$. Then, 
\[
    \frac{|K(p+\xi)-K(p)-\langle u_0,\xi\rangle|}{|\xi|} \leq \sup_{|\eta|\leq1} |h_{|\xi|}(\eta)-\langle u_0,\eta\rangle| \xrightarrow{\xi\to 0}0,
\]
by the local uniform convergence of Lemma~\ref{lem:convex-directional-limit}. Thus $K$ is differentiable at $p$ with gradient $u_0$. The conclusion now follows because the approximate limit of $u$ is exactly $u^\sharp$, $|D^cu|$-a.e.. Now, fix a jump point $p\in J_u$ with distinct $u^+,u^-\in\R^d$ and normal $\nu\in\mathbb S^{d-1}$ as in \eqref{eq:jump_points}. Then, reasoning as in the first part of the proof, replacing $B_R(0)$ by $B_R^\pm(0,\nu)$, we see that $\nabla h_r\to V$ in $L^1_{\mathrm{loc}}$, where
\[
 V(\eta)=
 \begin{cases}
 u^+,&\langle\eta,\nu\rangle>0,\\
 u^-,&\langle\eta,\nu\rangle<0.
 \end{cases}
\]
As before, this convergence implies that $\nabla h=V$ in the sense of distributions. Hence, 
\[
    h(\eta) =  \begin{cases}    
 h^+ +\langle u^+,\eta\rangle,&\langle\eta,\nu\rangle>0,\\
 h^- +\langle u^-,\eta\rangle,&\langle\eta,\nu\rangle<0,
 \end{cases}
\]
for some numbers $h^\pm\in\R$. Since $h(0)=0$ and $h$ is continuous, $h^\pm=0$ and $\langle u^+-u^-,w\rangle =0$, for every $w\in \nu^\perp$. In particular, this implies $u^+-u^-=c\nu$ for a constant $c\in\R$ which, by convexity on $\R\nu$, must be positive. It follows that
\[
 h(\eta)=
 \max\{\langle u^+,\eta\rangle,\langle u^-,\eta\rangle\},
\]
which is the support function of the segment $[u^-,u^+]$. By Lemma~\ref{lem:convex-directional-limit}, $h(\eta)=\max_{v\in \partial K(p)}\langle v,\eta\rangle$ is the support function of $\partial K(p)$. Since a non-empty convex set is uniquely determined by its support function, we conclude that $\partial K(p)=[u^-,u^+]$, as claimed.
\end{proof}

\paragraph{Distributional Hessian.} As before, given a convex function $K:\R^d\to\R$, let $u:=\nabla K\in L^\infty_{\mathrm{loc}}(\R^d;\R^d)\cap\BVloc(\R^d;\R^d)$ be its differential and let $Du$ be its distributional Hessian. Define the locally finite and non-negative Radon measure $\sigma:=\Delta K = \tr(Du)$.  

\begin{lemma}\label{lem:convex-hessian-measure}
Under the notations above, there is $P:\R^d\to\R^{d\times d}$ measurable such that 
\[
 Du=P\sigma,\qquad \text{with } P=P^T\geq0 \text{ and }\tr P=1,\, \text{for }\sigma\text{-almost every point}.
\]
In particular, we have
\begin{equation}
    \label{eq:estimates_sigma}
 d^{-1/2}\sigma\leq |Du|\leq\sigma.
\end{equation}
\end{lemma}


\begin{proof}
    Consider a polar decomposition of $Du=\varrho |Du|$, where $\varrho:\R^d\to \R^{d\times d}$ is measurable and takes values in the set of positive semi-definite symmetric matrices. Moreover, by construction, $|\varrho(p)|=1$ for $|Du|$-a.e.~$p\in\R^d$. Thus, as $\varrho(p)$ is symmetric and positive semi-definite, $|\varrho(p)|=1\leq \tr(\varrho(p))\leq \sqrt{d}$, for $|Du|$-a.e.~$p\in\R^d$. Now, taking the trace of the polar decomposition, we find that $\sigma = \tr(\varrho)|Du|$ and, by the estimates on the trace of $\varrho$, we deduce \eqref{eq:estimates_sigma}. Hence, we may define $P:\R^d\to \R^{d\times d}$ by
    \[
        P(p):= \frac{1}{\tr(\varrho(p))}\varrho(p),\qquad \text{for $|Du|$-a.e.~$p\in\R^d$ such that } \tr(\varrho(p))\neq 0.
    \]
    The function $P$ is measurable, takes values in the set of positive semi-definite symmetric matrices and has trace $1$, $\sigma$-a.e..
\end{proof}

Recall the decomposition in mutually singular measures \eqref{eq:bv_decomposition} for $Du$. By Lemma~\ref{lem:convex-hessian-measure}, the measure $\sigma=\tr(Du)$ admits an analogous decomposition, namely setting $\sigma^\kappa := \tr(D^\kappa u)=\tr(\varrho)|D^\kappa u|$ for $\kappa\in\{a,j,c\}$, then
\begin{equation}
\label{eq:decomposition_sigma}
    D^\kappa u = P\sigma^\kappa\qquad\text{and}\qquad \sigma = \sigma^a+\sigma^j+\sigma^c.
\end{equation}
By Theorem~\ref{thm:rank-one}, the density of $D^su$ with respect to $|D^su|$ has rank one at $|D^su|$-almost every point. Consequently, denoting by $\sigma^s=\sigma^j+\sigma^c$, $P(p)$ is a symmetric, positive semi-definite matrix with $\tr(P(p))=1$ and $\operatorname{rk}(P(p))=1$, for $\sigma^s$-a.e.~$p\in \R^d$. This implies that, for $\sigma^s$-a.e.~$p\in\R^d$, there is a unit vector $e\in\R^d$ such that
\begin{equation}\label{eq:singular-polar}
 P(p)=e\otimes e.
\end{equation}
Moreover, by \eqref{eq:rank-one_jump_points} and the definition of $P$, at $\sigma^j$-a.e.~$p\in J_u$, 
\[
    e := \frac{u^+(p)-u^-(p)}{|u^+(p)-u^-(p)|}.
\]
Using the previous result and \eqref{eq:singular-polar}, we can refine Lemma~\ref{lem:subdifferential} and give a more precise description of the Cantor part of the Hessian of $K$. 

\begin{corollary}\label{cor:description_cantor_part}
At $\sigma^c$-almost every point $p\in\R^d$, $K$ is differentiable,
$\nabla K(p)=u^\sharp(p)$, and $D^cu(p) = P(p) \sigma^c =(e\otimes e)\sigma^c$ for
a unit vector $e\in\R^d$. At almost every such point,
\begin{equation}\label{eq:polar_differentiation}
\lim_{r\to 0^+}\frac1{\sigma(B_r(p))}
 \int_{B_r(p)}|P(q)-P(p)|\dd\sigma(q)=0
\end{equation}
and
\begin{equation}\label{eq:cantordensities}
    \lim_{r\to0^+}\frac{\sigma(B_r(p))}{r^d}=\infty, \qquad \lim_{r\to0^+}\frac{\sigma(B_r(p))}{r^{d-1}}=0.
\end{equation}
\end{corollary}

\begin{proof}
Since $\sigma^c$ and $|D^cu|$ share the same negligible sets by \eqref{eq:estimates_sigma}, Lemma~\ref{lem:subdifferential} gives the differentiability at $\sigma^c$-a.e.~point, as well as the value of
the gradient. Then, \eqref{eq:singular-polar} ensures that $P(p)=e\otimes e$, $\sigma^c$-a.e.. Now, $P$ is the Radon-Nikod\'ym derivative of $Du$ with respect to $\sigma$, hence it is locally $\sigma$-integrable. Hence, \eqref{eq:polar_differentiation} is a consequence of the Lebesgue differentiation theorem applied to $P$. In order to prove \eqref{eq:cantordensities}, recall that, by \cite[Prop.\ 3.92]{AFP}, $D^cu$ is concentrated on the set 
\[
    C_u := \bigg\{p\in\R^d: \exists\lim_{r\to 0^+} \frac{|Du|(B_r(p))}{r^d}=\infty\text{ and }\liminf_{r\to0^+}\frac{|Du|(B_r(p))}{r^{d-1}}=0\bigg\}.
\]
Since $\sigma$ and $|Du|$ are mutually absolutely continuous, equivalently, $\sigma^c$ is concentrated on 
\[
    C_\sigma := \left\{p\in\R^d: \exists\lim_{r\to 0^+} \frac{\sigma(B_r(p))}{r^d}=\infty\text{ and }\liminf_{r\to0^+}\frac{\sigma(B_r(p))}{r^{d-1}}=0\right\}.
\]
This immediately proves the first limit in \eqref{eq:cantordensities}. For the second limit, let $k,R\in\N$ and define
\[
 E_{k,R}:=
 \left\{p\in B_R(0):
   \limsup_{r\to 0^+}\frac{\sigma(B_r(p))}{r^{d-1}}>\frac1k\right\}.
\]
These are Borel sets and, by a standard covering argument, they have finite $\Haus^{d-1}$-measure. 
Thus, the sets $E_{k,R}$ are $\sigma$-finite for $\Haus^{d-1}$. By Theorem~\ref{thm:structure_BV}, they have zero
$\sigma^c$-measure. This proves the second limit in
\eqref{eq:cantordensities}. 
\end{proof}

We conclude this section by giving a lemma which says that the $L^\infty$ norm of a convex function $K$ on a ball is controlled by the mass of its distributional Laplacian on a larger ball. Recall the notation $\sigma:=\tr(Du)=\tr(D^2K)$. 

\begin{lemma}\label{lem:convexbound}
There is a constant $C_d>0$ such that, for every $R>0$ and every convex function $K:\R^d\to\R$ with $K\geq 0$ and $K(0)=0$, it holds
\begin{equation}\label{eq:convexbound}
 \sup_{p\in B_R(0)}K(p)\leq C_dR^{2-d}\sigma(B_{2R}(0)).
\end{equation}
\end{lemma}

\begin{proof}
Define the function $A:(0,2R)\to \R$ by 
\[
    A(r):= \int_{\mathbb S^{d-1}} K(r\theta)\dd\theta,
\]
where $\dd\theta$ is the surface measure on the unit sphere. Since $K$ is locally Lipschitz, the same is true for $A$. By convexity of the function $r\mapsto K(r\theta)$, for each $\theta\in\mathbb S^{d-1}$, we get
\[
 0=K(0)\geq K(r\theta)-r\,\partial_rK(r\theta),
\]
for almost every $(r,\theta)$. Consequently, integrating the above inequality, $A(r)\leq rA'(r)$ for almost every $r\in(0,2R)$. We claim that, for a.e.~$r\in (0,2R)$, 
\begin{equation}\label{eq:claim_Aprime}
 r^{d-1}A'(r)=\sigma(B_r).
\end{equation}
Indeed, let $\{\vartheta_\varepsilon\}$ be a family of smooth mollifiers. Then, by the divergence theorem applied to $K_\varepsilon:=K\ast\vartheta_\varepsilon$, we obtain 
\[
    \int_{\mathbb S^{d-1}} \partial_rK_\varepsilon(r\theta) \dd \theta 
    = r^{d-1}\int_{\partial B_r(0)} \langle\nabla K_\varepsilon(\theta),\partial_r\rangle \dd \theta = r^{d-1}\int_{B_r(0)} \Delta K_\varepsilon(p) \dd p.
\]
We pass to the limit as $\varepsilon\to0$, in the above identity. Since $\nabla K_\varepsilon\to\nabla K$ locally in $L^1$, then 
\[
    \int_{\mathbb S^{d-1}} \partial_rK_\varepsilon(r\theta) \dd \theta \xrightarrow{\varepsilon\to 0} A'(r),\qquad\text{for a.e.~}r\in(0,2R).
\]
Moreover, $\Delta K_\varepsilon$ converges locally weakly to
$\Delta K$, as measures, so that $\Delta K_\varepsilon(B_r(0))\to \sigma(B_r(0))$ as $\varepsilon\to 0$ whenever
$\sigma(\partial B_r(0))=0$, which holds for a.e.~$r\in(0,2R)$. This finally proves \eqref{eq:claim_Aprime}. We can now prove \eqref{eq:convexbound}. We choose a radius $r\in(3R/2,2R)$ for which $A(r)\leq rA'(r)$ and \eqref{eq:claim_Aprime} holds. Then,
\[
    A(r)\leq rA'(r) = r^{2-d}\sigma(B_r(0)) \leq C_dR^{2-d}\sigma(B_{2R}(0)).
\]
For $0\leq s\leq r$, for each $\theta\in\mathbb S^{d-1}$, convexity along the radius, gives $rK(s\theta)\leq sK(r\theta)$. Thus,
\[
 \int_{B_r(0)}K(q)\dd q = \int_0^r\int_{\mathbb S^{d-1}}K(s\theta)s^{d-1}\dd \theta \dd s 
 \leq \frac1r\int_0^r s^d\dd s\,A(r)
 =\frac{r^nA(r)}{d+1}
 \leq C_dR^2\sigma(B_{2R}(0)).
\]
If $p\in B_R(0)$, then $B_{R/2}(p)\subset B_r(0)$. Jensen's
inequality and $K\geq0$ give
\begin{align*}
    K(p) &= K\left(\fint_{B_{R/2}(p)} q\dd q\right) \leq \fint_{B_{R/2}(p)} K(q)\dd q \leq C_dR^{-d}\int_{B_r(0)}K(q)\dd q.
\end{align*}
The last two estimates prove \eqref{eq:convexbound}.
\end{proof}

\subsection{Construction of a convergent blow-up system}

Let $K:\R^d\to\R$ be a convex function, $u:=\nabla K\in \BVloc(\R^n;\R^n)$ and $\sigma=\tr(Du)=\tr(D^2K)$ be the trace of the distributional Hessian of $K$. Recall that $\sigma$ admits the decomposition in mutually singular measures
\[
    \sigma = \sigma^a + \sigma^j + \sigma^c.
\]
By construction, these measures are concentrated on mutually disjoint sets. For each of these, we show how can we build a convergent blow-up system for $K$, in the sense of Definition~\ref{def:blow-up-system}, whose base point belongs to that set.

\paragraph{A blow-up system for the absolutely continuous part}

\begin{lemma}\label{lem:ac_tangent}
    For $\sigma^a$-a.e.~$p\in\R^d$, there exists a blow-up system $(p,v,(r_j),(\delta_j))$ for $K$, with $v=\nabla K(p)$ and $\delta_j=r_j$, converging to $(K_\infty,\delta_\infty)$, where $\delta_\infty:=0$ and
    \[
        K_\infty(\eta) := \frac12\langle H(p)\eta,\eta\rangle,\qquad\forall\,\eta\in\R^d,
    \]
    where $H\in L^1_{\mathrm{loc}}(\R^d;\R^{d\times d})$ such that $D^au=H(p)\Leb^d$.
\end{lemma}

\begin{proof}
For $\Leb^d$-a.e.~$p\in\R^d$, Alexandrov's theorem gives a second-order expansion of $K$, whose quadratic coefficient is given by $H(p)$, namely 
\begin{equation}
\label{eq:alex}
    K(q)=K(p)+\langle \nabla K(p),q-p\rangle+\frac12\langle H(p)q-p,q-p\rangle+\mathcal R_p(q-p), \qquad\text{as }q\to p,
\end{equation}
where $\mathcal R_p$ is a remainder term such that $|\eta|^{-2}\mathcal |R_p(\eta)|\to 0$ as $\eta\to 0$. Let $p\in\R^d$ be a point for which \eqref{eq:alex} holds and set $v:=\nabla K(p)$. Choose any $r_j\to0^+$ with $r_j\leq1$ and set $\delta_j:=r_j$. Then, $\delta_j\to 0$ and substituting $q=p+r_j\eta$ into \eqref{eq:alex}, we obtain 
\[
    K(p+r_j\eta)=K(p)+r_j\langle v,\eta\rangle+\tfrac12r_j^2\langle H(p) \eta,\eta\rangle+ \mathcal R_p(r_j\eta).
\]
Rearranging the terms in the above expression, we find, for every fixed $R>0$,
\[
    \sup_{|\eta|\leq R} \left|K_j(\eta)-\frac12\langle H(p)\eta,\eta\rangle\right|\leq R^2\sup_{0<|\eta|\leq Rr_j}\frac{|\mathcal R_p(\eta)|}{|\eta|^2}  \xrightarrow{j\to\infty}0.
\]
Hence, for $\Leb^d$-a.e.~$p\in\R^d$, the blow-up system $(p,\nabla K(p),(r_j),(r_j))$ converges to $(K_\infty,\delta_\infty)$. Since $\sigma^a\ll\Leb^d$, this concludes the proof.
\end{proof}

\paragraph{A blow-up system for the jump part}

\begin{lemma}\label{lem:jump_tangent}
For $\sigma^j$-a.e.~$p\in\R^d$, there exists a blow-up system $(p,v,(r_j),(\delta_j))$ for $K$, with $v=u^\sharp(p)$, $r_j\to 0^+$ arbitrary and $\delta_j=1$, for every $j\in\N$, converging to $(K_\infty,\delta_\infty)$, where $\delta_\infty:=1$ and 
\[
 K_\infty(\eta):=\psi(\langle e,\eta\rangle),\qquad\forall\,\eta\in\R^d,
\]
for a unit vector $e\in\R^d$ and a function $\psi:\R\to\R$ convex, non-affine, with $\psi\geq 0$ and $\psi(0)=0$.
\end{lemma}

\begin{proof}
By Lemma~\ref{lem:convex-hessian-measure}, $D^ju=P\sigma^j$ and $\sigma^j$ and $|D^ju|$ are mutually absolutely continuous, hence $\sigma^j$ is concentrated on $J_u$. By Lemma~\ref{lem:subdifferential}, at $\sigma^j$-a.e.~$p\in\R^d$, $\partial K(p)=[u^-(p),u^+(p)]$. In addition, by \eqref{eq:singular-polar}, $P(p)=e(p)\otimes e(p)$, with 
\[
    e(p)=\frac{u^+(p)-u^-(p)}{|u^+(p)-u^-(p)|},\qquad\text{for }\sigma^j\text{-a.e.~}p\in\R^d.
\]
Choose $p\in \R^d$ where the latter claims hold. Then, set 
\[
    v:=\frac{u^-(p)+u^+(p)}2\in\partial K(p).
\]
Now fix any sequence $r_j\to 0^+$, set $\delta_j:=1$, for all $j\in\N$, and consider the blow-up system $(p,v,(r_j),(\delta_j))$ for $K$. By Lemma~\ref{lem:convex-directional-limit}, it holds 
\begin{equation}
    \label{eq:limit_aux}
    h_r(\eta)=\frac{K(p+r\eta)-K(p)}{r} \xrightarrow{r\to 0^+} \max_{v\in\partial K(p)}\langle v,\eta\rangle =\max\{\langle u^+(p),\eta\rangle,\langle u^-(p),\eta\rangle\}
\end{equation}
locally uniformly with respect to $\eta\in\R^d$. Thus, the functions $K_j$ associated with the blow-up system satisfy
\[
   0\leq K_j(\eta)=\frac{K(p+r_j\eta)-K(p)}{r_j}  - \langle v,\eta\rangle = h_{r_j}(\eta)  - \frac12\left(\langle u^+(p),\eta\rangle+\langle u^-(p),\eta\rangle\right).
\]
Therefore, by \eqref{eq:limit_aux}, setting $\psi(t):=\frac12|u^+(p)-u^-(p)|\cdot|t|$, we find that
\[
    K_j(\eta) \xrightarrow{j\to\infty} \max\{\langle u^+(p)-v,\eta\rangle,\langle u^-(p)-v,\eta\rangle\} = \psi(\langle e(p),\eta\rangle), 
\]
and the convergence is locally uniform on $\R^d$. Since $p\in J_u$ is a jump point of $u$, $u^+(p)\neq u^-(p)$, so that $\psi$ is nonzero. By construction, $\psi$ is convex, non-affine, nonnegative and with $\psi(0)$. 
\end{proof}

\paragraph{A blow-up system for the Cantor part}

\begin{lemma}\label{lem:cantor_tangent}
For $\sigma^c$-a.e.~$p\in\R^d$, there exists a convergent blow-up system $(p,v,(r_j),(\delta_j))$ for $K$, where $v=\nabla K(p)$, $r_j\to 0^+$ is such that, setting
\begin{equation}\label{eq:cantorscale}
 \delta_j:=\frac{\sigma(B_{r_j}(p))}{r_j^{d-1}},
\end{equation}
one has $\delta_j>0$ and, as $j\to\infty$, $\delta_j\to0^+$ and $\delta_j/r_j\to\infty$. The limit of the blow-up system is $(K_\infty,\delta_\infty)$, where $\delta_\infty:=0$ and 
\begin{equation}\label{eq:cantorblowup}
 K_\infty(\eta):=\psi(\langle e,\eta\rangle),\qquad\forall\,\eta\in\R^d,
\end{equation}
for a unit vector $e\in\R^d$ and a function $\psi:\R\to\R$ convex, non-affine, with $\psi\geq 0$ and $\psi(0)=0$.
\end{lemma}

\begin{proof}
By Lemma~\ref{lem:convex-hessian-measure}, $D^cu = P\sigma^c$, with $P$ symmetric, positive semi-definite and with trace $1$, $\sigma$-a.e.. Choose $p\in\R^d$ satisfying the conclusions of Corollary~\ref{cor:description_cantor_part}. Then, $K$ is differentiable at $p$, with $\nabla K(p)=u^\sharp(p)$, and $D^cu(p)=P(p)\sigma^c=(e\otimes e)\sigma^c$ for a unit vector $e\in\R^d$. Moreover, the limits in \eqref{eq:cantordensities} hold. We claim that there exists a sequence $r_j\to 0^+$ such that, for every fixed $R\geq1$ and all sufficiently large $j$,
\begin{equation}\label{eq:fake_doubling}
 \frac{\sigma(B_{Rr_j}(p))}{\sigma(B_{r_j}(p))}\leq2R^{d+1}.
\end{equation}
For $0<r\leq1$, set $q(r):=r^{-d-1}\sigma(B_r(p))$. By \eqref{eq:cantordensities}, $q(r)\to\infty$ as $r\to 0^+$. Thus, given a sequence $\varepsilon_j\to0^+$ with $0<\varepsilon_j\leq1$, we find $r_j\in[\varepsilon_j,1]$ satisfying
\[
 q(r_j)\geq\frac12\sup_{\varepsilon_j\leq r\leq1}q(r).
\]
The supremum is finite for each $j$ and diverges as $j\to\infty$. Hence, since $q$ is locally bounded on $(0,1]$, $r_j\to0^+$. Fix $R\geq1$. For all sufficiently large $j$, $Rr_j\in[\varepsilon_j,1]$, so that $q(Rr_j)\leq2q(r_j)$, which is exactly \eqref{eq:fake_doubling}. 

Fix a sequence $r_j\to0^+$ satisfying \eqref{eq:fake_doubling} and define $\delta_j$ by \eqref{eq:cantorscale}. By \eqref{eq:cantordensities}, we get
\[
 \delta_j\xrightarrow{j\to\infty}0,\qquad \frac{\delta_j}{r_j}=\frac{\sigma(B_{r_j}(p))}{r_j^d}\xrightarrow{j\to\infty}\infty.
\]
Observe that $\delta_j>0$ for every $j$. With these data, we can define the blow-up system $(p,\nabla K(p),(r_j),(\delta_j))$ for $K$, and we already know that $\delta_j\to 0=:\delta_\infty$. We study the functions $K_j$ associated with the blow-up system, as defined in \eqref{eq:action-dual-normalization}. Firstly, setting $T_j(q):=r_j^{-1}(q-p)$, the distributional Hessian of $K_j$ satisfies
\begin{equation}\label{eq:rescaledhessian}
 D^2K_j=\frac{(T_j)_\push (Du)}{\sigma(B_{r_j}(p))}, \qquad \Delta K_j=\frac{(T_j)_\push\sigma}{\sigma(B_{r_j}(p))}.
\end{equation}
Indeed, given $\varphi\in C_c^\infty(\R^d)$, for the $(a,b)$ of $D^2K_j$, performing the change of variable $\eta=T_j(q)$, 
\begin{align*}
    \int_{\R^d} K_j(\eta)\partial_a\partial_b\varphi(\eta)\dd\eta &= \int_{\R^d} \frac{K(p+r_j\eta)-K(p)-r_j\langle v,\eta\rangle}{r_j\delta_j} \partial_a\partial_b\varphi(\eta)\dd\eta\\
    &= \frac{1}{r_j\delta_j}\int_{\R^d} K(p+r_j\eta) \partial_a\partial_b\varphi(\eta)\dd\eta = \frac{1}{r_j^{d+1}\delta_j}\int_{\R^d} K(q) \partial_a\partial_b\varphi(T_j(q))\dd q \\
    &= \frac{1}{r_j^{d-1}\delta_j}\int_{\R^d} K(q) \partial_a\partial_b(\varphi \circ T_j)(q)\dd q =  \frac1{r_j^{d-1}\delta_j}
        \int\varphi(T_j(q))\dd D_au_b(q).
\end{align*}
This verifies the first identity of \eqref{eq:rescaledhessian}, since $r_j^{d-1}\delta_j=\sigma(B_{r_j}(p))$, by construction. Taking traces gives the second identity. Secondly, for each fixed $R\geq1$, \eqref{eq:fake_doubling}, together with the second identity of \eqref{eq:rescaledhessian}, gives 
\[
    \Delta K_j(B_{2R}(0)) = \frac{\sigma(B_{2Rr_j}(p))}{\sigma(B_{r_j}(p))}\leq 2(2R)^{d+1}.
\]
Hence, by Lemma~\ref{lem:convexbound} applied to $K_j$, for all sufficiently large $j\in\N$, we obtain
\[
 \sup_{B_R(0)}K_j\leq  C_dR^{2-d}\Delta K_j(B_{2R}(0)) \leq  C_d R^3,
\]
meaning that $\{K_j\}$ is equi-bounded on $B_R(0)$. Additionally, for every $\eta\in B_R(0)$, $w\in \mathbb S^{d-1}$, and $a\in\partial K_j(p)$, it holds
\[
 \pm R\langle a,w\rangle \leq K_j(\eta\pm Rw)-K_j(\eta)
 \leq\sup_{B_{2R}(0)}K_j.
\]
Thus $|a|\leq R^{-1}\sup_{B_{2R}(0)}K_j$. This uniform bound implies that $\{K_j\}$ is also equi-Lipschitz on $B_R(0)$. Therefore, we may apply Ascoli--Arzel\`a theorem and a diagonal argument to prove the existence of a function $K_\infty:\R^d\to\R$ such that $K_j\to K_\infty$, as $j\to\infty$, uniformly on $B_R(0)$ for each fixed $R\geq 1$. By the analogous properties of $K_j$, the limit $K_\infty$ is convex, nonnegative, and $K_\infty(0)=0$. Finally, we must characterize $K_\infty$ as in \eqref{eq:cantorblowup}. Define $\nu:=\Delta K_\infty$. Since $K_j\to K_\infty$ locally uniformly on $\R^d$, $D^2K_j\to D^2K_\infty$ in the sense of distributions. Consequently, given $\zeta\in C_c^\infty(B_2)$ such that $\zeta\geq0$ and $\zeta=1$ on $\overline B_1$, it holds
\[
   \int\zeta\dd\nu =\lim_{j\to \infty}\int\zeta\dd\Delta K_j\geq1, 
\]
since, by \eqref{eq:rescaledhessian}, $\Delta K_j(B_1)=1$. Thus, $\nu\neq 0$. At the chosen point $p\in\R^d$, recall that $P(p)=e\otimes e$. Then, by \eqref{eq:rescaledhessian} and Lemma~\ref{lem:convex-hessian-measure}, for each fixed $R\geq1$, 
\begin{align*}
    |D^2K_j-(e\otimes e)\Delta K_j|(B_R(0)) &= 
 \frac1{\sigma(B_{r_j}(p))}\int_{B_{Rr_j}(p)}|P(q)-P(p)|\dd\sigma(q)\\
 &= \frac{\sigma(B_{Rr_j}(p))}{\sigma(B_{r_j}(p))} \frac1{\sigma(B_{Rr_j}(p))}\int_{B_{Rr_j}(p)}|P(q)-P(p)|\dd\sigma(q)\\
 &\leq 2R^{d+1}\frac1{\sigma(B_{Rr_j}(p))}\int_{B_{Rr_j}(p)}|P(q)-P(p)|\dd\sigma(q),
\end{align*}
having used \eqref{eq:fake_doubling}. By \eqref{eq:polar_differentiation}, the latter total variation tends to zero, as $j\to\infty$. Passing to the local weak limits gives
\[
    D^2K_\infty=(e\otimes e)\nu,\qquad \nu\ne0.
\]
Lemma~\ref{lem:convex-one-coordinate}, proved below, now gives $K_\infty(\eta)=\psi(\langle e,\eta\rangle)$ with $\psi$ convex, non-affine, nonnegative and with $\psi(0)=0$, as claimed. 
\end{proof}

\begin{lemma}\label{lem:convex-one-coordinate}
Let $K:\R^d\to\R$ be convex, and nonnegative, with $K(0)=0$. Assume there exist a unit vector $e\in\R^d$ that $|e|=1$ and a nonzero nonnegative Radon measure $\nu$ such that $D^2K=(e\otimes e)\nu$. Then,
\[
 K(\eta)=\psi(\langle e,\eta\rangle),\qquad\forall\,\eta\in\R^d,
\]
where $\psi:\R\to\R$ is convex, nonnegative, and non-affine, with $\psi(0)=0$.
\end{lemma}

\begin{proof}
Choose an orthonormal basis $\{e,e_2,\ldots,e_d\}$ for $\R^d$. Since $D^2K=(e\otimes e)\nu$, for all $i\geq2$, $D(\partial_{e_i}K)=0$ in the sense of distributions. Thus, $\partial_{e_i}K=a_i$ for a constant $a_i\in\R$. Set $a:=\sum_{i=2}^d a_i e_i\in e^\perp$, let $\{\vartheta_\varepsilon\}$ be a smooth family of mollifiers and set $K_\varepsilon:=K\ast\vartheta_\varepsilon$. Then, for every $\xi\in e^\perp$ and $t\in\R$,  
\begin{equation}
\label{eq:aux}
    K_\varepsilon(te+\xi) - K_\varepsilon(te) = \int_0^1 \langle \nabla K_\varepsilon(te+s\xi),\xi\rangle\dd s = \langle a,\xi\rangle.
\end{equation}
As $\varepsilon\to 0$, $K_\varepsilon\to K$ locally uniformly on $\R^d$, so that, setting $\psi(t):=K(te)$, from \eqref{eq:aux} we obtain
$K(te+\xi)=\psi(t)+\langle a,\xi\rangle$, for every $\xi\in e^\perp$ and $t\in\R$. Taking $t=0$ and $\xi=-a$ shows $0\leq-|a|^2$, so $a=0$. Hence, we conclude that 
\[
    K(\eta) = \psi(\langle e,\eta\rangle), \qquad\text{where }\psi(t):= K(te).
\]
The function is convex, nonnegative and with $\psi(0)=0$, by the corresponding properties of $K$. It is also non-affine, since if it were affine, $D^2K$ would be zero, contradicting $\nu\ne0$.
\end{proof}

\subsection{Proof of Proposition~\ref{prop:tangent}}

In this subsection assume $K:=\|\cdot\|_*^2/2$. Set $u:=\nabla K\in\BVloc(\R^d;\R^d)$, $\sigma := \tr(Du)$ and write $D^au=H(p)\Leb^d$. By Lemmas~\ref{lem:ac_tangent}--\ref{lem:jump_tangent}--\ref{lem:cantor_tangent}, for $\sigma$-a.e.~$p\in\R^d$, there exists a convergent blow-up system $(p,v,(r_j),\delta_j)$ for $K$, with $v:=u^\sharp(p)$. Moreover, the limit $(K_\infty,\delta_\infty)$ depends on its base point, giving these two cases: 
\begin{enumerate}
    \item for $\sigma^a$-a.e.~$p\in\R^d\setminus S_u$,  $\delta_\infty=0$ and
    \[
        K_\infty(\eta)=\frac12\langle B\eta,\eta\rangle,\qquad B:=H(p),
    \]
    and, by construction, $B$ is symmetric and positive semi-definite;
    \item for $\sigma^s$-a.e.~$p\in S_u$, $\delta_\infty\in\{0,1\}$ and $K_\infty(\eta)=\psi(\langle e,\eta\rangle)$, where $|e|=1$ and $\psi:\R\to\R$ is convex, non-affine, nonnegative and with $\psi(0)=0$. 
\end{enumerate}
To conclude the proof of Proposition~\ref{prop:tangent}, we are left to show the non-degeneracy conditions on the limit: there exists $p\in\R^d$ such that, either $BJv\ne0$ in the first case, or \eqref{eq:transverseb} holds, i.e., $\langle e,Jv\rangle\ne0$, in the second case.
Define the vector-valued distribution
\begin{equation}\label{eq:magnetic}
 \mathcal M:=\diver(u\otimes Ju),
\end{equation}
where $J:\R^d\to\R^d$ is a linear map satisfying $J^T=-J$ and $J^2=-\Id$. More precisely, the distribution $\mathcal M$ is defined by  
\[
 \langle\mathcal M,\Psi\rangle
 =-\sum_{i,j=1}^d\int u_i(Ju)_j\partial_j\Psi_i\dd p,
 \qquad \forall\,\Psi\in C_c^\infty(\R^d;\R^d).
\]
We claim that the distribution $\mathcal M$ is a locally finite vector-valued Radon measure, satisfying
\begin{equation}\label{eq:magneticproduct}
    \mathcal M=Du\cdot Ju^\sharp\qquad\text{and} \qquad\mathcal M\ne0.
\end{equation} 
Indeed, each component of $Ju$ is a linear combination of the components of $u$. Then, by the Leibniz rule \eqref{eq:expanded-BV-product}, we have 
\begin{align*}
 \mathcal M_i=\sum_{j=1}^d(Ju^\sharp)_jD_ju_i+u_i^\sharp\sum_{j=1}^dD_j(Ju)_j=\sum_{j=1}^dD_ju_i(Ju^\sharp)_j+u_i^\sharp\sum_{j,k=1}^dJ_{jk}D_ku_j.
\end{align*}
Since $D_ku_j=D_ju_k$ and $J_{jk}=-J_{kj}$, the last sum is zero, hence 
\[
    \mathcal M_i=\sum_{j=1}^dD_ju_i(Ju^\sharp)_j.
\]
We know that $u^\sharp\in L^\infty_{\mathrm{loc}}(\R^d;\R^d)$, hence $D_ju_i(Ju^\sharp)_j$ defines a locally finite Radon measures for every $i,j$. This implies that $\mathcal M$ itself is a locally finite Radon measure and proves the first identity of \eqref{eq:magneticproduct}. We are left to check that $\mathcal M\neq 0$. Choose a nonnegative, nonzero function $\chi\in C_c^\infty((0,\infty))$ and set $\Psi(\eta):=\chi(K(p))Jx$. Observe that $K$ is comparable to $|p|^2$, for large $p\in\R^d$, so $\Psi$ is compactly supported. Moreover, it is Lipschitz, because $K$ is locally Lipschitz. At $\Leb^d$-a.e.~point, it holds
\[
 D\Psi(p)\eta =\chi'(K(p))\langle u(p),\eta\rangle Jx+\chi(K(p))J\eta,\qquad\forall\,\eta\in\R^d.
\]
Using $\langle u,Ju\rangle=0$ and $J^2=-\Id$, we obtain
$D\Psi(p)Ju(p)=-\chi(K(p))u(p)$. Consequently, by a standard approximation argument, we obtain 
\begin{equation}\label{eq:nonzeroidentity}
 \langle\mathcal M,\Psi\rangle =-\int\langle u,D\Psi\,Ju\rangle\dd p = \int|u|^2\chi(K)\dd p.
\end{equation}
The right-hand side of \eqref{eq:nonzeroidentity} is strictly positive. Indeed, $K$ is two-homogeneous, hence, at a differentiability point, $\langle p,u(p)\rangle=2K(p)$. Therefore, $u(p)\ne0$, $\Leb^d$-a.e.~on the set $\{p\in\R^d:\chi(K(p))>0\}$. The latter set has positive Lebesgue measure by continuity of $\chi$ and the homogeneity property of $K$, so the last integral in \eqref{eq:nonzeroidentity} is strictly positive. Thus $\mathcal M\ne0$, as claimed.

We are now in position to conclude the proof of Proposition~\ref{prop:tangent}. Recall that, by Lemma~\ref{lem:convex-hessian-measure}, $Du=P\sigma$, where $P$ satisfies \eqref{eq:singular-polar}. By claim \eqref{eq:magneticproduct}, the measure $\mathcal M=Du\cdot Ju^\sharp=PJu^\sharp \sigma$ is nonzero. Since $\sigma$ enjoys the decomposition \eqref{eq:decomposition_sigma}, 
\[
 \mathcal M=\mathcal M^a+\mathcal M^j+\mathcal M^c,\qquad \mathcal M^\kappa:=PJv^\sharp\sigma^\kappa, \quad \kappa\in\{a,j,c\},
\]
and these measures are mutually singular. Thus, at least one of them is nonzero. Suppose first that $\mathcal M^a\ne0$. Then
\[
 \mathcal M^a=H(p)J\nabla K(p)\Leb^d,
\]
so $H(p)J\nabla K(p)\ne0$ on a set of positive Lebesgue measure. Hence, there exists a point $p\in\R^d$ for which Lemma~\ref{lem:ac_tangent} holds and $H(p)J\nabla K(p)\ne0$, which is equivalent to the condition $BJv\neq 0$. This proves alternative \textup{(i)}. If $\mathcal M^a=0$, then $\mathcal M^s\ne0$. At $\sigma^s$-almost every point, \eqref{eq:singular-polar} and \eqref{eq:magneticproduct} give 
\begin{equation}\label{eq:expanded-transverse-density}
 \frac{\dd\mathcal M^s}{\dd\sigma^s}=(e\otimes e)Ju^\sharp=e\langle e,Ju^\sharp\rangle.
\end{equation}
therefore, the Borel set $A:=\{p\in\R^d:|P(p)Ju^\sharp(p)|>0\}$ has positive $\sigma^s$-measure. Hence, there exists a point $p\in A$ for which $P(p)=e\otimes e$ for a unit vector, and either Lemma~\ref{lem:jump_tangent} or Lemma~\ref{lem:cantor_tangent} holds. This shows that, at the chosen $p\in \R^d$, alternative \textup{(ii)} holds since $|P(p)Jv^\sharp(p)|=|\langle e,Ju^\sharp\rangle|>0$ at that point.

\subsection{Convergence of the convex conjugates}

We record here a result about the convergence of the convex conjugates of a blow-up system. Given a norm $\|\cdot\|$ on $\R^d$, let $K:= \|\cdot\|_*^2/2 = L^* $ and let $(p,v,(r_j),(\delta_j))$ be a blow-up system for $K$. Assume it converges to $(K_\infty,\delta_\infty)$. Set 
\[
 L_j:=K_j^*,\qquad\forall j\in\N\cup\{\infty\}.
\]
where $K_j$ is defined in \eqref{eq:action-dual-normalization}. Recall that, for every $j\in\N\cap \{\infty\}$, $K_j\geq 0$ and $K_j(0)=0$, hence $L_j\geq 0$ and $L_j(0)=0$, as well. Moreover, while $L_j:\R^d\to \R$ is a finite convex function for $j\in\N$, $L_\infty:\R^d\to\R\cup\{\infty\}$ is a convex function which may take possibly value infinity. 

\begin{lemma}
\label{lem:action-conjugate-convergence}
For the convergent blow-up system fixed above, the following holds: 
\begin{enumerate}
\item for every $j\in\N$, $L_j$ satisfies
\begin{equation}
 L_j(u) = \frac{L(v+\delta_j u)-L(v)-\delta_j\langle p,u\rangle}{r_j\delta_j},\qquad u\in\R^d;
 \label{eq:action-primal-normalization}
\end{equation}
\item there is a non-decreasing, superlinear convex function $g:[0,\infty)\to[0,\infty)$ such that
\begin{equation}
 \label{eq:uniform_coercivity}
 L_j(u)\geq g(|u|),\qquad\forall\, u\in\R^d, \ j\in\N\cup\{\infty\};
\end{equation}
\item for every sequence $u_j\to u$ in $\R^d$, $L_\infty(u)\leq\liminf_jL_j(u_j)$.
\item for every $u\in\R^d$ with $L_\infty(u)<\infty$, there is a sequence $u_j\to u$ with $L_j(u_j)\to L_\infty(u)$.
\end{enumerate}
\end{lemma}

\begin{proof}
 $(1)$ By definition, $L_j(u)=\sup_{\eta\in\R^d} \{\langle u,\eta\rangle - K_j(\eta)\}$. Performing the change of variable $q=p+r_j\eta$ in the supremum which defines $L_j$, we obtain 
\begin{align*}
 r_j\delta_j L_j(u) &=\sup_{q\in\R^d} \bigl\{\delta_j\langle u,q-p\rangle-K(q)+K(p)+\langle v,q-p\rangle\bigr\}\\
 &=\sup_{q\in\R^d} \bigl\{\langle \delta_j u+v,q\rangle-K(q)\bigr\}-\langle \delta_j u+v,p\rangle+K(p)\\
 &=L(v+\delta_j u)-\langle v+\delta_j u,p\rangle+K(p)\\
 &=L(v+\delta_j u)-L(v)-\delta_j\langle p,u\rangle,
\end{align*}
where, in the last equality, we have used that $L=K^*$ and that, by definition of blow-up system, $v\in\partial K(p)$, which implies $L(v)+K(p)=\langle v,p\rangle$. This proves \eqref{eq:action-primal-normalization}.

$(2)$ For each positive integer $R\in\N$, define
\[
 C_R:=\sup_{j\in\N\cup\{\infty\}}\sup_{|\eta|\leq R}K_j(\eta).
\]
Since $K_j \to K_\infty$ locally uniformly, $C_R<\infty$ for every $R>0$. Let $u\in\R^d$, $u\neq 0$ and set $\eta:=R \frac u{|u|}$. Then, by definition of $L_j$, it holds 
\begin{equation}
\label{eq:ineq_L_j_g}
    L_j(u) \geq \langle u,\eta\rangle - K_j(\eta) \geq R|u| - C_R,\qquad\forall\,j\in\N\cup\{\infty\}. 
\end{equation}
The latter inequality extends also to $u=0$, as $L_j\geq 0$. Therefore, choosing 
\[
 g(s):=\max\bigl\{0,\sup_{R\in\N}(Rs-C_R)\bigr\},
\]
the inequality \eqref{eq:uniform_coercivity} is verified. Moreover, the function $g$ is nonnegative, non-decreasing, and convex. It is finite, indeed, by \eqref{eq:ineq_L_j_g}, applied to $u=se$, for some unit vector $e\in\R^d$ and $j=1$, $g(s)\leq  L_1(se)<\infty$. Finally, $g$ is superlinear as, for every $R\in\N$, 
\[
\frac{g(s)}s\geq R-\frac{C_R}s \xrightarrow{s\to \infty} R. 
\]
By arbitrariness of $R$, we conclude.  

$(3)$ Let $u_j\to u$ in $\R^d$ and fix $\eta\in\R^d$. By definition of $L_j$, we may write
\[
 L_j(u_j)\geq\langle\eta,u_j\rangle-K_j(\eta)\xrightarrow{j\to\infty} \langle\eta,u\rangle-K_\infty(\eta).
\]
Then, taking the supremum over $\eta$ shows that $L_j(u_j)\geq L_\infty(u)$, proving the claimed result. 

$(4)$ Fix $u\in\R^d$ with $L_\infty(u)<\infty$ and, for every $j\in\N\cup\{\infty\}$ and $k\in\N$, define 
\[
 H_{j,k}(\eta):=K_j(\eta)+\frac{|\eta|^2}{2k}-\langle u,\eta\rangle,\qquad\forall\,\eta\in\R^d.
\]
The sequence $(H_{j,k})_{j\in\N}$ converges locally uniformly on $\R^d$ by the analogous property of $K_j$. For every $j\in\N\cup\{\infty\}$, $K_j(0)=0$ implies $H_{j,k}(0)=0$ and, since $K_j\geq0$,
\[
 H_{j,k}(\eta)\geq\frac{|\eta|^2}{2k}-|u||\eta|,\qquad\forall\,\eta\in\R^d.
\]
Thus, $H_{j,k}$ is coercive and strictly convex, and has a unique minimizer, which we denote by $\eta_{j,k}\in\R^d$. Since $\eta_{j,k}\in\R^d$ is its unique minimizer, 
\[
 \frac{|\eta_{j,k}|^2}{2k}-|u||\eta_{j,k}| \leq H_{j,k}(\eta_{j,k})< H_{j,k}(0) = 0, 
\]
which implies that $|\eta_{j,k}|\leq2k|u|$. Since $(H_{j,k})_{j\in\N}$ converges locally uniformly, and the limit function $H_{\infty,k}$ is strictly convex with a unique minimizer $\eta_{\infty,k}\in\R^d$, it holds $\eta_{j,k}\to\eta_{\infty,k}$. For all $j\in\N\cup\{\infty\}$ and $k\in\N$, set $u_{j,k}:=u-\frac{\eta_{j,k}}k$. Then, $H_{j,k}(\eta_{j,k})\leq H_{j,k}(\eta)$ if and only if 
\begin{align*}
    K_j(\eta)&\geq K_j(\eta_{j,k})+\frac{|\eta_{j,k}|^2}{2k}- \frac{|\eta|^2}{2k}+\langle u,\eta-\eta_{j,k}\rangle \\
    &= K_j(\eta_{j,k})+\langle u_{j,k},\eta-\eta_{j,k}\rangle+\frac1k|\eta_{j,k}-\eta|^2
\end{align*}
which, in turn, implies $u_{j,k}\in\partial K_j(\eta_{j,k})$. The Fenchel equality and the local uniform convergence $K_j\to K_\infty$ now yield
\[
 L_j(u_{j,k})
 =\langle\eta_{j,k},u_{j,k}\rangle-K_j(\eta_{j,k})
 \xrightarrow{j\to\infty}
 \langle\eta_{\infty,k},u_{\infty,k}\rangle-K_\infty(\eta_{\infty,k})
 =L_\infty(u_{\infty,k}).
\]
If we prove that $u_{\infty,k}\to u$ in $\R^d$ and that $L_\infty(u_{\infty,k})\to L_\infty(u)$, we may conclude the proof by a diagonal argument. Since $\eta_{\infty,k}=k(u-u_{\infty,k})$ and $\eta_{\infty,k}\in\partial L_\infty(u_{\infty,k})$, it holds
\[
    L_\infty(w) \geq L_\infty(u_{\infty,k}) + \langle k(u-u_{\infty,k}), w-u_{\infty,k} \rangle,\qquad\forall\,w\in\R^d.
\]
Setting $w=u$ in the above inequality, and recalling that $L_\infty\geq 0$, gives
\[
 k|u_{\infty,k}-u|^2 \leq L_\infty(u_{\infty,k})+k|u_{\infty,k}-u|^2\leq L_\infty(u).
\]
Thus, $u_{\infty,k}\to u$ as $k\to\infty$. By lower semicontinuity of $L_\infty$ and this same
inequality, we also obtain the convergence $L_\infty(u_{\infty,k})\to L_\infty(u)$.
\end{proof}

\section{The limit dynamical transport problem}
\label{sec:action-tangent-transfer}

Throughout this section, we fix the notation $d:=2n$, $D:=d+1$, $L:=\|\cdot\|^2/2$, $K:=L^*=\|\cdot\|_*^2/2$, where $\|\cdot\|$ is the reference norm on generating the sub-Finsler distance $\di_{SF}$ on $\mathbb H^n$, and  $\omega(x,y):=\langle Jx,y\rangle$. In particular, $|\omega(x,y)|\leq |x||y|$, where $|\cdot|$ is the Euclidean norm. We assume that $(\Hh^n,\di_{SF},\Leb^D)$ satisfies the $\CD(0,N)$ condition. Then, given a convergent blow-up system for $K$, we define a dynamical transport problem associated with it. We show that the limit dynamical problem (associated with the limit of the blow-up system) has an optimal dynamical plan which inherits an entropy inequality from the $\CD(0,N)$ condition.

\subsection{The dynamical problem associated with a blow-up system}

We denote by $\Omega:=C([0,1];\R^D)$ the set of continuous functions on $[0,1]$ with values in $\R^D$, endowed with the uniform topology, and we let $e_t:\Omega\to\R^D$ be the evaluation map at time $t\in[0,1]$. We use the identification $\R^D=\R^d\times\R$, so that the typical element $\gamma\in\Omega$ has components $\gamma = (X,W)$, with $X\in C([0,1];\R^d)$ and $W\in C([0,1])$.

\begin{definition}[Dynamical transport problem associated with a blow-up system] 
\label{def:associated-dynamical-problem}
\label{def:action-data}
\label{def:action-paths}
Let $(p,v,(r_j),(\delta_j))$ be a blow-up system for $K$ and fix $j\in\N$. A curve $\gamma=(X,W)\in\Omega$ is said to be $j$-admissible if it is absolutely continuous and satisfies
\begin{equation}\label{eq:action-all-systems}
 \dot W(t)=-\omega(v,X(t))+\frac{\delta_j}{2}\omega(X(t),\dot X(t)), \qquad\text{for a.e.~}t\in[0,1].
\end{equation}
The $j$-action of the blow-up system is
$\Ac_j:\Omega\to\R\cup\{+\infty\}$, defined by
\[
 \Ac_j(\gamma)=
 \begin{cases}
 \displaystyle\int_0^1 K_j^*(\dot X(t))\dd t,
       &\text{if }\gamma\text{ is admissible},\\
 +\infty,&\text{otherwise}.
 \end{cases}
\]
Given $\nu_0,\nu_1\in\mathcal P(\R^D)$, the set of admissible dynamical plans between $\nu_0,\nu_1$ is 
\[
 \mathcal P(\nu_0,\nu_1):=\{\Pi\in\mathcal P(\Omega):
          (e_0)_\#\Pi=\nu_0,\ (e_1)_\#\Pi=\nu_1\}.
\]
Then, the $j$-th dynamical optimal transport problem  of the blow-up system between $\nu_0,\nu_1$ is  
\begin{equation}\label{eq:action-dynamical-problem}
 \inf_{\Pi\in\mathcal P(\nu_0,\nu_1)}
             \int_\Omega\Ac_j(\gamma)\dd\Pi(\gamma).
\end{equation} 
Finally, a minimizer of \eqref{eq:action-dynamical-problem} is called a $j$-optimal plan. If the blow-up system converges to a limit $(K_\infty,\delta_\infty)$, we may extend the previous definitions to $j=\infty$.
\end{definition}

\subsection{Compactness and lower semicontinuity}

Let $(p,v,(r_j),(\delta_j))$ be a convergent blow-up system for $K$, with limit $(K_\infty,\delta_\infty)$. Recall the notation $L_j:=K_j^*$, for all $j\in\N\cup\{\infty\}$. Since $L_j\geq 0$, $\Ac_j\geq 0$ for all $j$. We show that the the $j$-action is lower semicontinuous, hence Borel measurable, for every $j$. This implies that the problem \eqref{eq:action-dynamical-problem} is well defined and any minimizer is concentrated on $j$-admissible curves. 

\begin{lemma}\label{lem:action-path-compactness}
For every compact $C\subset\R^D$ and $A\geq0$, the set
\begin{equation}
\label{eq:rel_compact_set}
 \Gamma:=\bigcup_{j\in\N\cup\{\infty\}}
 \{\gamma\in\Omega:e_0(\gamma)\in C,\ \Ac_j(\gamma)\leq A\}
\end{equation}
has compact closure in $\Omega$. Moreover, if
$\gamma_j\to\gamma$ uniformly, then
\begin{equation}\label{eq:action-path-liminf}
 \Ac_\infty(\gamma)\leq\liminf_{j\to\infty}\Ac_j(\gamma_j).
\end{equation}
Finally, for every fixed $j\in\N\cup\{\infty\}$, the action $\Ac_j$ is lower semicontinuous on $\Omega$.
\end{lemma}

\begin{proof}
Choose $R_0>0$ with $C\subset\{|(X,W)|\leq R_0\}$ and define $\Delta:=\sup_{j\in\N}\delta_j<\infty$. We first show that $\Gamma$ is precompact in the uniform topology. Recall that, by Lemma~\ref{lem:action-conjugate-convergence}, and in particular by \eqref{eq:uniform_coercivity}, there is a non-decreasing, superlinear convex function $g:[0,\infty)\to[0,\infty)$ such that
\[
 L_j(u)\geq g(|u|),\qquad\forall\, u\in\R^d, \ j\in\N\cup\{\infty\}.
 \]
Since $g$ is superlinear, we can find a constant $c_g<\infty$ such that $s\leq g(s)+c_g$ for every $s\geq0$. Hence, every $\gamma=(X,W)\in\Gamma$ satisfies
\begin{equation}\label{eq:action-control-L1}
 \int_0^1|\dot X(t)|\dd t
 \leq\int_0^1g(|\dot X(t)|)\dd t+c_g\leq\int_0^1 L_j(\dot X(t))\dd t+c_g
 \leq A+c_g.
\end{equation}
The latter bound implies, for every $\gamma\in\Gamma$,  
\[
   \|X\|_\infty \leq \sup_{t\in [0,1]}|X(t)-X(0)| + R_0 \leq A+c_g+R_0=:S_A.
\]
Since $\gamma\in\Gamma$ is $j$-admissible, for every $j\in\N\cup\{\infty\}$ (indeed $\Ac(\gamma)<\infty$), then 
\[
    \int_0^1|\dot W(t)|\dd t\leq |v|\cdot \|X\|_\infty+\frac{\delta_j}{2}\|X\|_\infty \int_0^1|\dot X(t)|\dd t \leq |v| S_A + \frac\Delta2 S_A (A+c_g),
\]
which, reasoning as above, shows that $\|W\|_\infty$ is uniformly bounded with respect to $\gamma=(X,W)\in\Gamma$. Thus, $\Gamma$ is uniformly bounded in $\Omega$. We now show that it is also equi-continuous. Set $a_R:=\inf_{s>R}\frac{g(s)}s$. By superlinearity of $g$, $a_R\to\infty$ as $R\to\infty$, so we may choose $R_*>0$ such that $a_R>0$ for $R\geq R_*$. For every measurable $E\subset[0,1]$ and every $R\geq R_*$,
\begin{equation}\label{eq:action-uniform-integrability}
 \begin{aligned}
 \int_E|\dot X(t)|\dd t \leq R|E|+\int_{E\cap\{|\dot X|>R\}}\frac{g(|\dot X(t)|)}{a_R}\dd t \leq R|E|+\frac A{a_R}.
 \end{aligned}
\end{equation}
Therefore, defining the modulus of continuity 
\[
 \vartheta_A(h):=\inf_{R\geq R_*}
              \left(Rh+\frac A{a_R}\right),\qquad \forall\, h\geq0,
\]
we see that $\vartheta_A(h)\to0$ as $h\to0^+$ and that, by \eqref{eq:action-uniform-integrability} applied to intervals, it holds
\[
    |X(t)-X(s)|\leq\vartheta_A(|t-s|).
\]
Again using that curves in $\Gamma$ are $j$-admissible for every $j$, the latter bound implies also that 
\[
    |W(t)-W(s)|\leq |v|S_A|t-s|+\frac\Delta2S_A\vartheta_A(|t-s|).
\]
Hence, $\Gamma$ is bounded and equi-continuous. By Ascoli--Arzel\`a theorem, its closure is compact. We now prove \eqref{eq:action-path-liminf}. Let $\gamma_j\to \gamma$ uniformly, where $\gamma_j=(X_j,W_j)$ and
$\gamma=(X,W)$. We assume $\liminf_{j\to\infty}\Ac_j(\gamma_j)$ is
finite and we consider a (not relabeled) subsequence attaining it. Let $A>0$ be such that $\Ac_j(\gamma_j)\leq A$ for every $j\in\N$ and observe that $(e_0(\gamma)_j)_{j\in\N}$ is bounded by uniform convergence. The estimate \eqref{eq:action-uniform-integrability} shows that $(\dot X_j)$ is uniformly integrable, so that, by Dunford--Pettis theorem, there exists $u\in L^1([0,1];\R^d)$ such that, after a further (not relabeled) subsequence, $\dot X_j\rightharpoonup u$ weakly in $L^1([0,1];\R^d)$. 
Testing against $\mathbbm1_{[0,t]}$ shows that
\[
 X(t)=X(0)+\int_0^t u(s)\dd s,\qquad\forall\, t\in [0,1].
\]
Thus, $X$ is absolutely continuous and $u=\dot X$ almost everywhere. To show that the same holds for $W$, fix $t\in[0,1]$ and observe that
\begin{align*}
\left|\int_0^t\omega(X_j,\dot X_j)\dd s
                  -\int_0^t\omega(X,\dot X)\dd s\right|\leq
 \|X_j-X\|_\infty\int_0^1|\dot X_j|\dd s
 +\left|\int_0^t\langle JX,\dot X_j-\dot X\rangle\dd s\right|.
\end{align*}
The first term tends to zero by the uniform $L^1$ bound and by uniform convergence of $(X_j)$. The second does so by weak convergence, tested against the function $\mathbbm1_{[0,t]}JX\in L^\infty([0,1];\R^d)$. Therefore, passing to the limit in the equation for $W_j$, using also $\delta_j\to\delta_\infty$, gives
\begin{equation}
    \label{eq:gamma_infty-admissible}
 W(t)=W(0)-\int_0^t\omega(v,X(s))\dd s +\frac{\delta_\infty}{2}\int_0^t\omega(X(s),\dot X(s))\dd s,\qquad\forall\,t\in[0,1].
\end{equation}
Hence, $W$ is absolutely continuous as well and, by \eqref{eq:gamma_infty-admissible}, we see that $\gamma$ is
$\infty$-admissible. Now, for every $\eta\in L^\infty([0,1];\R^d)$, Fenchel's inequality gives
\begin{align}
\label{eq:liminf_aux} \liminf_{j\to\infty}\Ac_j(\gamma_j)\geq\lim_{j\to\infty}\int_0^1\big(\langle\eta(t),\dot X_j(t)\rangle-K_j(\eta(t))\big)\dd t=\int_0^1\big(\langle\eta(t),\dot X(t)\rangle-K_\infty(\eta(t))\big)\dd t,
\end{align}
where, in the equality, we have used the weak $L^1$ convergence of $(X_j)$ and the local uniform convergence $K_j\to K_\infty$. Choose an enumeration $(q_l)_{l\in\N}$ of $\mathbb Q^d$, with $q_1=0$. Then, by continuity of $K_\infty$, for every $t\in [0,1]$, we have 
\[
 L_\infty(\dot X(t)) = \sup_{\eta\in\R^d} \{\langle \eta,\dot X(t)\rangle-K_\infty(\eta)\} =\sup_{l\geq1}\{\langle q_l,\dot X(t)\rangle-K_\infty(q_l)\}.
\]
For each $m\in\N$, we define the bounded measurable function $\eta_m:[0,1]\to\R$ 
\[
    \eta_m(t) := \max_{1\leq l \leq m}\{\langle q_l,\dot X(t)\rangle-K_\infty(q_l)\},\qquad\forall\,t\in[0,1].
\]
Since $q_1=0$, $\eta_m\geq 0$ and, for a.e.~$t\in [0,1]$, $\eta_m(t)\to L_\infty(\dot X(t))$ monotonically as $m\to \infty$. Thus, using \eqref{eq:liminf_aux} with $\eta_m$, and passing to the limit as $m\to \infty$, by monotone convergence we finally obtain \eqref{eq:action-path-liminf}. For a fixed $j\in\N$, the same argument above proves lower semicontinuity of $\Ac_j$, and therefore its Borel measurability.
\end{proof}

\begin{corollary}\label{cor:action_compactness}
Assume there exists a compact $C\subset\R^D$ and a sequence $(\Pi_j)\subset\mathcal P(\Omega)$ such that
\[
 (e_0)_\#\Pi_j(C)=1\qquad\text{and}\qquad\sup_{j\in\N}\int_\Omega\Ac_j\dd\Pi_j\leq A_0<\infty,
\]
for some constant $A_0>0$. Then, $(\Pi_j)$ is tight. If $\Pi\in\mathcal P(\Omega)$ is a weak limit of $(\Pi_j)$, i.e., $\Pi_{j_k}\rightharpoonup \Pi$ as $k\to\infty$, then $(e_t)_\#\Pi_{j_k}\rightharpoonup(e_t)_\#\Pi$ as $k\to\infty$ for every $t\in[0,1]$, and
\begin{equation}\label{eq:action-plan-liminf}
 \int_\Omega\Ac_\infty\dd\Pi
 \leq\liminf_{k\to\infty}\int_\Omega\Ac_{j_k}\dd\Pi_{j_k},\qquad.
\end{equation}
\end{corollary}

\begin{proof}
Fix $A>0$ and let $\Gamma$ be the set defined in \eqref{eq:rel_compact_set}, associated with $C\subset\R^D$ and $A>0$. Then, by Lemma~\ref{lem:action-path-compactness}, $\Gamma$ is relatively compact. By Markov's inequality,
\[
 \Pi_j\big(\Omega\setminus\overline\Gamma\big) \leq\Pi_j(\{\Ac_j>A\})\leq\frac{1}{A}\int_\Omega\Ac_j\dd\Pi_j\leq \frac{A_0}{A}.
\]
Since $A$ is arbitrary, this proves tightness of $(\Pi_j)$. By Prokhorov's theorem, $(\Pi_j)$ has a weakly convergent subsequence $\Pi_{j_k}\rightharpoonup\Pi\in\mathcal P(\Omega)$. Firstly, for every $t\in [0,1]$, the evaluation map $e_t$ is continuous on $\Omega$. Hence, $(e_t)_\#\Pi_{j_k}\rightharpoonup(e_t)_\#\Pi\in\mathcal P(\Omega)$, as claimed. Secondly, by the Skorokhod representation theorem, there exists a probability space $(S,\mathcal F,P)$ and random variables $\chi_{j_k},\chi:\Omega\to S$, with laws $\Pi_{j_k},\Pi$ respectively, such that $\|\chi_{j_k}-\chi\|_\infty\to0$, $P$-almost surely. By \eqref{eq:action-path-liminf} of Lemma~\ref{lem:action-path-compactness}, and by Fatou's lemma, we obtain
\[
 \int_\Omega\Ac_\infty\dd\Pi=\mathbb \int_S \Ac_\infty(\chi)\dd P \leq\int_S\liminf_{k\to\infty}\Ac_{j_k}(\chi_{j_k})\dd P\leq\liminf_{k\to\infty}\int_\Omega\Ac_j\dd\Pi_j.
\]
Note that all actions are nonnegative and Borel, so the previous inequalities are valid. This shows \eqref{eq:action-plan-liminf} and concludes the proof. 
\end{proof}

\subsection{Approximation of a dynamical plan}

We prove an approximation result for an admissible dynamical plan with finite $\Ac_\infty$-energy. Namely, we show that a plan with finite $\Ac_\infty$-energy and concentrated on curves with uniformly bounded speed can be approximated in energy by a sequence of plans which are $j$-admissible, while controlling the convergence of the marginals' densities and of their entropy.  

\begin{proposition}\label{prop:approximation}
Let $\widehat\Pi\in\mathcal P(\Omega)$ and let $\nu_i:=(e_i)_\#\widehat\Pi$, for $i=0,1$. Assume that $\supp(\nu_i)$ is compact and $\nu_i\ll\Leb^D$ with density $\rho_i\in L^1(\R^D)$, for $i=0,1$. Moreover, assume also that 
\begin{equation}
\label{eq:assumptions_approximation}
\int_\Omega\Ac_\infty\dd\widehat\Pi<\infty, \qquad \text{and}\qquad  \|\dot X\|_{L^\infty(0,1)}\leq B \quad\text{for $\widehat\Pi$-a.e.~}\gamma=(X,W)\in\Omega,
\end{equation}
for some $B<\infty$. Then, there are plans $\widetilde\Pi_j\in\mathcal P(\Omega)$ such that
\begin{enumerate}
    \item the plans $\widetilde\Pi_j$ are concentrated on $j$-admissible curves and they satisfy
    \begin{equation}
        \label{eq:action-recovery-plans-part2}
        \int_\Omega\Ac_j\dd\widetilde\Pi_j\xrightarrow{j\to\infty} \int_\Omega\Ac_\infty\dd\widehat\Pi;
    \end{equation}
    \item setting $\nu_{i,j}:=(e_i)_\#\widetilde\Pi_j$, $i=0,1$, $\nu_{i,j}\ll\Leb^D$ with density $\rho_{i,j}\in L^1(\R^D)$ and they satisfy
    \begin{equation}\label{eq:action-endpoint-L1}
     \|\rho_{i,j}-\rho_i\|_{L^1(\R^D)}\xrightarrow{j\to\infty}0,\qquad \text{for }i=0,1.
    \end{equation}
    Moreover, there is $C\subset \R^D$ compact such that $\supp(\nu_{i,j})\subset C$, for all $j\in\N$, $i=0,1$; 
    \item for every fixed $M>1$, 
    \begin{equation}\label{eq:action-endpoint-entropy}
     \Ent_M(\nu_{i,j})\xrightarrow{j\to\infty}\Ent_M(\nu_i), \qquad \text{for }i=0,1.
    \end{equation}
\end{enumerate}
\end{proposition}

\begin{proof}
Since $\widehat\Pi$ has finite action, it is concentrated on $\infty$-admissible curves. Therefore, letting $\lambda:=\widehat\Pi\otimes(\Leb^1|_{[0,1]})$, $\dot X(t)$ exists for $\lambda$-a.e.~$(\gamma,t)\in\Omega\times[0,1]$, where $\gamma=(X,W)$. Hence, the function $u:\Omega\times[0,1]\to \R^d$ defined by $u(\gamma,t):=\dot X(t)$, is well defined $\lambda$-a.e., it is Borel measurable, and by \eqref{eq:assumptions_approximation}, is bounded $\lambda$-a.e.~by the constant $B$.   

\medskip
\noindent\textbf{Claim 1:} There is $(u_j)_{j\in\N}\subset L^1(\lambda)$ such that $|u_j|\leq B+1$, $\lambda$-a.e., $u_j\to u$ in $L^1(\lambda)$ and 
\begin{equation}
    \label{eq:limit_approx_u_true}
    \lim_{j\to\infty} \int_\Omega \int_0^1 L_j(u_j)\dd t\dd\widehat\Pi = \int_\Omega \Ac_\infty\dd \widehat\Pi. 
\end{equation}

\smallskip
\noindent \emph{Proof of Claim 1.} Choose $(A_l)_{l\in\N}$, $(I_l)_{l\in\N}$ countable bases of $\Omega$, $[0,1]$ respecti\-vely, and, given $k\in\N$, let $\mathcal E_k$, $\mathcal D_k$ be the finite $\sigma$-algebras generated by $A_1,\ldots,A_k$ and $I_1,\ldots,I_k$, respectively. Denote by $\mathcal S_k:=\mathcal E_k\otimes\mathcal D_k$ and let $\{C_{k,l}\}_{l=1,\ldots,l_k}\subset\mathcal S_k$ be a collection of disjoint sets generating $\mathcal S_k$ (this collection exists because $\mathcal S_k$ is a finite $\sigma$-algebra). Let $\bar u_k:\Omega\times[0,1]\to\R^d$ be such that, for every cell $C_{k,l}\in\mathcal S_k$, 
\[
\bar u_k\big|_{C_{k,l}} := \begin{cases}\displaystyle \fint_{C_{k,l}} u\,\mathrm d\lambda,& \text{if }\lambda(C_{k,l})>0,\\[0.3em] 
0 &\text{otherwise}
\end{cases}
\]
Since the cells of $\mathcal S_k$ are finite and disjoint, $\bar u_k$ is well defined and $\mathcal S_k$-measurable. Furthermore, since $|u|\leq B$, $\lambda$-a.e., we have $|\bar u_k|\leq B$, $\lambda$-a.e.~as well. We prove that $\bar u_k\to u$ in $L^1(\lambda)$. Since the $\sigma$-algebras $\mathcal S_k$ are increasing and generate the product Borel $\sigma$-algebra, the collection
\[
\bigcup_{k\geq1}\{f\in L^1(\lambda): f \text{ is $\mathcal S_k$-measurable and simple}\}
\]
is dense in $L^1(\lambda)$. Thus, for all $\varepsilon>0$, there exist $k_0\in\mathbb N$ and a $\mathcal G_{k_0}$-measurable simple function $v$ such that
\[
\|u-v\|_{L^1(\lambda)}<\varepsilon.
\]
For all $k\geq k_0$, the function $v$ is also $\mathcal S_k$-measurable. Then, for any cell $C_{k,l}\in\mathcal S_k$, it holds
\[
    \int_{C_{k,l}} |\bar u_k-v|\dd \lambda = \int_{C_{k,l}} \left|\fint_{C_{k,l}} (u-v) \dd\lambda\right|\dd \lambda 
    \leq  
    \int_{C_{k,l}} |u-v| \dd\lambda.
\]
Thus, since the cells of $\mathcal S_k$ form a partition of $\Omega\times[0,1]$, we deduce that
\[
\|\bar u_k-v\|_{L^1(\lambda)}
\leq \|u-v\|_{L^1(\lambda)}.
\]
Finally, the triangle inequality yields, for every $k\geq k_0$,
\[
\|u-\bar u_k\|_{L^1(\lambda)}\leq \|u-v\|_{L^1(\lambda)}+\|v-\bar u_k\|_{L^1(\lambda)}\leq 2\|u-v\|_{L^1(\lambda)}<2\varepsilon.
\]
Since $\varepsilon>0$ is arbitrary, we conclude that $\bar u_k\to u$ as $k\to\infty$ in $L^1(\lambda)$. We now show that, up to extracting a subsequence,  
\begin{equation}
    \label{eq:limit_approx_u}
    \lim_{k\to\infty} \int_\Omega \int_0^1 L_\infty(\bar u_k)\dd t\dd\widehat\Pi = \int_\Omega \Ac_\infty\dd \widehat\Pi. 
\end{equation}
On the one hand, since $\bar u_k\to u$ as $k\to\infty$ in $L^1(\lambda)$, there is a (not relabeled) subsequence converging pointwise $\lambda$-a.e.. Then, lower semicontinuity of $L_\infty$ and Fatou's lemma imply
\[
    \int_\Omega \Ac_\infty\dd \widehat\Pi\leq \int_\Omega \int_0^1 \liminf_{k\to\infty} L_\infty(\bar u_k)\dd t\dd\widehat\Pi \leq \liminf_{k\to\infty} \int_\Omega \int_0^1 L_\infty(\bar u_k)\dd t\dd\widehat\Pi.
\]
Conversely, recall that by construction $\bar u_k$ takes the values $w_{k,1},\ldots,w_{k,l_k}\in \R^d$, where 
\[
    w_{k,l}:= \fint_{C_{k,l}} u \dd\lambda.
\]
Then, for every $l=1,\ldots,l_k$, by Jensen's inequality, $L_\infty(w_{k,l})<\infty$ and 
\[
    \int_{C_{k,l}} L_\infty(w_{k,l}) \dd \lambda  \leq \int_{C_{k,l}} \left(\fint_{C_{k,l}} L_\infty(u)\dd\lambda\right) \dd \lambda = \int_{C_{k,l}} L_\infty(u) \dd\lambda,
\]
from which we deduce that
\begin{align*}
    \int_{\Omega\times[0,1]} L_\infty(\bar u_k) \dd \lambda &= \sum_{l=1}^{l_k} \int_{C_{k,l}} L_\infty(w_{k,l}) \dd \lambda  \leq \int_{\Omega\times[0,1]}L_\infty(u)\dd\lambda= \int_\Omega\Ac_\infty\dd\lambda. 
\end{align*}
This proves the convergence \eqref{eq:limit_approx_u}. Now, for every $k\in\N$, $l=1,\ldots,l_k$, $L_\infty(w_{k,l})<\infty$. Hence, we can apply Lemma~\ref{lem:action-conjugate-convergence} to find a sequence $(w_{k,l,j})_{j\in\N}$ such that 
\[
 w_{k,l,j}\xrightarrow{j\to\infty} w_{k,l},\qquad
 L_j(w_{k,l,j})\xrightarrow{j\to\infty} L_\infty(w_{k,l}).
\]
Hence, defining for every $j\in\N$ the function $u_{k,j}\in L^1(\lambda)$ by
\[
    u_{k,j}|_{C_{k,l}} := w_{k,l,j},\qquad\forall\,l=1,\ldots,l_k,
\]
and $0$ elsewhere, for all $k\in\N$, the sequence $(u_{k,j})_{j\in\N}$ converges to $\bar u_k$ in $L^1(\lambda)$ and 
\begin{equation}
    \label{eq:limit_approx_u_w}
\int_\Omega\int_0^1 L_j(u_{k,j}) \dd t\dd \widehat\Pi = \sum_{l=1}^{l_k} \int_{C_{k,l}} L_j(w_{k,l,j})\dd\lambda \xrightarrow{j\to\infty} 
= \int_\Omega\int_0^1 L_\infty(\bar u_k) \dd t\dd \widehat\Pi.
\end{equation}
By a standard diagonal argument, there is $(k_j)_{j\in\N}$ such that, setting $u_j := u_{k(j),j}$, we have that $u_j\to u$ in $L^1(\lambda)$ and, combining \eqref{eq:limit_approx_u} and \eqref{eq:limit_approx_u_w}, we obtain \eqref{eq:limit_approx_u_true}. Finally, recalling that the original sequence $(\bar u_k)$ satisfies $|\bar u_k|\leq B$, $\lambda$-a.e., we deduce that $|u_j|\leq B+1$, $\lambda$-a.e., after possibly discarding a finite number of indexes. \qed

\medskip
\noindent\textbf{Claim 2:} There exists a sequence $(\widehat\Pi_j)\subset\mathcal P(\Omega)$ of plans concentrated on $j$-admissible curves such that $(e_0)_\#\widehat\Pi_j=(e_0)_\#\widehat\Pi$ for every $j\in\N$, and
\begin{equation}\label{eq:action-recovery-plan}
 \widehat\Pi_j\rightharpoonup\widehat\Pi,\qquad\text{and}\qquad \int_\Omega\Ac_j\dd\widehat\Pi_j\longrightarrow \int_\Omega \Ac_\infty\dd\widehat\Pi.
\end{equation}
Moreover, $\|\dot X\|_{L^\infty(0,1)}\leq B+1$ for $\widehat\Pi_j$-a.e.~curve and there exists $C\subset\R^D$ compact such that $\supp((e_t)_\#\widehat\Pi_j)\subset C$ for every $t\in [0,1]$ and $j\in\N$.

\smallskip
\noindent \emph{Proof of Claim 2}. Let $(u_j)\subset L^1(\lambda)$ be the sequence found in Claim 1. Then, let $\mathcal G_j:\Omega\to\Omega$ be the map that to a curve $\gamma=(X,W)\in\Omega$, associates $\mathcal G_j(\gamma):=(X_j,W_j)$ defined by
\begin{equation}
\label{eq:X_j_W_j}
\begin{aligned}
 X_j(t)&:=X(0)+\int_0^t u_j(\gamma,s)\dd s,\\
 W_j(t)&:=W(0)-\int_0^t\omega(v,X_j(s))\dd s
       +\frac{\delta_j}{2}
           \int_0^t\omega(X_j(s),u_j(\gamma,s))\dd s.
\end{aligned}
\end{equation}
For $\widehat\Pi$-a.e.~$\gamma\in\Omega$, $\mathcal G_j(\gamma)$ is a well-defined, $j$-admissible and has initial point $\gamma(0)$. In addition, $\mathcal G_j$ is a Borel map. We define
\[
 \widehat\Pi_j=(\mathcal G_j)_\#\widehat\Pi.
\]
Since, by Claim 1, $|u_j|\leq B+1$, $\lambda$-a.e., $\|\dot X\|_\infty\leq B+1$ for $\widehat\Pi_j$-a.e.~curve. Then, by the latter definition and the convergence in \eqref{eq:limit_approx_u_true}, we deduce that 
\[
    \int_\Omega \Ac_j\dd\widehat\Pi_j 
    = \int_\Omega \int_0^1 L_j(u)\dd t \dd(\mathcal G_j)_\#\widehat\Pi 
    = \int_\Omega \int_0^1 L_j(u_j)\dd t \dd\widehat\Pi \xrightarrow{j\to\infty} \int_\Omega \Ac_\infty\dd\widehat\Pi, 
\]
which proves the converge of the actions in \eqref{eq:action-recovery-plan}. We now prove the weak convergence of plans in \eqref{eq:action-recovery-plan}. To this aim, recall that for $\widehat\Pi$-a.e.~curve $\gamma=(X,W)$, it holds $\|\dot X_j\|_\infty$, $\|\dot X\|_\infty\leq B+1$ and $\gamma(0)\in \supp(\nu_0)$. Fix any such curve $\gamma\in\Omega$ and $j\in\N$, then, 
\[
    |X_j(t)| \leq |X(0)| +\int_0^1 |\dot X_j(s)|\dd s \leq |X(0)| + B+1.
\]
Since $\supp(\nu_0)$ is compact, there is a uniform constant $A_1>0$ such that $\|X_j\|_\infty\leq A_1$. On the other hand, by \eqref{eq:X_j_W_j}, the curve $\mathcal G_j(\gamma)=(X_j,W_j)$ is $j$-admissible, therefore, 
\[
\begin{aligned}
    |W_j(t)|&\leq |W(0)| + \int_0^1|\dot W_j(s)|\dd s \leq |v|\int_0^1|X_j|\dd s+\frac12\sup_j\delta_j\int_0^1 |X|\cdot|\dot X|\dd s \\ 
    &\leq |v|A_1+\frac12\sup_j\delta_j(A_1+B+1)(B+1)=:A_2,
\end{aligned}  
\]
showing that $\|W_j\|_\infty\leq A_2$. The same reasoning applies to $\widehat\Pi$-a.e.~curve $\gamma=(X,W)$ since the latter dynamical plan is concentrated on $\infty$-admissible curves. Thus, we infer that there is a constant $A>0$ such that $\|X\|_\infty$, $\|X_j\|_\infty$, $\|W\|_\infty$, $\|W_j\|_\infty\leq A$, for $\widehat\Pi$-a.e.~curve $\gamma\in\Omega$, which implies that $\supp((e_t)_\#\widehat\Pi_j)$ are contained in a common compact set, for every $t\in [0,1]$ and $j\in\N$. Now, set 
\[
    D_j(\gamma):=\int_0^1|u_j(\gamma,t)-u(\gamma,t)|\dd t,\qquad\forall\,\gamma\in\Omega.
\]
For $\widehat\Pi$-a.e.~curve $\|X_j-X\|_\infty\leq D_j(\gamma)$. 
Subtracting the equations for $W_j,W$, we obtain
\begin{align*}
 \|W_j-W\|_\infty
 &= \left\|\int_0^t(\omega(v,X-X_j)\dd s
       +\frac{\delta_j}{2}
           \int_0^t\omega(X_j,\dot X_j)\dd s-\frac{\delta_\infty}{2}
           \int_0^t\omega(X,\dot X)\dd s\right\|_\infty\\
 &\leq |v|D_j(\gamma)+\frac{AB}{2}|\delta_j-\delta_\infty|+\frac{\delta_j}2\left(\|X_j-X\|_\infty\int_0^1|u_j|\dd t+\|X\|_\infty D_j(\gamma)\right)\\
 &\leq\widetilde A D_j(\gamma)+\frac{AB}{2}|\delta_j-\delta_\infty|,
\end{align*}
for a suitable constant $\tilde A>0$. Thus, we finally obtain that, for $\widehat\Pi$-a.e.~curve $\gamma$, 
\[
    \|\mathcal G_j(\gamma) - \gamma\|_\infty \leq (\widetilde A +1)D_j(\gamma) + \frac{AB}{2}|\delta_j-\delta_\infty|.
\]
We can now prove the claimed weak convergence: for any bounded Lipschitz function $f$ on $\Omega$,
\[
\begin{aligned}
 \left|\int_\Omega f\dd\widehat\Pi_j-\int_\Omega f\dd\widehat\Pi\right| &= \left|\int_\Omega (f\circ\mathcal G_j - f)\dd\widehat\Pi\right|\leq\operatorname{Lip}(f)\int_\Omega \|\mathcal G_j(\gamma)-\gamma\|_\infty \dd\widehat\Pi \\
 &\leq (\widetilde A +1)\|D_j\|_{L^1(\widehat\Pi)} + \frac{AB}{2}|\delta_j-\delta_\infty|.
\end{aligned}
\]
From Claim 1, $u_j\to u$ in $L^1(\lambda)$, meaning that
$\|D_j\|_{L^1(\widehat\Pi)}\to 0$ as $j\to\infty$, and by definition of convergent blow-up system, $\delta_j\to\delta_\infty$. This proves weak convergence of plans in \eqref{eq:action-recovery-plan}. \qed

\medskip
\noindent\textbf{Claim 3:} For every $\varepsilon\in (0,1)$ and $j\in\N\cup\{\infty\}$, there exists $\widetilde\Pi_{j,\varepsilon}\in\mathcal P(\Omega)$ concentrated on $j$-admissible curves such that 
\begin{equation}
\label{eq:identity_actions_approx}
    \int_\Omega \Ac_j\dd \widetilde \Pi_{j,\varepsilon} = \int_\Omega\Ac_j\dd\widehat\Pi_j,.
\end{equation}
with the understanding that $\widehat\Pi_\infty:=\widehat\Pi$. Moreover, $(e_i)_\#\widetilde\Pi_{j,\varepsilon}\ll\Leb^D$ for $i=0,1$, with density $\rho_{i,j,\varepsilon}\in L^1(\R^D)$. For $i=0,1$, the family of densities $(\rho_{i,j,\varepsilon})$ satisfy
\begin{equation}
    \label{eq:convergence_densities}
    \|\rho_{i,j,\varepsilon}-\rho_{i,\infty,\varepsilon}\|_{L^1} \xrightarrow{j\to\infty}0,\qquad \|\rho_{i,\infty,\varepsilon}-\rho_i\|_{L^1}\xrightarrow{\varepsilon\to 0}0,
\end{equation}
where $\rho_i$ is the density of $\nu_i$ with respect to $\Leb^D$.

\smallskip
\noindent \emph{Proof of Claim 3}. Fix $j\in\N\cup\{\infty\}$, $i\in \{0,1\}$ and $a=(\xi,\zeta)\in\R^d\times\R$. For every $t\in[0,1]$, define $T_{t,j,a}:\R^d\times\R \to \R^d\times\R$ by
\begin{equation}
    \label{eq:T_tj}
    T_{t,j,a}(X,W) := \left(X+\xi,
        W+\zeta-t\omega(v,\xi)+\frac{\delta_j}{2}\omega(\xi,X)\right),\qquad\forall\, (X,W)\in\R^d\times\R,
\end{equation}
and let $\mathcal R_j : (\R^d\times\R)\times\Omega\to\Omega$ be defined by $(\mathcal R_j(a,\gamma))(t):=T_{t,j,a}(\gamma(t))$, for every $t\in[0,1]$. Then, by definition, $\mathcal R_j$ is continuous, and in addition, given a $j$-admissible curve $\gamma=(X,W)$ and denoting by $(X^a,W^a)\in\R^d\times\R$ the components of $\mathcal R_j(a,\gamma)$, we have $\dot X^a=\dot X$ and
\[
    \dot W^a=\dot W-\omega(v,\xi)+\frac{\delta_j}{2}\omega(\xi,\dot X)=-\omega(v,X+\xi)+\frac{\delta_j}{2}\omega(X+\xi,\dot X)=-\omega(v,X^a)+\frac{\delta_j}{2}\omega(X^a,\dot X^a).
\]
Thus, $\mathcal R_j(a,\gamma)$ is $j$-admissible and $\Ac_j(\mathcal R_j(a,\gamma))=\Ac_j(\gamma)$. Let $\{\vartheta_\varepsilon\}_{\varepsilon\in(0,1)}$ be a family of smooth mollifiers on $\R^D$ and define
\[
 \widetilde\Pi_{j,\varepsilon}:=(\mathcal R_j)_\#
       \bigl(\vartheta_\varepsilon\Leb^D\otimes \widehat\Pi_j\bigr),\qquad\forall\,j\in\N\cup\{\infty\},\ \varepsilon\in(0,1),
\]
where we recall that $\widehat\Pi_\infty:=\widehat\Pi$.
Since $\mathcal R_j$ preserves the action of a curve, we find that
\[
 \int_\Omega\Ac_j\dd\widetilde\Pi_{j,\varepsilon}=\int_{\R^D\times\Omega}\Ac_j\circ\mathcal R_j\dd(\vartheta_\varepsilon\Leb^D\otimes \widehat\Pi_j)=\int_\Omega\Ac_j\dd\widehat\Pi_j.
\]
This proves \eqref{eq:identity_actions_approx}. We now show that $(e_i)_\#\widetilde\Pi_{j,\varepsilon}\ll \Leb^D$ and compute explicitly its density, for all $i\in \{0,1\}$, $j\in\N\cup\{\infty\}$ and $\varepsilon\in(0,1)$. Firstly, for every Borel function $f$ on $\R^D$,
\begin{align}
    \int_{\R^D}f\dd(e_i)_\#\widetilde\Pi_{j,\varepsilon} &= \int_{\R^D\times\Omega}f\circ (e_i\circ \mathcal R_j)\vartheta_\varepsilon\dd \bigl(\Leb^D\otimes \widehat\Pi_j\bigr)\nonumber\\
    &=\int_{\R^D}\int_\Omega (f\circ T_{i,j,a}\circ e_i)(\gamma)\vartheta_\varepsilon(a)\dd \widehat\Pi_j(\gamma) \dd a\label{eq:formula_pf}\\
    &=\int_{\R^D}\int_{\R^D} (f\circ T_{i,j,a})(Y)\vartheta_\varepsilon(a)\dd (e_i)_\#\widehat\Pi_j(Y) \dd a.\nonumber
\end{align}
Secondly, for fixed $Y=(X,W)\in\R^D$, the map $a\mapsto F_{i,j,Y}(a):=T_{i,j,a}(Y)$ is linear and has determinant one, therefore it is invertible, with inverse 
\begin{equation}
\label{eq:F_jt}
 F_{i,j,Y}^{-1}(X',W') = \left(X'-X, W'-W+i\omega(v,X'-X)-\frac{\delta_j}{2}\omega(X'-X,X)\right).
\end{equation}
Thus, setting $Y' = F_{i,j,Y}(a) = T_{i,j,a}(Y)$ in the integral with respect to $a$ above, we get
\[
\int_{\R^D}f\dd(e_i)_\#\widetilde\Pi_{j,\varepsilon}  =  \int_{\R^D}\int_{\R^D} f(Y') (\vartheta_\varepsilon\circ F_{i,j,Y}^{-1})(Y')\dd (e_i)_\#\widehat\Pi_j(Y) \dd Y'.
\]
This implies that $(e_i)_\#\widetilde\Pi_{j,\varepsilon}$ is absolutely continuous with respect to $\Leb^D$ with density 
\[
    \rho_{i,j,\varepsilon}(Y') = \int_{\R^D} \kappa_{i,j,\varepsilon}(Y,Y')\dd (e_i)_\#\widetilde\Pi_j(Y),\qquad\forall\,Y'\in\R^D,
\]
where $\kappa_{i,j,\varepsilon}(Y,Y'):=(\vartheta_\varepsilon\circ F_{i,j,Y}^{-1})(Y')$. 
We are in position to show the first convergence of \eqref{eq:convergence_densities}. Indeed, by Claim 2, there is a compact set $C\subset\R^D$ containing $\supp((e_i)_\#\widehat\Pi_j)$, for every $i\in\{0,1\}$ and $j\in\N\cup\{\infty\}$. On the other hand, by \eqref{eq:T_tj}, the map $(a,Y)\mapsto T_{i,j,a}(Y)$ is continuous so that $C':=\{ T_{i,j,a}(Y): Y\in C,\ |a|\leq 1\}$ is compact. Then, by \eqref{eq:formula_pf}, we deduce that $\supp((e_i)_\#\widetilde\Pi_{j,\varepsilon})\subset C'$, for every $i\in\{0,1\}$ and $j\in\N\cup\{\infty\}$. On the one hand, by uniform continuity of $\vartheta_\varepsilon$ on bounded sets and since $F_{i,j,Y}^{-1}(Y') \to F_{i,\infty,Y}^{-1}(Y')$ uniformly on $C\times C'$, it holds 
\[
     \sup_{C\times C'}|\kappa_{i,j,\varepsilon}-\kappa_{i,\infty,\varepsilon}|\xrightarrow{j\to\infty}0.
\]
On the other hand, setting $\mu_{i,j}:=(e_i)_\#\widehat\Pi_j$ for $j\in\N$ and $\mu_{i,\infty}:=(e_i)_\#\widehat\Pi$, the uniform continuity of $\kappa_{i,\infty,\varepsilon}$ on $C\times C'$ and the weak convergence $\mu_{i,j}\rightharpoonup\mu_{i,\infty}$ of \eqref{eq:action-recovery-plan}, ensure that 
\[
 \sup_{Y'\in C'}
 \left|\int_C \kappa_{i,\infty,\varepsilon}(Y,Y')
                      \dd(\mu_{i,j}-\mu_{i,\infty})(Y)\right|\longrightarrow0.
\]
These two estimates finally prove the first convergence of \eqref{eq:convergence_densities}, indeed
\[
\begin{aligned}
    \|\rho_{i,j,\varepsilon}-\rho_{i,\infty,\varepsilon}\|_{L^1} &= \int_{C'} \left| \int_C \kappa_{i,j,\varepsilon}(Y,Y')\dd\mu_{i,j}(Y)-\int_C\kappa_{i,\infty,\varepsilon}(Y,Y')\dd\mu_{i,\infty}(Y)\right|\dd Y'\\
    &\leq \Leb^D(C')\Bigg(\sup_{C\times C'}|\kappa_{i,j,\varepsilon}-\kappa_{i,\infty,\varepsilon}|+\sup_{Y'\in C'}\left|\int_C\kappa_{i,\infty,\varepsilon}(\cdot,Y')\dd(\mu_{i,j}-\mu_{i,\infty})\right|\Bigg),
 \end{aligned}
\]
which tends to $0$ as $j\to\infty$. To conclude the proof of Claim 3, we show the second convergence of \eqref{eq:convergence_densities}. For every $\varepsilon\in (0,1)$ and $i\in\{0,1\}$, define $P_{i,\varepsilon}:L^1(\R^D)\to L^1(\R^D)$ by
\[
 P_{i,\varepsilon}\rho(Y')
 :=\int_{\R^D}\vartheta_\varepsilon(a)
          \rho(T_{i,\infty,a}^{-1}(Y'))\dd a,\qquad\forall\,Y'\in\R^D.
\]
Note that $P_{i,\varepsilon}$ is well defined since $T_{i,\infty,a}$ is invertible, and has determinant one, hence a change of variable shows that $\|P_{i,\varepsilon}\rho\|_{L^1}\leq\|\rho\|_{L^1}$. Additionally,
\begin{equation}\label{eq:action-noise-approximate-identity}
 \|P_{i,\varepsilon}\rho-\rho\|_{L^1}\leq\int_{\{|a|\leq \varepsilon\}}\vartheta_\varepsilon(a)\|\rho\circ T_{i,\infty,a}^{-1}-\rho\|_{L^1}\dd a.
\end{equation}
Now, if $\rho\in C_c(\R^D)$, then
\[
 \sup_{|a|\leq\varepsilon}
       \|\rho\circ T_{i,\infty,a}^{-1}-\rho\|_{L^1}\xrightarrow{\varepsilon\to 0}0,
\]
by uniform continuity of $\rho$ on the compact set $\{|a|\leq \varepsilon\}$. For a general $\rho\in L^1(\R^D)$ instead, we choose $h\in C_c(\R^D)$ and estimate
\[
 \|P_{i,\varepsilon}\rho-\rho\|_{L^1}
 \leq\|P_{i,\varepsilon}\rho-P_{i,\varepsilon}h\|_{L^1} + \|P_{i,\varepsilon}h -h\|_{L^1}+\|h-\rho\|_{L^1}
 \leq2\|\rho-h\|_{L^1}+\|P_{i,\varepsilon}h-h\|_{L^1}.
\]
Thus $P_{i,\varepsilon}\rho\to\rho$ in $L^1(\R^D)$ as
$\varepsilon\to 0$. \qed

\medskip
\noindent\textbf{Conclusion of the proof:} For $i=0,1$, take the sequence $(P_{i,\varepsilon}\rho_i)_{\varepsilon\in(0,1)}$, then $P_{i,\varepsilon}\rho_i\to\rho_i$ in $L^1(\R^D)$ as $\varepsilon\to 0^+$. On the other hand, by the definitions of $P_{i,\varepsilon}$ and $\rho_{i,j,\varepsilon}$, it holds $P_{i,\varepsilon}\rho_i = \rho_{i,\infty,\varepsilon}$, so that, by \eqref{eq:convergence_densities}, for every fixed $\varepsilon\in (0,1)$,  
\[
    \| \rho_{i,j,\varepsilon} - P_{i,\varepsilon}\rho_i\|_{L^1} \xrightarrow{j\to\infty} 0,\qquad\text{for }i=0,1.
\]
A standard diagonal argument shows the existence of a sequence $\rho_{i,j}:= \rho_{i,j,\varepsilon_j}$ satisfying \eqref{eq:action-endpoint-L1}. The corresponding plans $\widetilde\Pi_j:=\widetilde\Pi_{j,\varepsilon_j}$ satisfy \eqref{eq:action-recovery-plans-part2} by Claim 3 and their support is contained in the compact $C\subset\R^D$. Finally, for $\alpha=1-1/M\in(0,1)$, the elementary inequality
$|a^\alpha-b^\alpha|\leq|a-b|^\alpha$ and H\"older's inequality give
\[
 |\Ent_M(\nu_{i,j})-\Ent_M(\nu_i)|
 \leq\int_{C'}|\rho_{i,j}-\rho_i|^\alpha\dd y
 \leq \big(\Leb^D(C')\big)^{1/M}\|\rho_{i,j}-\rho_i\|_{L^1}^\alpha\xrightarrow{j\to\infty}0.
\]
This proves \eqref{eq:action-endpoint-entropy} and concludes the proof.
\end{proof}

\subsection{Optimal plans for the approximating problems}

In the previous section we have built an approximation of an admissible dynamical plan with finite $\Ac_\infty$-energy. If the latter plan is also $\infty$-optimal, we can modify the approximating sequence in such a way that the marginals are fixed but their $\Ac_j$-energy decreases. As a byproduct, we show that the new sequence of dynamical plans project to a Wasserstein geodesic, along which the entropy is convex. 

\subsubsection{A change of coordinates}

Fix a blow-up system $(p,v,(r_j),(\delta_j))$ for $K=\|\cdot\|_*^2/2$. To define the new approximation, we use a change of coordinates which relates the original optimal transport problem on $(\Hh^n,\di_{SF},\Leb^D)$ with the auxiliary dynamical problems associated with the blow-up system of Definition~ \ref{def:action-data}. For $j\in\N$ and $t\in[0,1]$, define $\Phi_t^j:\R^D\to\R^D$ by
\begin{equation}\label{eq:action-moving-frame}
 \Phi_t^j(X,W): =\left(tv+\delta_jX, \delta_jW+\frac{t\delta_j}{2}\omega(v,X)\right),\qquad\forall\,(X,W)\in\R^D.
\end{equation}
The map $\Phi_t^j$ is invertible, indeed $|\det D\Phi_t^j|=\delta_j^D$. Its inverse is given by
\[
 (\Phi_t^j)^{-1}(x,z)=\left(\frac{x-tv}{\delta_j},\frac z{\delta_j}-\frac t2\omega\left(v,\frac{x-tv}{\delta_j}\right)\right),\qquad\forall\,(x,z)\in\R^D.
\]
These maps induce a homeomorphism of $\Omega=C([0,1];\R^D)$, by setting:
\[
 \mathcal F_j:\Omega\to \Omega,
 \qquad \mathcal F_j(\gamma)(t):=\Phi_t^j(\gamma(t)), \quad\forall\,t\in[0,1].
\]
Recall the notation $L:=\|\cdot\|^2/2$. We introduce the horizontal energy $E:\Omega\to \R\cup\{\infty\}$, extended by $+\infty$ to all continuous curves:
\[
 E(\gamma):=
 \begin{cases}
 \displaystyle\int_0^1 L(\dot x(t))\dd t,
       &\gamma=(x,z)\text{ is absolutely continuous and horizontal \eqref{eq:horizontal}},\\
 +\infty,&\text{otherwise}.
 \end{cases}
\]
Note that, in the metric space $(\Hh^n,\di_{SF})$, the metric action, in the sense of \cite[Def.\ 9.10]{ABSlectures}, of a curve $\gamma\in\Omega$ is exactly given by $E(\gamma)$. The next lemma shows the effect of the homeomorphism $\mathcal F_j$ on the horizontal energy of a curve.

\begin{lemma}\label{lem:action-frame}
Fix $j\in\N$. A curve $\gamma=(X,W)\in\Omega$ is $j$-admissible if and only if $\mathcal F_j(\gamma)$ is absolutely continuous and horizontal. In such case, one has
\begin{equation}\label{eq:action-exact-cost-identity}
 E(\mathcal F_j(\gamma))
 =L(v)+\delta_j\langle p,X(1)-X(0)\rangle
       +r_j\delta_j\Ac_j(\gamma).
\end{equation}
\end{lemma}

\begin{proof}
By the explicit expression of $\Phi_t^j$ and its inverse, we immediately see that a curve $\gamma=(X,W)$ is absolutely continuous if and only if $\mathcal F_j(\gamma)=(x,z)$ is. Moreover, in such case: 
\begin{equation}
\label{eq:velocities}
    \dot x = v+\delta_j \dot X,\qquad \dot z= \delta_j\dot W + \frac{\delta_j}{2}\omega(v,X)+ \frac{t\delta_j}{2}\omega(v,\dot X),
\end{equation}
for a.e.~$t\in[0,1]$. If $\gamma$ is horizontal, then $\dot z=\frac12\omega(x,\dot x)$, which by \eqref{eq:velocities} is equivalent to  
\[
    \dot z = \frac12\omega(tv+\delta_j X,v+\delta_j \dot X)=\frac{t\delta_j }2\omega(v,\dot X)-\frac{\delta_j }2\omega(v,X)+\frac{\delta_j ^2}2\omega(X,\dot X).
\]
Hence, again by \eqref{eq:velocities}, $\mathcal F_j(\gamma)$ is horizontal if and only if
\[
\frac{t\delta_j }2\omega(v,\dot X)-\frac{\delta_j }2\omega(v,X)+\frac{\delta_j ^2}2\omega(X,\dot X)=  
    \delta_j\dot W + \frac{\delta_j}{2}\omega(v,X)+ \frac{t\delta_j}{2}\omega(v,\dot X).
\]
This identity is equivalent to \eqref{eq:action-all-systems}, i.e., to $\gamma$ being $j$-admissible. For such a curve, \eqref{eq:action-primal-normalization} gives
\[
 L(v+\delta_j\dot X)
 =L(v)+\delta_j\langle p,\dot X\rangle
                  +r_j\delta_j L_j(\dot X).
\]
Integrating both sides of the previous equality, we obtain \eqref{eq:action-exact-cost-identity}.
\end{proof}

Note that, for every $\Pi\in\mathcal P(\nu_0,\nu_1)$, by integrating \eqref{eq:action-exact-cost-identity}, the preceding lemma gives
\begin{equation}\label{eq:action-expected-energy}
        \int_\Omega E\dd(\mathcal F_j)_\#\Pi=C_j(\nu_0,\nu_1)+r_j\delta_j\int_\Omega\Ac_j\dd\Pi,
    \end{equation}
where
\begin{equation}\label{eq:action-endpoint-constant}
 C_j(\nu_0,\nu_1) :=L(v)+\delta_j\left\langle p,\int_{\R^D} X\dd\nu_1(X,W)-\int_{\R^D} X\dd\nu_0(X,W)\right\rangle.
    \end{equation}
In addition, since $E$ is the metric action of $(\Hh^n,\di_{SF})$, the classical dynamical reformulation of optimal transport gives the identity  
    \begin{equation}\label{eq:action-original-metric-cost}
     \min_{\Gamma\in\mathcal P(\mu_{0,j},\mu_{1,j})}
           \int_\Omega E\dd\Gamma
     =\frac12W_2(\mu_{0,j},\mu_{1,j})^2.
\end{equation}    
Thus, since $\mathcal F_j$ is a bijection, we see that it sends optimal geodesic plans of $(\Hh^n,\di_{SF},\Leb^D)$ to minimizers for the $j$-th dynamical problem of Definition~\ref{def:associated-dynamical-problem}. This shows the next corollary.

\begin{corollary}
Fix $j\in\N$, let $\nu_0,\nu_1\in\mathcal P(\R^D)$ be compactly supported and set $\mu_{i,j}:=(\Phi_i^j)_\#\nu_i$ for $i=0,1$. Then, 
\begin{equation}\label{eq:action-finite-j-minimum}
 \inf_{\Pi\in\mathcal P(\nu_0,\nu_1)}\int_\Omega\Ac_j\dd\Pi=\frac{\tfrac12W_2(\mu_{0,j},\mu_{1,j})^2-C_j(\nu_0,\nu_1)}{r_j\delta_j},
\end{equation}
where $C_j(\nu_0,\nu_1)$ is defined in \eqref{eq:action-endpoint-constant}.
\end{corollary}

\subsubsection{Entropy convexity for the limit problem}

We fix $K=\|\cdot\|_*^2/2$, where $\|\cdot\|$ is the reference norm on generating the sub-Finsler distance $\di_{SF}$ on $\mathbb H^n$. Proposition~\ref{prop:tangent} gives the existence of a convergent blow-up system $(p,v,(r_j)_{j\in\N},(\delta_j)_{j\in\N})$ for $K$, with limit $(K_\infty,\delta_\infty)$, in the sense of Definition~\ref{def:blow-up-system}.

\begin{proposition}\label{prop:action-tangent-transfer}
Assume that $(\Hh^n,\di_{SF},\Leb^D)$ satisfies $\CD(0,N)$ for some $N\in (1,\infty)$. Let $\nu_0,\nu_1\in\mathcal P(\R^D)$ be compactly supported and absolutely continuous with respect to $\Leb^D$. Let $\widehat\Pi\in \mathcal P(\nu_0,\nu_1)$ be an $\infty$-optimal plan, i.e., a minimizer for \eqref{eq:action-dynamical-problem} with $j=\infty$, such that 
\[
 \int_\Omega\Ac_\infty\dd\widehat\Pi<\infty,
 \qquad
 \|\dot X\|_{L^\infty(0,1)}\leq B
 \quad\text{for $\widehat\Pi$-almost every }\gamma=(X,W),
\]
for some $B<\infty$. Then, for every fixed $M>\max\{N,d+2\}$, there is an $\infty$-optimal plan $\Pi\in\mathcal P(\nu_0,\nu_1)$ such that 
\begin{equation}\label{eq:action-limit-entropy}
 \Ent_M(\nu_t)\leq (1-t)\Ent_M(\nu_0)+t\Ent_M(\nu_1) \qquad\text{for every }t\in[0,1],
\end{equation}
where $\nu_t:=(e_t)_\#\Pi$, for every $t\in[0,1]$.
\end{proposition}

\begin{proof}
For $i=0,1$, denote by $\rho_i\in L^1(\R^D)$ the density of $\nu_i$ with respect to $\Leb^D$. The assumptions on $\widehat\Pi$ allow to apply Proposition~\ref{prop:approximation}, thus we find plans $\widetilde\Pi_j\in\mathcal P(\Omega)$ satisfying \eqref{eq:action-recovery-plans-part2}--\eqref{eq:action-endpoint-entropy}. Set $\nu_{i,j}:=(e_i)_\#\widetilde\Pi_j$, for $i=0,1$. 

\medskip
\noindent\textbf{Claim 1:} There are plans $\Pi_j\in\mathcal P(\nu_{0,j},\nu_{1,j})$ such that $(\mathcal F_j)_\#\Pi_j$ is an optimal dynamical plan of $(\Hh^n,\di_{SF},\Leb^D)$, and
\begin{equation}\label{eq:action-CD-cost-comparison}
 \int_\Omega\Ac_j\dd\Pi_j\leq\int_\Omega\Ac_j\dd\widetilde\Pi_j.
\end{equation}
For every $j\in\N$ and every $t\in[0,1]$, defining $\nu_{t,j}:=(e_t)_\#\Pi_j$, one has
\begin{equation}\label{eq:action-finite-j-entropy}
 \Ent_M(\nu_{t,j})
 \leq(1-t)\Ent_M(\nu_{0,j})+t\Ent_M(\nu_{1,j})
 \qquad\forall\,t\in[0,1].
\end{equation}
Moreover, there exists a subsequence of $(\Pi_j)$ converging weakly to an
$\infty$-optimal plan $\Pi\in\mathcal P(\nu_0,\nu_1)$.

\smallskip
\noindent \emph{Proof of Claim 1}.
Set $\mu_{i,j}:=(\Phi_i^j)_\#\nu_{i,j}$ for $i=0,1$. Since $\nu_{i,j}\ll\Leb^D$ and they are compactly supported, the same holds for $\mu_{i,j}$. We may apply the $\CD(0,N)$ condition to the couple $\mu_{0,j},\mu_{1,j}\in\mathcal P(\R^D)$, finding an optimal dynamical plan $\Gamma_j\in\mathcal P(\mu_{0,j},\mu_{1,j})$ such that 
\begin{equation}
    \label{eq:entropy_ineq_Gamma}
    \Ent_M((e_t)_\#\Gamma_j) \leq (1-t)\Ent_M(\mu_{0,j}) + t\Ent_M(\mu_{1,j}),\qquad\forall\,t\in[0,1]
\end{equation}
We now define plans $\Pi_j\in\mathcal P(\Omega)$ by
\[
 \Pi_j:=(\mathcal F_j^{-1})_\#\Gamma_j.
\]
Lemma~\ref{lem:action-frame} shows that $\Pi_j$ is concentrated on $j$-admissible curves and has marginals $\nu_{0,j},\nu_{1,j}$. The plans $\Gamma_j$ and $(\mathcal F_j)_\#\widetilde\Pi_j$ have the same endpoints, hence by \eqref{eq:action-original-metric-cost},
\[
 \int_\Omega E\dd\Gamma_j =\frac12W_2(\mu_{0,j},\mu_{1,j})^2\leq\int_\Omega E\dd(\mathcal F_j)_\#\widetilde\Pi_j.
\]
Using \eqref{eq:action-expected-energy} for both $(\mathcal F_j)_\#\widetilde\Pi_j$ and $\Gamma_j=(\mathcal F_j)_\#\Pi_j$, we obtain
\[
 C_j(\nu_{0,j},\nu_{1,j})+r_j\delta_j\int_\Omega\Ac_j\dd\Pi_j \leq C_j(\nu_{0,j},\nu_{1,j})+r_j\delta_j\int_\Omega\Ac_j\dd\widetilde\Pi_j,
\]
where $C_j$ is defined in \eqref{eq:action-endpoint-constant} and is finite. Then, recalling that $r_j\delta_j>0$, we deduce \eqref{eq:action-CD-cost-comparison}. We now show \eqref{eq:action-finite-j-entropy}. Firstly, for every $t\in[0,1]$, 
\[
    (\Phi_t^j)_\#\nu_{t,j} = (\Phi_t^j\circ e_t)_\#\Pi_j = (e_t\circ\mathcal F_j)_\#\Pi_j = (e_t)_\#\Gamma_j.
\]
Secondly, recalling that $|\det D\Phi_t^j|=\delta_j^D$, a change of variable formula shows that  
\[
 \Ent_M((\Phi_t^j)_\#\nu_{t,j})=\delta_j^{D/M}\Ent_M(\nu_{t,j}),\qquad\forall\,t\in[0,1].
\]
The entropy inequality \eqref{eq:entropy_ineq_Gamma} for $\Gamma_j$ becomes
\[
 \delta_j^{D/M}\Ent_M(\nu_{t,j})
 \leq\delta_j^{D/M}
       [(1-t)\Ent_M(\nu_{0,j})+t\Ent_M(\nu_{1,j})].
\]
Canceling the positive factor $\delta_j^{D/M}$, we prove \eqref{eq:action-finite-j-entropy} for every $j\in\N$, as claimed. We conclude the proof of the claim showing that $(\Pi_j)$ has a subsequence weakly convergent to an $\infty$-optimal plan. Indeed, the sequence $(\Pi_j)$ is tight by Corollary~\ref{cor:action_compactness}, since the marginals $\nu_{0,j}$ have support in one compact set, and \eqref{eq:action-CD-cost-comparison} gives a uniform bound on the expected actions. Let $\Pi\in\mathcal P(\Omega)$ be a weak limit of the sequence $(\Pi_j)$. Then $\Pi$ satisfies the bound \eqref{eq:action-plan-liminf}. By continuity of $e_0,e_1$ and \eqref{eq:action-endpoint-L1},
\[
 (e_i)_\#\Pi=\nu_i,\qquad i=0,1,
\]
showing that $\Pi\in\mathcal P(\nu_0,\nu_1)$ is an admissible plan for \eqref{eq:action-dynamical-problem} with $j=\infty$. Since $\widehat\Pi\in\mathcal P(\nu_0,\nu_1)$ is a minimizer of \eqref{eq:action-dynamical-problem} with $j=\infty$ by the assumptions, we finally obtain
\begin{equation}\label{eq:action-optimality-sandwich}
 \int_\Omega\Ac_\infty\dd\widehat \Pi\leq\int_\Omega\Ac_\infty\dd\Pi
 \leq\liminf_j\int_\Omega\Ac_j\dd\Pi_j
 \leq\limsup_j\int_\Omega\Ac_j\dd\Pi_j\leq \int_\Omega\Ac_\infty\dd\widehat \Pi.
\end{equation}
Thus, $\Pi$ is an $\infty$-optimal plan, as claimed. \qed

\medskip
\noindent\textbf{Claim 2:} For the sequence of plans $(\Pi_j)$ of Claim 1, it holds: 
\begin{equation}
    \label{eq:uniformly_finite_moment}
    \sup_{t\in[0,1],j\in\N} \int_\Omega |\gamma(t)|\dd\Pi_j(\gamma) <\infty.
\end{equation}

\smallskip
\noindent \emph{Proof of Claim 2}. By Proposition~\ref{prop:approximation}, the marginals $\nu_{0,j},\nu_{1,j}$ have support contained in a common compact set, for every $j\in\N$. Since $(\delta_j)_{j\in\N}$ is bounded, the change of variable \eqref{eq:action-moving-frame} preserves this property, namely there is a radius $R>0$ such that $\supp(\mu_{i,j})\subset \overline B_{\di_{SF}}(e,R)$, for every $j\in\N$ and $i=0,1$. Recall that $\Gamma_j$-a.e.~curve is a constant-speed minimizing geodesic for $\di_{SF}$. Thus, for $\Gamma_j$-a.e.~$\gamma=(x,z)\in\Omega$, it holds 
\[
    |x(t)-x(s)|\leq C_{\|\cdot\|} \|x(t)-x(s)\| \leq C_{\|\cdot\|} \di_{SF} (\gamma(t),\gamma(s)) \leq 2R C_{\|\cdot\|} |t-s|, 
\]
which implies that $|\dot x|\leq C_0$ for a suitable constant $C_0>0$. Denoting $\mathcal F_j^{-1}(\gamma)=(X,W)$, it holds $\dot x=v+\delta_j\dot X$, and thus we obtain
\begin{equation}\label{eq:action-physical-speed-bound}
 \delta_j|\dot X(t)| \leq|\dot x(t)|+|v| \leq C_0+|v|=:C_1,
\end{equation}
for a.e.~$t\in [0,1]$. In particular, since $\Pi_j = (\mathcal F_j^{-1})_\#\Gamma_j$, we have $\delta_j|\dot X(t)| \leq C_1$ for a.e.~$t\in [0,1]$ and $\Pi_j$-a.e.~curve $(X,W)\in\Omega$. To conclude, we reason as in the proof of Lemma~\ref{lem:action-path-compactness}. More precisely, by \eqref{eq:uniform_coercivity} of Lemma~\ref{lem:action-conjugate-convergence}, there is a function $g:[0,\infty)\to [0,\infty)$ such that
\[
    |u| \leq g(|u|) + c_g \leq L(u) + c_g,\qquad\forall\, u\in\R^d, 
\]
for a suitable constant $c_g>0$. Then, we set 
\begin{equation}
\label{eq:finite_sup_length}
    \ell(\gamma):= \int_0^1 |\dot X(t)|\dd t,\qquad\forall\gamma=(X,W) \in AC([0,1];\R^D).
\end{equation}
By the previous inequality and \eqref{eq:action-CD-cost-comparison}, we obtain
\[
 \sup_j\int_\Omega \ell(\gamma)\dd\Pi_j
 \leq c_g+\sup_j\int_\Omega\Ac_j\dd\Pi_j\leq c_g+\sup_j\int_\Omega\Ac_j\dd\widetilde\Pi_j<\infty.
\]
We are in position to conclude: $\Pi_j$-a.e.~curve $\gamma=(X,W)$ is $j$-admissible \eqref{eq:action-all-systems}, hence $|X(t)|\leq |X(0)|+\ell(\gamma)$, and by
\eqref{eq:action-physical-speed-bound}, it holds  
\begin{align*}
 |W(t)|&\leq W(0)+|v|\int_0^1|X(s)|\dd s+\frac{\delta_j}{2}\int_0^1|X(s)||\dot X(s)|\dd s\\
 &\leq W(0)+\left(|v|+\frac{C_1}2\right)(|X(0)|+\ell(\gamma)).
\end{align*}
Since the supports of $\nu_{0,j}$, for every $j\in\N$, are contained in a common compact set and \eqref{eq:finite_sup_length} holds, we deduce \eqref{eq:uniformly_finite_moment}. \qed 

\medskip
\noindent\textbf{Conclusion of the proof:} Fix $M>\max\{N,D+1\}$ and set $\alpha:=1-1/M$. Given the sequence of plans from Claim 1, let $(\Pi_j)$ be a (not relabeled) subsequence weakly convergent to an $\infty$-optimal plan $\Pi$. Recall the notation $\nu_{t,j}=(e_t)_\#\Pi_j$ and set $\nu_t:=(e_t)_\#\Pi$, for every $t\in[0,1]$ and $j\in\N$. Since $\Pi_j\rightharpoonup\Pi$ and $e_t:\Omega\to\Omega$ is continuous, we have $\nu_{t,j}\rightharpoonup\nu_t$, for every $t\in[0,1]$. Now, let $\rho_{t,j}$ be the density of the absolutely continuous part of $\nu_{t,j}$ (with respect to $\Leb^D$). Combining H\"older's inequality, together with Claim 2, we find, for every $R\geq 1$, 
\begin{equation}
 \label{eq:entropytail}
\begin{split}
 \int_{\{|y|>R\}}\rho_{t,j}^\alpha\dd y
 &\leq \left(\int_{\R^D}(1+|y|)\rho_{t,j}\dd y\right)^\alpha
 \left(\int_{\{|y|>R\}}(1+|y|)^{-(M-1)}\dd y\right)^{\frac1M}\\
 &\leq \left(1+\int_{\Omega}|\gamma(t)|\dd \Pi_j\right)^\alpha
 \left(\int_{\{|y|>R\}}(1+|y|)^{-(M-1)}\dd y\right)^{\frac1M}\\
 &\leq C R^{\frac{D+1-M}M},
 \end{split}
\end{equation}
for a suitable constant $C>0$. Then, we choose radii such that $R\to\infty$ and $\nu_t(\partial B_R)=0$, so that the restricted measures $\nu_{t,j}|_{\overline B_R}$ converge
weakly to $\nu_t|_{\overline B_R}$. By \eqref{eq:entropytail},  
\[
\begin{aligned}
    \liminf_{j\to\infty}\Ent_M(\nu_{t,j}) &=\liminf_{j\to\infty}\left( \Ent_M(\nu_{t,j}|_{\overline B_R}) -\int_{\{|y|>R\}}\rho_{t,j}^\alpha\dd y\right) \geq \Ent_M(\nu_t|_{\overline B_R})-C R^{\frac{D+1-M}M}\\
    &\geq \Ent_M(\nu_t)-C R^{\frac{D+1-M}M},
\end{aligned}
\]
where, in the first inequality, we have used the classical lower semicontinuity of $\Ent_M$ under weak convergence of measures with a common compact support. Since $D+1-M<0$, letting $R\to\infty$ in the previous inequality proves the lower semicontinuity of the entropy along the weakly convergent sequence $(\nu_{t,j})$, i.e.
\begin{equation}
\label{eq:entropy_lsc}
    \Ent_M(\nu_t)\leq \liminf_{j\to\infty}\Ent_M(\nu_{t,j}),\qquad\forall\,t\in[0,1].
\end{equation}
Finally, we pass to the limit as $j\to\infty$ in \eqref{eq:action-finite-j-entropy}. Using the exact convergence of the entropies of the endpoints, given in \eqref{eq:action-endpoint-entropy}, together with \eqref{eq:entropy_lsc}, 
we obtain
\[
 \Ent_M(\nu_t) \leq\liminf_{j\to \infty}\Ent_M(\nu_{t,j}) \leq \liminf_{j\to \infty}
 \left((1-t)\Ent_M(\nu_{0,j})+t\Ent_M(\nu_{1,j})\right) = (1-t)\Ent_M(\nu_0)+t\Ent_M(\nu_1),
\]
for every $t\in[0,1]$. This concludes the proof.
\end{proof}

In the special case where the limit dynamical problem admits a unique minimizer $\Pi_*$, the previous proposition implies that $\Pi_*$ satisfies the entropy inequality.   

\begin{corollary}\label{cor:action-unique-minimizer}
Under the hypotheses of Proposition~\ref{prop:action-tangent-transfer}, assume additionally that there is a unique $\infty$-optimal plan $\Pi_*\in\mathcal P(\nu_0,\nu_1)$. Then, for every fixed $M>\max\{N,d+2\}$, it holds 
\[
 \Ent_M(\nu_t)\leq (1-t)\Ent_M(\nu_0)+t\Ent_M(\nu_1) \qquad\text{for every }t\in[0,1],
\]
where $\nu_t:=(e_t)_\#\Pi_*$, for every $t\in[0,1]$. 
\end{corollary}

\section{The model two-dimensional optimal transport problem}
\label{kol:section}

In this section we study a model dynamical optimal transport problem in $\R^2$ and construct marginal measures admitting a unique optimal plan along which the R\'enyi entropy is not convex.
In Section~\ref{sec:additionalcoordinates} we extend this construction to higher dimensions, so that the resulting problems can be related in Section~\ref{sec:completion} to the limit dynamical problem obtained in Section~\ref{sec:action-tangent-transfer}.

\subsection{The setting}

Fix $b\ne0$ and a convex function $\psi:\R\to\R$. Its convex conjugate is
\begin{equation}\label{kol:conjugate-definition}
 \psi^*(a):=\sup_{p\in\R}\{pa-\psi(p)\}.
\end{equation}
In this section we set $\widetilde\Omega:=C([0,1];\R^2)$ endowed with the uniform topology. Moreover, for every $t\in [0,1]$, we denote by $e_t:\widetilde\Omega\to \R^2$ the evaluation map at time $t$, i.e.~$e_t(\gamma):=\gamma(t)$. 

A curve $\gamma(t)=(s_t,w_t)\in \widetilde\Omega$ is admissible if it is absolutely continuous and satisfies
\begin{equation}\label{kol:dynamics}
 \dot w_t=-bs_t,\qquad\text{for almost every }t\in[0,1].
\end{equation}

\noindent For any admissible curve $\gamma(t)=(s_t,w_t)$, we will use
the two identities
\begin{equation}\label{kol:path-moments}
 \int_0^1\dot s_t\dd t=s_1-s_0,\qquad
 \int_0^1t\dot s_t\dd t=s_1+\frac{w_1-w_0}{b}.
\end{equation}
The first identity follows from absolute continuity, while the second is a consequence of integration by parts and \eqref{kol:dynamics}:
\[
 \int_0^1t\dot s_t\dd t
 =[ts_t]_0^1-\int_0^1s_t\dd t
 =s_1+\frac{w_1-w_0}{b}.
\]

We define the action functional $\Ac:\widetilde\Omega \to \R\cup \{+\infty\}$ as
\begin{equation}\label{kol:action}
 \Ac(\gamma):=
 \begin{cases}
 \displaystyle\int_0^1\psi^*(\dot s_t)\dd t,
   &\text{if }\gamma\text{ is admissible},\\
 +\infty,&\text{otherwise}.
 \end{cases}
\end{equation}
Note that the integral is well defined because
$\psi^*\ge-\psi(0)$ (this follows by taking $p=0$ in \eqref{kol:conjugate-definition}). We consider the associated dynamical optimal transport problem: given marginals $\mu_0,\mu_1\in \mathcal P(\R^2)$, study
\begin{equation}\label{kol:dynamical-problem}
 \inf\left\{
 \int_{\widetilde\Omega}\Ac\dd\Pi:
 \Pi\in\mathcal P(\widetilde\Omega),\,
 (e_0)_\#\Pi=\mu_0,\,(e_1)_\#\Pi=\mu_1
 \right\}.
\end{equation}
The following lemma proves Borel measurability of $\Ac$, necessary to define \eqref{kol:dynamical-problem}.

\begin{lemma}\label{kol:action-regularity}
The action $\Ac$ is lower semicontinuous on $\widetilde\Omega$ and bounded
below by $-\psi(0)$. In particular, it is Borel measurable.
\end{lemma}

\begin{proof}
The lower bound follows from the inequality $\psi^*\geq-\psi(0)$. More generally, for every $a\in\R^2$ and $R>0$, taking $p=\pm R$ in \eqref{kol:conjugate-definition} yields
\begin{equation}\label{kol:superlinear-bound}
 \psi^*(a)+\psi(0)\ge R|a|-C_R,\qquad \text{where }\,
 C_R:=\max\{\psi(R),\psi(-R)\}-\psi(0),
\end{equation}
where $C_R\geq 0$ by convexity of $\psi$.
Consider a sequence $(\gamma_j)_{j\in \N} \subset \widetilde\Omega$ converging uniformly to $\gamma\in \widetilde\Omega$, we want to prove that 
\begin{equation}
\label{eq:lsc_actions}
    \liminf_{j\to \infty}\Ac(\gamma_j) \geq \Ac(\gamma).
\end{equation}
Without loss of generality, we can assume that $\liminf_{j\to \infty}\Ac(\gamma_j)<\infty$. Then, after possibly passing to a subsequence, we can also assume that $\Ac(\gamma_j) \to \liminf_{j\to \infty}\Ac(\gamma_j)$ as $j\to\infty$, so that there is a constant $L$ for which $\Ac(\gamma_j)\leq L$ for every $j\in \N$. In particular, every curve $\gamma_j$ is admissible.
Write $\gamma_j(t)=(s^j_t,w^j_t)$ and $\gamma(t)=(s_t,w_t)$.
For every measurable set $F\subset[0,1]$,
\eqref{kol:superlinear-bound} gives
\begin{multline}\label{eq:Rest}
\int_F|\dot s^j_t|\dd t \le \frac 1 R\int_F\bigl[\psi^*(\dot s^j_t)+\psi(0)\bigr]\dd t+\frac{C_R|F|} R \\
\le \frac 1 R\int_0^1\bigl[\psi^*(\dot s^j_t)+\psi(0)\bigr]\dd t+\frac{C_R|F|} R \le \frac{L+\psi(0)}R +\frac{C_R|F|} R .
\end{multline}
Taking $R=1$ in \eqref{eq:Rest}, gives a uniform $L^1$ bound along the sequence $(\gamma_j)_{j\in \N} \subset \widetilde\Omega$. On the other hand, taking $R$ sufficiently large and then $|F|$ sufficiently small gives uniform integrability.
By the Dunford--Pettis theorem, up to taking a subsequence, $(\dot s^j)_{j\in \N}$ converges weakly in $L^1(0,1)$. For every $t\in [0,1]$ and every $j\in \N$, we have 
\[
 s^j_t-s^j_0=\int_0^t\dot s^j_r\dd r,\qquad\forall\,t\in[0,1].
\]
Using the uniform convergence and passing to the limit shows that $s$ is absolutely continuous and that $\dot s^j\rightharpoonup\dot s$ in $L^1(0,1)$, as $j\to\infty$. The uniform convergence also allows to pass the identity $w^j_t=w^j_0-b\int_0^t s^j_r\dd r$ to the limit as $j\to\infty$, giving
\[
 w_t=w_0-b\int_0^t s_r\dd r,\qquad\forall\,t\in[0,1].
\]
This proves that $\gamma$ is admissible.

We claim that
\begin{equation}\label{kol:integral-fenchel}
 \int_0^1\psi^*(\dot s_t)\dd t
 =\sup_{p\in L^\infty(0,1)}
   \int_0^1[p(t)\dot s_t-\psi(p(t))]\dd t.
\end{equation}
Choose an enumeration $\{q_n\}_{n\in \N}$ of $\mathbb Q$, with $q_1=0$, and for each $n\ge1$, set
\[
Q_n:=\{q_1,\ldots,q_n\},\qquad\mathcal P_n:=\bigl\{p:[0,1]\to Q_n:\ p\text{ is measurable}\bigr\} \subset L^\infty(0,1).
\]
Then, define the function
$F_n(t): =\max_{1\le k\le n} \bigl\{q_k\dot s_t-\psi(q_k)\bigr\}$, and observe that
\begin{equation}\label{eq:Fn}
    \sup_{p\in\mathcal P_n}
\int_0^1\bigl[p(t)\dot s_t-\psi(p(t))\bigr]\dd t
=
\int_0^1F_n(t)\dd t.
\end{equation}
Moreover, by definition, for all $t\in[0,1]$, $(F_n(t))_{n\in\N}$ is an increasing sequence converging to
\[
\sup_{q\in\mathbb Q}\bigl\{q\dot s_t-\psi(q)\bigr\} =\sup_{a\in\mathbb R}\bigl\{a\dot s_t-\psi(a)\bigr\}=\psi^*(\dot s_t).
\]
Because $q_1=0$, we also have
$F_n\ge-\psi(0)$ for every $n\in\N$, thus we can apply monotone convergence to the nonnegative functions $F_n+\psi(0)$, obtaining
\begin{equation}\label{eq:Fn2}
    \lim_{n\to\infty}\int_0^1F_n(t)\dd t
=
\int_0^1\psi^*(\dot s_t)\dd t.
\end{equation}
Combining \eqref{eq:Fn} and \eqref{eq:Fn2}, we obtain
\[
\begin{aligned}
\int_0^1\psi^*(\dot s_t)\dd t=
\lim_{n\to\infty}
\sup_{p\in\mathcal P_n}
\int_0^1\bigl[p(t)\dot s_t-\psi(p(t))\bigr]\dd t\le
\sup_{p\in L^\infty(0,1)}
\int_0^1\bigl[p(t)\dot s_t-\psi(p(t))\bigr]\dd t.
\end{aligned}
\]
The converse inequality in \eqref{kol:integral-fenchel} follows directly from \eqref{kol:conjugate-definition}, which gives the inequality for the integrands. 

Now, for every $p\in L^\infty(0,1)$, weak convergence and
\eqref{kol:conjugate-definition} yield
\[
 \begin{aligned}
 \int_0^1[p(t)\dot s_t-\psi(p(t))]\dd t=\lim_{j\to \infty}\int_0^1[p(t)\dot s^j_t-\psi(p(t))]\dd t\le\liminf_{j\to \infty}\Ac(\gamma_j).
 \end{aligned}
\]
Taking the supremum over $p\in L^\infty(0,1)$ and using \eqref{kol:integral-fenchel}, we finally obtain \eqref{eq:lsc_actions}.
\end{proof}

In this section, we will denote by $\Ent_M$ the $M$-R\'enyi entropy, with reference measure $\Leb^2$, i.e.~$\Ent_M(\cdot):= \Ent_M(\cdot\,|\, \Leb^2)$. The main purpose of this section is to prove the following result.

\begin{proposition}\label{kol:obstruction}
Let $b\ne0$ and let $\psi:\R\to\R$ be a non-affine convex function. There are compactly supported absolutely continuous probability measures $\mu_0,\mu_1\in \mathcal{P}(\R^2)$ for which \eqref{kol:dynamical-problem} has a unique minimizer $\Pi^*$. It holds $\int_{\widetilde\Omega} \Ac \dd \Pi^*<\infty$ and there exists $L>0$ such that $\|\dot s_t\|_{L^\infty(0,1)}\le L$ for $\Pi^*$-almost every $\gamma=(s_t,w_t)\in \widetilde\Omega$. Moreover, $\mu_t$ is compactly supported and absolutely continuous for every $t\in [0,1]$, and
\begin{equation}\label{eq:entinR2}
    \Ent_M(\mu_{1/2})>\frac{\Ent_M(\mu_0)+\Ent_M(\mu_1)}{2},\qquad\text{for every }M>1.
\end{equation}
\end{proposition}

We divide the proof of Proposition~\ref{kol:obstruction} in two cases depending on the reference convex function $\psi$ being quadratic or not. We say that a (non-affine) convex function $\psi:\R\to\R$ is quadratic if there are constants $k>0$ and $v,C\in\R$ such that
\begin{equation}\label{kol:psi-quadratic}
    \psi(p)=\frac{k}{2}p^2+vp+C,
    \qquad\text{for every }p\in\R.
\end{equation}
The following criterion to recognize a quadratic convex function will be used in Section \ref{sec:nonquadratic}.

\begin{lemma}\label{lem:quadratic-characterization}
A non-affine convex function $\psi:\R\to\R$ is quadratic if and only if
\begin{equation}\label{kol:finite-difference}
    \frac{\psi'_+(p+\theta)-2\psi'_+(p+\theta/2)+\psi'_+(p)}{\theta}
    \leq 0,
    \qquad
    \text{for every }p\in\R,\ \theta\ne0.
\end{equation}
Here $\psi'_+$ denotes the right derivative of $\psi$.
\end{lemma}

\begin{proof}
If $\psi$ is quadratic, it has the form in \eqref{kol:psi-quadratic}. Then, $\psi'_+(p)=kp+v$, and the numerator in \eqref{kol:finite-difference} is zero for every $p\in\R$ and $\theta\ne0$.

Conversely, assume that \eqref{kol:finite-difference} holds. Given
$p\in\R$ and $h>0$, we apply this inequality to the pairs $(p-h,2h)$ and $(p+h,-2h)$, obtaining
\[
\begin{aligned}
    \psi'_+(p+h)-2\psi'_+(p)+\psi'_+(p-h)\leq0,\qquad \psi'_+(p+h)-2\psi'_+(p)+\psi'_+(p-h)\geq0.
\end{aligned}
\]
Consequently, we conclude
\begin{equation}\label{kol:vanishing-second-differences}
    \psi'_+(p+h)-2\psi'_+(p)+\psi'_+(p-h)=0,\qquad\text{for every }p\in\R,\ h>0.
\end{equation}
Given any $a,b\in \R$ with $a<b$, arguing by induction using \eqref{kol:vanishing-second-differences}, we get
\[
    \psi'_+\left(a+\frac{m}{2^n}(b-a)\right)
    =
    \left(1-\frac{m}{2^n}\right)\psi'_+(a)
    +\frac{m}{2^n}\psi'_+(b),
    \qquad
    \forall n\in\N,\,\, m=0,\ldots,2^n.
\]
Hence, the above identity holds for all dyadic rationals in $[0,1]$. The monotonicity of $\psi'_+$ guarantees that we can pass to the limit and get
\[
    \psi'_+((1-t)a+tb)=(1-t)\psi'_+(a)+t\psi'_+(b),\qquad\text{for every }t\in[0,1].
\]
Thus, $\psi'_+$ is affine on every interval, in particular $\psi'_+(p)=kp+v$, with $v=\psi'_+(0)$ and $k=\psi'_+(1)-\psi'_+(0)\geq0$.
Since $\psi$ is locally absolutely continuous and
$\psi'= \psi'_+$ almost everywhere, it follows that
\[
    \psi(p)
    =\psi(0)+\int_0^p \psi'_+(r)\dd r
    =\frac{k}{2}p^2+vp+\psi(0),
    \qquad\text{for every }p\in\R.
\]
The assumption that $\psi$ is non-affine then implies $k>0$, which concludes the proof.
\end{proof}

\subsection{The non-quadratic case}\label{sec:nonquadratic}

In this section, we assume that $\psi$ is not quadratic, meaning it is not of the form \eqref{kol:psi-quadratic}. For simplicity, we denote by
\[
 g(p):=\psi'_+(p),
\]
the right derivative of $\psi$. Since $\psi$ is a finite convex function, its right derivative $g$ is finite, monotone, and bounded on compact intervals. Moreover, denoting by $\partial \psi$ the subdifferential of $\psi$, we have $g(p)\in\partial\psi(p)$ for every $p\in \R$. We recall Fenchel's inequality, together with its equality criterion:
\begin{equation}\label{kol:fenchel}
 \psi^*(u)+\psi(p)-pu\ge0, \qquad\text{and}\qquad \psi^*(u)+\psi(p)-pu=0 \ \Longleftrightarrow\ u\in\partial\psi(p).
\end{equation}
We also recall that the set where $\psi'_-(p)<\psi'_+(p)$ is at most countable ($\psi'_-$ denotes the left derivative of $\psi$), thus $\partial\psi(p)$ is a singleton outside a countable set. \medskip

Choose two parameters $\lambda>0$ and $\theta\ne0$ and define the flux map:
\begin{equation}
 T:[0,1] \times \R^2 \to \R^2, \qquad (t,s,w) \mapsto T_t(s,w):=(H_t(s),w+B_t(s)),\label{kol:map-definition}
\end{equation}
where
\begin{align}\label{kol:map-x}
    H_t(s)&:=s+\int_0^t g(\lambda s+\theta r)\dd r=s+\frac{\psi(\lambda s+\theta t)-\psi(\lambda s)}{\theta},\\
    \label{kol:map-z}
    B_t(s)&:=-b\int_0^t H_q(s)\dd q = -b\left(ts-\int_0^t(t-r)g(\lambda s+\theta r)\dd r\right).
\end{align}
The last equality holds as a consequence of Fubini's theorem, indeed, keeping in mind that $g$ is locally bounded, 
we have
\begin{multline*}
 \int_0^t(t-r)g(\lambda s+\theta r)\dd r =\int_0^t\int_r^t g(\lambda s+\theta r)\dd q\dd r\\
 =\int_0^t\int_0^q g(\lambda s+\theta r)\dd r\dd q=\int_0^t[H_q(s)-s]\dd q.
 \end{multline*}
By \eqref{kol:map-z}, for every $x=(s,w)\in \R^2$, the curve $t \mapsto T_t(x)$ is admissible. In particular, $T$ induces a map $\mathcal T: \R^2 \to \widetilde\Omega$ with image in the set of admissible curves, defined as
 \begin{equation}
 \label{eq:flux}
     \mathcal T(x)(t):=T_t(x),\qquad\forall\,t\in[0,1],\ x\in\R^2.
 \end{equation}

\begin{lemma}\label{kol:maps-and-plans}
For every $t\in [0,1]$, the map $T_t:\R^2 \to \R^2$ is a locally bi-Lipschitz bijection. Its Jacobian, at almost every $(s,w)\in \R^2$, is
\begin{equation}\label{kol:jacobian-rank-one}
 \det DT_t(s,w)=J_t(\lambda s),\qquad\text{where }
 J_t(p):=1+\frac{\lambda}{\theta}
                 \bigl[g(p+\theta t)-g(p)\bigr]\ge1.
\end{equation}
The map $\mathcal T:\R^2 \to \widetilde\Omega$ is continuous and, for every compact set $C\subset \R^2$, there exists $L>0$ such that every $\gamma \in \mathcal T (C)$ satisfies 
\begin{equation}
\label{eq:uniform_bound_energy}
|\dot\gamma(t)|,|\psi^*(\dot\gamma(t))|<L,\qquad\text{for a.e.~}t\in[0,1].
\end{equation}
\end{lemma}

\begin{proof}
Fix any compact interval $I\subset\mathbb{R}$ and let $K:=\{\lambda s+\theta r:s\in I,\ 0\le r\le1\}$. Since $\psi$ is locally Lipschitz, we can find $L>0$ such that $\psi$ is $L$-Lipschitz on $K$. Then, setting $C_I:=1+\frac{2\lambda L}{|\theta|}$, for every $s,s'\in I$ and every $t\in[0,1]$, we have
\begin{equation}
    \label{eq:H_is_lipschitz}
 \begin{aligned}
 |H_t(s)-H_t(s')|\le |s-s'|+\frac{|\psi(\lambda s+\theta t)-\psi(\lambda s'+\theta t)|+|\psi(\lambda s)-\psi(\lambda s')|}{|\theta|}\le C_I|s-s'|.
 \end{aligned}
\end{equation}
On the other hand, for any $s<s'$, monotonicity of $g$ gives
\[
 \begin{aligned}
 H_t(s')-H_t(s)=s'-s+\int_0^t[g(\lambda s'+\theta r)-g(\lambda s+\theta r)]\dd r\ge s'-s.
 \end{aligned}
\]
Thus, from the arbitrariness of $I$ we deduce that $H_t$ is locally bi-Lipschitz. Moreover, the last inequality also implies that $H_t$ is strictly increasing and that 
\begin{equation}
    H_t(s)\xrightarrow{s\to+\infty} +\infty \qquad \text{and}\qquad H_t(s)\xrightarrow{s\to-\infty} -\infty.
\end{equation}
As a consequence $H_t:\R\to\R$ is invertible and has a $1$-Lipschitz inverse.

For the second coordinate, by definition \eqref{kol:map-z}, for every $s,s'\in I$ and $t\in [0,1]$, it holds
\begin{equation}
\label{eq:B_is_Lipschitz}
 \begin{aligned}
 |B_t(s)-B_t(s')|\le |b|\int_0^t|H_q(s)-H_q(s')|\dd q\le |b|tC_I|s-s'|.
 \end{aligned}
\end{equation}
Since $I$ was arbitrary, we deduce that $B_t$ is locally Lipschitz. 
Consequently, $T_t$ is locally Lipschitz. Moreover, since $H_t$ is bijective, so is $T_t$, with inverse
\[
 T_t^{-1}(S,W)
 =
 \bigl(H_t^{-1}(S),\,
       W-B_t(H_t^{-1}(S))\bigr),\qquad\forall\,(S,W)\in\R^2,\, t\in[0,1].
\]
The first component is $1$-Lipschitz. The second is locally Lipschitz because it is obtained by composing the locally Lipschitz function $B_t$ with $H_t^{-1}$ and subtracting the result from $W$. This proves that $T_t$ is locally bi-Lipschitz.

\medskip
Fix any $t\in[0,1]$. For a.e.~$s\in \R$, the function $\psi$ is differentiable at both $\lambda s$ and $\lambda s+\theta t$. Also, $B_t$ is differentiable for a.e.~$s\in\R$ since it is locally Lipschitz. At such points, we have
\[
 DT_t(s,w) =
 \begin{pmatrix}
 H_t'(s)&0\\
 B_t'(s)&1
 \end{pmatrix},
\]
and therefore, for every $w\in\R$ and a.e.~$s\in\R$, it holds
\[
 \det DT_t(s,w) =H_t'(s) =1+\frac{\lambda}{\theta}[g(\lambda s+\theta t)-g(\lambda s)]=J_t(\lambda s)\ge1,
\]
where the final inequality follows from monotonicity of $g$ for either sign of $\theta$.

\medskip

Given any compact interval $I\subset\mathbb{R}$, the estimates \eqref{eq:H_is_lipschitz} and \eqref{eq:B_is_Lipschitz} above give
\[
 \sup_{0\le t\le1}
 |T_t(s,w)-T_t(s',w')|
 \le (1+|b|)C_I|s-s'|+|w-w'|
 \qquad \forall s,s'\in I, w,w'\in \R.
\]
This shows that the map $\mathcal T:\R^2\to\widetilde\Omega$ is continuous.
Finally, given any compact set $C\subset \R^2$, choose a compact interval $I\subset \R$ containing all its first coordinates and consider $K=\{\lambda s+\theta r:s\in I,\ 0\le r\le1\}$, as above. For every  $\gamma(t)=(s_t,w_t) \in \mathcal T (C)$, at any $t\in [0,1]$ of its differentiability times, it holds  
\[
 |\dot s_t|=|g(\lambda s_0+\theta t)|
 \le \sup_{a\in K}|g(a)|<\infty.
\]
Moreover, by definition of $T_t$, the previous estimate implies an analogous bound on $\dot w_t$. On the other hand, since $g(a)\in\partial\psi(a)$ for every $a\in \R$, the equality criterion in Fenchel's inequality \eqref{kol:fenchel}
gives
\[
 \psi^*(\dot s_t)
 =(\lambda s_0+\theta t)g(\lambda s_0+\theta t)
   -\psi(\lambda s_0+\theta t).
\]
Consequently, we deduce
\[
 |\psi^*(\dot s_t)|
 \le
 \sup_{a\in K}\bigl(|a|\,|g(a)|+|\psi(a)|\bigr)
 <\infty.
\]
These bounds are uniform in $\gamma$ and $t$. This concludes the proof. 
\end{proof}

\begin{lemma}\label{lem:actionestimate}
    Let $x=(s,w)\in \R^2$ and let $\gamma:[0,1]\to \R^2$ be an admissible curve such that $\gamma(0)=(s',w')$ and $\gamma(1)=T_1(s,w)= \mathcal T(x)(1)$, where $\mathcal T$ is defined in \eqref{eq:flux}. Then, we have
    \begin{equation}\label{eq:actionineq}
        \mathcal A(\gamma) - \mathcal A(\mathcal T(x)) \geq\frac\lambda 2 [s^2-(s')^2]+\frac{\theta}{b}(w-w'),
    \end{equation}
    and equality holds if and only if $\gamma=\mathcal T(x)$.
\end{lemma}

 \begin{proof}
By definition of the action,
\[
 \mathcal A(\mathcal T(x))
 =\int_0^1\psi^*\!\bigl(g(\lambda s+\theta t)\bigr)\dd t.
\]
Since $g(a)\in\partial\psi(a)$ for every $a\in\mathbb{R}$, \eqref{kol:fenchel} gives $\psi^*(g(a))=a\,g(a)-\psi(a)$.
Applying this identity with $a=\lambda s+\theta t$, we obtain
\begin{equation}\label{kol:reference-curve-action}
 \begin{aligned}
\mathcal A(\mathcal T(x))=\int_0^1
 \Bigl[
   (\lambda s+\theta t)g(\lambda s+\theta t)
   -\psi(\lambda s+\theta t)
 \Bigr]\dd t.
 \end{aligned}
\end{equation}
Consider now $\gamma(t)=(s_t,w_t)$. Then, its action is  
\[
    \Ac(\gamma)=\int_0^1\psi^*(\dot s_t)\dd t.
\]
Applying \eqref{kol:path-moments} to the admissible curves $\gamma$ and $\mathcal T (x)$, by the assumptions on $\gamma$, we get
\begin{equation}\label{kol:moment-differences}
 \begin{aligned}
 \int_0^1[\dot s_t-g(\lambda s+\theta t)]\dd t=s-s', \qquad \int_0^1t[\dot s_t-g(\lambda s+\theta t)]\dd t=\frac{w -w'}{b}.
 \end{aligned}
\end{equation}
Combining these identities, we obtain 
\begin{equation}\label{kol:curve-action-gap}
 \begin{aligned}
    \Ac(\gamma)-\Ac(\mathcal T(x)) ={}&\int_0^1\bigl[\psi^*(\dot s_t)+\psi(\lambda s+\theta t)-(\lambda s+\theta t)g(\lambda s+\theta t)\bigr]\dd t\\
       ={}&\int_0^1\bigl[\psi^*(\dot s_t)+\psi(\lambda s+\theta t)-(\lambda s+\theta t)\dot s_t\bigr]\dd t +\lambda s(s-s')+\frac{\theta}{b}(w-w')\\
       \geq{}& \lambda s(s-s')+\frac{\theta}{b}(w-w') \geq \frac\lambda 2 [s^2-(s')^2]+\frac{\theta}{b}(w-w'),
 \end{aligned}
\end{equation}
where the first inequality follows by Fenchel's inequality \eqref{kol:fenchel}. This shows the inequality of \eqref{eq:actionineq} and that the equality case is equivalent to
\[
 \dot s_t\in\partial\psi(\lambda s+\theta t),\qquad\text{for a.e.~}t\in [0,1].
\]
The non-differentiability set of $\psi$ is at most countable. Since $\theta\ne0$, for each $s\in\R$, the point $\lambda s+\theta t$ meets this set at most countably many times, therefore
\[
 \dot s_t=g(\lambda s+\theta t)=\partial_tH_t(s),\qquad\text{for a.e.~}t\in [0,1].
\]
As the curves $s_t$ and $H_t(s)$ also have the same endpoint by assumption, we conclude that $s_t=H_t(s)$ for every $t\in [0,1]$. The second identity in \eqref{kol:moment-differences} now gives $w'=w$, then from the admissibility of $\gamma$ we deduce
\[
 w_t=w-b\int_0^tH_r(s)\dd r=w+B_t(s),\qquad \text{for every }t\in [0,1].
\] 
We have then proved that, the equality in \eqref{eq:actionineq} implies $\gamma=\mathcal T(x)$. To conclude the proof, it is enough to observe that the equality in \eqref{eq:actionineq} holds trivially when $\gamma=\mathcal T(x)$.
\end{proof}

\begin{proposition}\label{kol:dynamic-optimality}
Fix any compact set $E\subset\R^2$ with positive Lebesgue measure $\Leb^2$ and define
\begin{equation}\label{kol:family-endpoints}
 \mu_0:=\frac{1}{\Leb^2(E)} \mathbbm1_E\Leb^2,\qquad
 \mu_1:=(T_1)_\#\mu_0.
\end{equation}
Define the dynamical plan $\Pi^* \in \mathcal P (\widetilde\Omega)$ as $\Pi^*:=\mathcal T_\#\mu_0$. Then, $\Pi^*$ is the unique minimizer of the dynamical optimal transport problem \eqref{kol:dynamical-problem}, with marginals $\mu_0,\mu_1\in \mathcal{P}(\R^2)$.
\end{proposition}

\begin{proof}
Take any dynamical plan $\Pi \in \mathcal P (\widetilde\Omega)$ having $\mu_0$ and $\mu_1$ as marginals and such that 
\begin{equation}\label{eq:assumption}
    \int_{\widetilde\Omega}\Ac\dd\Pi \leq \int_{\widetilde\Omega}\Ac\dd\Pi^*.
\end{equation}
We are going to prove that $\Pi=\Pi^*$. Firstly, according to Lemma~\ref{kol:maps-and-plans}, $\mathcal T$ is continuous, hence $\Pi^*$ is concentrated on the compact set $\mathcal T(E)\subset\widetilde\Omega$. Then, \eqref{eq:uniform_bound_energy} ensures that the action $\Ac$ of curves belonging to this compact set is uniformly bounded. Thus, the integral of the action with respect to $\Pi^*$ is finite, and we can assume that $\Pi$ is concentrated on a set of admissible curves. Secondly, let $(\Pi^*_y)_{y\in \R^2}$ and $(\Pi_y)_{y\in \R^2}$ be the disintegrations of $\Pi$ and $\Pi^*$ with respect to $e_1:\widetilde\Omega\to\R^2$, so that
\begin{equation}
    \Pi =\int_{\R^2} \Pi_y \dd\mu_1(y) \qquad\text{and}\qquad \Pi^* =\int_{\R^2} \Pi^*_y \dd\mu_1(y).
\end{equation}
By the definition of $\Pi^*$, for $\mu_1$-a.e.~$y\in\R$, we have $\Pi^*_y= \delta_{\gamma_y}$, where $\gamma_y:= \mathcal{T}( T_1^{-1}(y))$. As a consequence, we have
\begin{equation}\label{eq:estimate0}
\begin{split}
    \int_{\widetilde\Omega}\Ac\dd\Pi-\int_{\widetilde\Omega}\Ac\dd\Pi^* &= \int_{\R^2} \bigg[\int_{\widetilde\Omega}\Ac\dd\Pi_y-\int_{\widetilde\Omega}\Ac\dd\Pi^*_y\bigg]\dd\mu_1(y)\\
    &= \int_{\R^2}\int_{\widetilde\Omega}[\Ac (\gamma) -\Ac(\gamma_y)]\dd\Pi_y(\gamma)\dd\mu_1(y)
\end{split}
\end{equation}
 By the definition of disintegration, for $\mu_1$-a.e.~$y$, the measure $\Pi_y$ is concentrated in a set of admissible curves having $y$ as endpoint. For any such curve $\gamma$, Lemma~\ref{lem:actionestimate} gives
 \begin{equation}\label{eq:estimate1}
        \mathcal A(\gamma) - \mathcal A(\gamma_y) \geq\frac\lambda 2 \big[(s\circ e_0(\gamma_y))^2-(s\circ e_0(\gamma))^2\big]+\frac{\theta}{b}\big(w\circ e_0(\gamma_y)-w\circ e_0(\gamma)\big),
\end{equation}
where, with a slight abuse of notation, we denoted by $s,w:\R^2\to \R$ the respective coordinate maps. On the other hand, recalling that $\Pi^*_y= \delta_{\gamma_y}$ for $\mu_1$-a.e.~$y\in\R$, we get  
\begin{equation}\label{eq:estimate2}
\begin{split}
    \int_{\R^2}\int_{\widetilde\Omega} \big[(s\circ e_0(\gamma_y))^2&-(s\circ e_0(\gamma))^2\big]\dd\Pi_y(\gamma)\dd\mu_1(y) \\
    &= \int_{\R^2}\int_{\widetilde\Omega} (s\circ e_0(\gamma))^2\dd\Pi^*_y(\gamma) \dd\mu_1(y) - \int_{\R^2}\int_{\widetilde\Omega} (s\circ e_0(\gamma))^2\dd\Pi_y(\gamma)\dd\mu_1(y)\\
    &= \int_{\R^2} s \dd(e_0)_\# \Pi^* - \int_{\R^2} s \dd (e_0)_\# \Pi = 0
\end{split}
\end{equation}
With an analogous computation, we obtain
\begin{equation}\label{eq:estimate3}
\begin{split}
    \int_{\R^2}\int_{\widetilde\Omega} \big(w\circ e_0(\gamma_y)-w\circ e_0(\gamma)\big)\dd\Pi_y(\gamma)\dd\mu_1(y) = 0.
\end{split}
\end{equation}
Combining \eqref{eq:estimate0}, \eqref{eq:estimate1}, \eqref{eq:estimate2} and \eqref{eq:estimate3}, gives
\begin{equation}
    \int_{\widetilde\Omega}\Ac\dd\Pi-\int_{\widetilde\Omega}\Ac\dd\Pi^* \geq 0.
\end{equation}
The assumption \eqref{eq:assumption} forces equality, therefore equality in \eqref{eq:estimate1} must hold for $\Pi_y$-a.e.~$\gamma$, for $\mu_1$-a.e.~$y$. Lemma~\ref{lem:actionestimate} then guarantees that $\Pi_y= \delta_{\gamma_y} = \Pi^*_y$ for $\mu_1$-a.e.~$y$, thus $\Pi=\Pi^*$.
\end{proof}

\begin{proposition}[Non-quadratic case of Proposition~\ref{kol:obstruction}]\label{kol:nonquadratic-obstruction}
Let $b\ne0$ and let $\psi:\R\to\R$ be a non-affine convex function that is not quadratic.
There exist $\lambda>0$, $\theta\ne0$, and a compact
rectangle $E\subset\R^2$ with $\Leb^2(E)>0$ such that,
setting
\begin{equation}\label{kol:family-endpoints2}
    \mu_0:=\frac{1}{\Leb^2(E)}\mathbbm1_E\Leb^2,\qquad\Pi^*:=\mathcal T_\#\mu_0,\qquad\mu_t:=(e_t)_\#\Pi^*=(T_t)_\#\mu_0,
\end{equation}
the plan $\Pi^*$ is the unique minimizer of \eqref{kol:dynamical-problem} with marginals $\mu_0,\mu_1$. It holds $\int_{\widetilde\Omega} \Ac \dd \Pi^*<\infty$ and there exists $L>0$ such that $\|\dot s_t\|_{L^\infty(0,1)}\le L$ for $\Pi^*$-almost every $\gamma=(s_t,w_t)\in \widetilde\Omega$. Moreover, $\mu_t$ is compactly supported and absolutely continuous for every $t\in [0,1]$, and
\[
    \Ent_M(\mu_{1/2})>\frac{\Ent_M(\mu_0)+\Ent_M(\mu_1)}{2}\qquad\text{for every }M>1.
\]
\end{proposition}

\begin{proof}
Since $\psi$ is non-quadratic, by Lemma~\ref{lem:quadratic-characterization}, there exist $p_0\in\R$ and $\theta\ne0$ such that
\[
    \frac{
        g(p_0+\theta)-2g(p_0+\theta/2)+g(p_0)
    }{\theta}>0,
\]
where $g:=\psi'_+$. By convexity of $\psi$, $g$ is right-continuous, therefore, the same holds for the function
\[
    \R\ni p\longmapsto
    \frac{g(p+\theta)-2g(p+\theta/2)+g(p)}{\theta}.
\]
We can consequently choose $\varepsilon>0$ and $\delta>0$ such that, setting $I=[p_0,p_0+\delta]$, we have
\begin{equation}\label{kol:positive-second-difference}
    \frac{g(p+\theta)-2g(p+\theta/2)+g(p)}{\theta}\geq\varepsilon,\qquad\text{for every }p\in I.
\end{equation}
Since $g$ is also locally bounded, we have
\[
    L:=\sup_{p\in I}\left|\frac{g(p+\theta/2)-g(p)}{\theta}\right|<\infty.
\]
Then, we consider the flux map $T$ as defined in \eqref{kol:map-definition}, associated with parameters $\lambda$, $\theta$, where
\[
    \lambda:=\frac{\varepsilon}{2(1+L^2)}>0.
\]
By Lemma~\ref{kol:maps-and-plans}, the corresponding maps $(T_t)_{t\in[0,1]}$ have Jacobian $\det DT_t(s,w)=J_t(\lambda s)$, where we recall that
\[
    J_t(p)
    =
    1+\frac{\lambda}{\theta}
       [g(p+\theta t)-g(p)]
    \geq1,\qquad\forall\,p\in\R^2.
\]
For every $p\in I$, a direct computation gives
\begin{equation}\label{kol:strict-jacobian-comparison}
\begin{split}
    J_1(p)-J_{1/2}(p)^2
    ={}& \frac{\lambda}{\theta}[g(p+\theta)-2g(p+\theta/2)+g(p)]-\frac{\lambda^2}{\theta^2}[g(p+\theta/2)-g(p)]^2\\
    \geq{}& \lambda\varepsilon-\lambda^2L^2    \geq\frac{\lambda\varepsilon}{2}>0.
\end{split}
\end{equation}
It follows that, for every $M>1$,
\begin{equation}\label{kol:strict-pointwise-comparison}
    J_{1/2}(p)^{1/M}<J_1(p)^{1/(2M)}\leq\frac{1+J_1(p)^{1/M}}{2}, \qquad\forall\,p\in I,
\end{equation}
where the last inequality follows from the arithmetic--geometric mean inequality.

Consider now the compact set $E\subset \R^2$, defined as
\[
    E=
    \left[
        \frac{p_0}{\lambda},
        \frac{p_0+\delta}{\lambda}
    \right]\times[0,1].
\]
Then, $\Leb^2(E)=\delta/\lambda>0$ and
$\lambda s\in I$ for every $(s,w)\in E$.
Consider the corresponding objects $\mu_0$, $\Pi^*$ and $(\mu_t)_{t\in [0,1]}$, defined as in \eqref{kol:family-endpoints2}. Proposition~\ref{kol:dynamic-optimality} guarantees that $\Pi^*$ is the unique minimizer of the dynamical optimal transport problem \eqref{kol:dynamical-problem}, for the marginals $\mu_0,\mu_1$. Lemma~\ref{kol:maps-and-plans} gives $\int_{\widetilde\Omega} \Ac \dd \Pi^*<\infty$ and a constant $L>0$ such that $\|\dot s_t\|_{L^\infty(0,1)}\le L$ for $\Pi^*$-almost every $\gamma=(s_t,w_t)\in \widetilde\Omega$. Now, fix $t\in[0,1]$. Then, since $T_t$ is a locally bi-Lipschitz bijection, the measure $\mu_t=(T_t)_\#\mu_0$ is compactly supported and absolutely continuous with respect to the Lebesgue measure $\Leb^2$. Denoting its density by $\rho_t$, the change
of variables formula and \eqref{kol:jacobian-rank-one} give
\begin{equation}\label{kol:exact-density}
    \rho_t(T_t(s,w))
    = \frac{\mathbbm1_E(s,w)}
         {\Leb^2(E)\det DT_t(s,w)}
    =\frac{\mathbbm1_E(s,w)}
         {\Leb^2(E)J_t(\lambda s)}  
    \qquad
    \text{for }\Leb^2\text{-a.e.~}(s,w)\in\R^2.
\end{equation}
 Moreover, for every $M>1$, using the change of variables once more, we compute
\begin{equation}\label{kol:area-entropy}
\begin{split}
    \Ent_M(\mu_t)&=-\int_{\R^2}\rho_t(y)^{1-1/M}\dd\Leb^2(y)=-\int_E\bigl[\Leb^2(E)J_t(\lambda s)\bigr]^{-1+1/M}J_t(\lambda s)\dd s\dd w\\
    &=-\bigl(\Leb^2(E)\bigr)^{-1+1/M}
       \int_E J_t(\lambda s)^{1/M}\dd s\dd w.
\end{split}
\end{equation}
Since $J_0=1$, this identity finally yields
\begin{multline*}
    \Ent_M(\mu_{1/2})-\frac{\Ent_M(\mu_0)+\Ent_M(\mu_1)}{2}\\=\bigl(\Leb^2(E)\bigr)^{-1+1/M}\int_E\left[\frac{1+J_1(\lambda s)^{1/M}}{2}-J_{1/2}(\lambda s)^{1/M}\right]\dd s\dd w>0.
\end{multline*}
The strict inequality above follows from \eqref{kol:strict-pointwise-comparison}, because $\lambda s\in I$ for every $(s,w)\in E$ and $\Leb^2(E)>0$. Since the parameters $\lambda,\theta$ and the set $E$ were chosen independently of $M$, so the conclusion holds for every $M>1$.
\end{proof}

\subsection{The quadratic case}

In this section, we prove the quadratic case of Proposition~\ref{kol:obstruction}. The strategy of its proof is substantially the same as the non-quadratic case, although the action and entropy comparisons need to be suitably modified. More precisely, we assume that $\psi:\R\to\R$ is quadratic, i.e.,
\begin{equation}
\label{eq:quadratic_psi}
 \psi(p)=\frac{k}{2}p^2+vp+C,\qquad\forall\,p\in\R,
\end{equation}
for some $k>0$ and $v,C\in\R$. Its convex conjugate is explicit and given by
\[
\psi^*(a)=\frac{(a-v)^2}{2k}-C,\qquad\forall\,a\in\R.
\]
Consequently, for every admissible curve
$\gamma(t)=(s_t,w_t)\in\widetilde\Omega$, we have
\begin{equation}\label{kol:quadratic-action}
 \begin{aligned}
 \Ac(\gamma)=\frac1{2k}\int_0^1(\dot s_t-v)^2\dd t-C=\frac1{2k}\int_0^1\dot s_t^{\,2}\dd t
   -\frac vk(s_1-s_0)+\frac{v^2}{2k}-C.
 \end{aligned}
\end{equation}
We define the flux map:
\begin{equation}
 T:[0,1] \times \R^2 \to \R^2, \qquad (t,s,w) \mapsto T_t(s,w):=\bigl(H_t(s),w+B_t(s)\bigr),\label{kol:map-definition2}
 \end{equation}
where
\begin{align}
 H_t(s,w) &:=s+\left(s+\frac wb\right)t+\frac12\left(s+\frac{2w}{b}\right)t^2, \label{kol:quadratic-x}\\
 B_t(s,w) &:=-b\int_0^tH_r(s,w)\dd r =-bst-\frac12(bs+w)t^2-\frac16(bs+2w)t^3.\label{kol:quadratic-z}
\end{align}
For every $x\in\R^2$, the curve $t\mapsto T_t(x)$ is an admissible starting at $x$. Thus, as in the previous section, $T$ induces a map $\mathcal T: \R^2 \to \widetilde\Omega$ with image in the set of admissible curves, defined as
 \begin{equation}
     \mathcal T(x)(t):=T_t(x),\qquad\forall\,t\in[0,1],\ x\in\R^2.
 \end{equation}
This map is continuous, endowing $\widetilde\Omega$ with the uniform topology, because its components are polynomials in $t$ whose coefficients depend linearly on $x$. \medskip

For the next result, we introduce the convex function $\Phi:\R^2\to\R$ as
\begin{equation}\label{kol:quadratic-potential}
 \Phi(s,w):=\frac1{2k}\left[
       \left(s+\frac wb\right)^2
       +\left(\frac wb\right)^2-2vs\right],\qquad\forall\,(s,w)\in\R^2.
\end{equation}

\begin{lemma}\label{kol:quadratic-action-estimate}
Let $x=(s,w)\in \R^2$ and let $\gamma:[0,1]\to \R^2$ be an admissible curve such that $\gamma(0)=(s',w')$ and $\gamma(1)=T_1(s,w)= \mathcal T(x)(1)$. Then, we have
\begin{equation}\label{kol:quadratic-action-inequality}
 \Ac(\gamma)-\Ac(\mathcal T(x))\ge\Phi(s,w)-\Phi(s',w'),
\end{equation}
and equality holds if and only if $\gamma=\mathcal T(x)$.
\end{lemma}

\begin{proof}
The inequality is immediate if $\Ac(\gamma)=+\infty$, we can therefore assume that $\Ac(\gamma)<\infty$. Write $\gamma(t)=(s_t,w_t)\in\widetilde\Omega$ and apply \eqref{kol:path-moments} to the admissible curves $\gamma$ and
$\mathcal T(x)$, obtaining
\begin{equation}\label{kol:quadratic-moment-differences}
 \begin{aligned}
 \int_0^1\bigl[\dot s_t-\partial_tH_t(s,w)\bigr]\dd t =s-s', \qquad\int_0^1t\bigl[\dot s_t-\partial_tH_t(s,w)\bigr]\dd t =\frac{w-w'}{b}.
 \end{aligned}
\end{equation}
Moreover, observe that, for every $t\in[0,1]$, 
\[
\begin{aligned}
(\dot s_t-v)^2-\bigl(\partial_tH_t(s,w)-v\bigr)^2
={}2\bigl[\partial_tH_t(s,w)-v\bigr] \bigl[\dot s_t-\partial_tH_t(s,w)\bigr]+\bigl[\dot s_t-\partial_tH_t(s,w)\bigr]^2.
\end{aligned}
\]
As a consequence, the difference of the actions is 
\[
 \begin{aligned}
 \Ac(\gamma)-\Ac(\mathcal T(x)) &= \frac1{2k}\int_0^1 \bigl[(\dot s_t-v)^2-(\partial_tH_t(s,w)-v)^2\bigr]\dd t\\
       &={}\frac1k\int_0^1\bigl[\partial_tH_t(s,w)-v\bigr]\bigl[\dot s_t-\partial_tH_t(s,w)\bigr]\dd t+\frac1{2k}\int_0^1\bigl[\dot s_t-\partial_tH_t(s,w)\bigr]^2\dd t\\
     &={}\left(s+\frac wb-v\right)\frac{s-s'}{k}+\left(s+\frac{2w}{b}\right)\frac{w-w'}{kb}+\frac1{2k}\int_0^1\bigl[\dot s_t-\partial_tH_t(s,w)\bigr]^2\dd t,
 \end{aligned}
\]
where the last equality follows by substituting the explicit value of $\partial_tH_t(s,w)$ and using \eqref{kol:quadratic-moment-differences}.
On the other hand, convexity of $\Phi$ gives
\[
 \begin{aligned}
 \Phi(s,w)-\Phi(s',w')&\le\partial_s\Phi(s,w)(s-s')+\partial_w\Phi(s,w)(w-w')\\
 &=\frac1k\left(s+\frac wb-v\right)(s-s')+\frac1k\left(s+\frac{2w}{b}\right)\frac{w-w'}{b}.
 \end{aligned}
\]
The combination of the last two formulas proves \eqref{kol:quadratic-action-inequality}. We now study the equality case. If equality holds in \eqref{kol:quadratic-action-inequality}, we must have
\[
 \dot s_t=\partial_tH_t(s,w)
 \qquad\text{for a.e.~}t\in[0,1].
\]
As the curves $s_t$ and $H_t(s)$ have the same endpoint by assumption, we can conclude that $s_t=H_t(s)$ for every $t\in [0,1]$. The second identity in \eqref{kol:quadratic-moment-differences} now
gives $w'=w$, then from the admissibility of $\gamma$ we deduce
\[
 w_t=w-b\int_0^tH_r(s)\dd r=w+B_t(s),
 \qquad \text{for every }t\in [0,1].
\] 
We have then proved that, in order to have equality in \eqref{kol:quadratic-action-inequality} we must have $\gamma=\mathcal T(x)$. To conclude the proof, we observe that equality in \eqref{kol:quadratic-action-inequality} holds trivially when $\gamma=\mathcal T(x)$.
\end{proof}

\begin{proposition}[Quadratic case of Proposition~\ref{kol:obstruction}]\label{kol:quadratic-obstruction}
Let $E=[0,1]^2$ and define
\begin{equation}\label{kol:quadratic-endpoints}
 \mu_0:=\mathbbm1_E\Leb^2,\qquad
 \Pi^*:=\mathcal T_\#\mu_0, \qquad \mu_t:=(e_t)_\#\Pi^*.
\end{equation}
For every $k>0$ and $v,C\in\R$, $\Pi^*$ is the unique minimizer of \eqref{kol:dynamical-problem} with $\psi$ as in \eqref{eq:quadratic_psi}. It holds $\int_{\widetilde\Omega} \Ac \dd \Pi^*<\infty$ and there exists $L>0$ such that $\|\dot s_t\|_{L^\infty(0,1)}\le L$ for $\Pi^*$-a.e.~$\gamma=(s_t,w_t)\in \widetilde\Omega$. Moreover, $\mu_t$ is compactly supported and absolutely continuous for every $t\in[0,1]$, and
\[
    \Ent_M(\mu_{1/2})>\frac{\Ent_M(\mu_0)+\Ent_M(\mu_1)}{2},\qquad\text{for every }M>1.
\]
\end{proposition}

\begin{proof}
Note that for every $x=(s,w)\in E$ and every $t\in[0,1]$,
\[
 |\partial_tH_t(s,w)|
 \le |s|(1+t)+\frac{|w|}{|b|}(1+2t)
 \le 2+\frac3{|b|}=:L,
\]
hence
\[
 |\Ac(\mathcal T(x))|
 \le \int_0^1 |\psi^*(\partial_tH_t(s,w))|\dd t
 \le \frac{(L+|v|)^2}{2k}+|C|.
\]
This shows that $\int_{\widetilde\Omega} \Ac \dd \Pi^*<\infty$ and $\|\dot s_t\|_{L^\infty(0,1)}\le L$ for $\Pi^*$-a.e.~$\gamma=(s,w)\in \widetilde\Omega$. Furthermore, observe that the maps $T_t$ are linear, with differential 
\begin{equation}\label{kol:quadratic-matrix-entries}
 DT_t(x) = 
 \begin{pmatrix}
 1+t+\frac12t^2&\frac{t+t^2}{b}\\[0.5em]
 -b\left(t+\frac12t^2+\frac16t^3\right)&1-\frac12t^2-\frac13t^3
 \end{pmatrix},\qquad\forall\,x\in\R^2.
\end{equation}
Their Jacobians therefore are 
\begin{equation}\label{kol:quadratic-jacobian}
 J_t(x):=\det DT_t(x)
 =1+t+t^2+\frac23t^3+\frac1{12}t^4>0
 \qquad\forall\,t\in[0,1],\, x\in\R^2.
\end{equation}
In particular, the map $T_t$ is invertible for every $t\in[0,1]$.

We proceed to prove optimality and uniqueness of $\Pi^*$. To this aim, take any dynamical plan $\Pi \in \mathcal P (\widetilde\Omega)$ having $\mu_0$ and $\mu_1$ as marginals and such that 
\begin{equation}\label{eq:assumption2}
    \int_{\widetilde\Omega}\Ac\dd\Pi \leq \int_{\widetilde\Omega}\Ac\dd\Pi^*.
\end{equation}
We are going to prove that $\Pi=\Pi^*$. We showed that $\int_{\widetilde\Omega} \Ac \dd \Pi^*<\infty$, therefore $\Pi$ is concentrated on admissible curves. Call $\mathfrak p:=T_1^{-1}\circ e_1$ and observe that 
\begin{equation}\label{eq:pushforward}
    \mathfrak p_\#\Pi=(T_1^{-1})_\#\mu_1=\mu_0=(e_0)_\#\Pi,\qquad\text{and}\qquad (\mathcal T\circ \mathfrak p)_\#\Pi=\Pi^*.
\end{equation}
Moreover, since $e_1(\mathcal T\circ \mathfrak p)(\gamma)=\gamma(1)$, Lemma~\ref{kol:quadratic-action-estimate} gives
\[
 \Ac(\gamma)-\Ac(\mathcal T(\mathfrak p(\gamma)))
 -\Phi(\mathfrak p(\gamma))+\Phi(e_0(\gamma))\ge0, \qquad \text{for $\Pi$-a.e.~$\gamma$}.
\]
Combing this with the pushforward identities \eqref{eq:pushforward}, we get
\begin{equation}\label{kol:quadratic-dynamical-gap}
 \begin{aligned}
 \int_{\widetilde\Omega}\Ac\dd\Pi-\int_{\widetilde\Omega}\Ac\dd\Pi^*=\int_{\widetilde\Omega}\bigl[\Ac(\gamma)-\Ac(\mathcal T(\mathfrak p(\gamma)))-\Phi(\mathfrak p(\gamma))+\Phi(e_0(\gamma))\bigr]\dd\Pi(\gamma)\ge0.
 \end{aligned}
\end{equation}
Then, the assumption \eqref{eq:assumption2} forces equality, therefore the integrand in \eqref{kol:quadratic-dynamical-gap} vanishes $\Pi$-almost everywhere. The equality statement in Lemma~\ref{kol:quadratic-action-estimate}
then implies that $\gamma=\mathcal T(\mathfrak p(\gamma))$ for $\Pi$-a.e.~$\gamma\in\widetilde\Omega$, thus $\Pi=(\mathcal T\circ \mathfrak p)_\#\Pi=\Pi^*$ and $\Pi^*$ is the unique minimizer of \eqref{kol:dynamical-problem}, as claimed.

Since $\Leb^2(E)=1$, for every $t\in[0,1]$, we have $\mu_t=J_t^{-1}\cdot\mathbbm1_{T_t(E)}\Leb^2$. This shows that $\mu_t$ is
compactly supported and absolutely continuous for every $t\in [0,1]$. Moreover, it gives
\begin{equation}\label{kol:quadratic-entropy}
 \Ent_M(\mu_t)=-\int_{T_t(E)}J_t^{-1+1/M}\dd\Leb^2 =-J_t^{1/M},\qquad\forall\,t\in[0,1].
\end{equation}
Explicit computations using \eqref{kol:quadratic-jacobian} show that $J_0=1$, $J_{1/2}=\frac{353}{192}$ and $J_1=\frac{15}{4}$, thus $J_1-J_{1/2}^2>0$. Then, for any $M>1$, the arithmetic--geometric mean inequality gives 
\[
 J_{1/2}^{1/M} <J_1^{1/(2M)}\le\frac{1+J_1^{1/M}}2.
\]
Recalling \eqref{kol:quadratic-entropy}, we can then conclude that, for every $M>1$ it holds
\begin{equation*}
 \Ent_M(\mu_{1/2})
 -\frac{\Ent_M(\mu_0)+\Ent_M(\mu_1)}2
 =\frac{1+J_1^{1/M}}2-J_{1/2}^{1/M}>0.
\end{equation*}
\end{proof}

\subsection{Extension to higher dimensions}\label{sec:additionalcoordinates}

In this section, we extend the statement of Proposition~\ref{kol:obstruction} to higher dimensional dynamical optimal transport problems. This will allow to apply the results of this section to the limit dynamical optimal transport problem obtained in Section \ref{sec:action-tangent-transfer}. \medskip

As before, we fix $b\ne0$ and a non-affine convex function $\psi:\R\to\R$. Moreover, we take two nonnegative integers $r$ and $m$. If $m>0$, fix also a positive-definite symmetric $m\times m$ matrix $C$. Extending the notation used above, points in $\R^{2+r+m}$ will be parametrized with coordinates $(s,w,\xi,\zeta)$, with $s,w\in \R$, $\xi\in\R^r$ and $\zeta\in\R^m$. 

Setting $\widehat\Omega:=C([0,1];\R^{2+r+m})$, a curve $\Gamma(t)=(s_t,w_t,\xi_t,\zeta_t)\in\widehat\Omega$ is admissible if it is absolutely continuous and satisfies
\begin{equation}\label{eq:admissiblity}
    \dot w_t=-bs_t,\quad \dot\xi_t=0,\qquad\text{for a.e.~}t\in[0,1].
\end{equation}
Introduce the action functional $\widehat\Ac:\widehat\Omega \to \R\cup \{+\infty\}$ as
\begin{equation}\label{kol:actionhat}
 \widehat\Ac(\gamma)=
 \begin{cases}
 \displaystyle\int_0^1\left[\psi^*(\dot s_t)+\frac12\langle C\dot\zeta_t,\dot\zeta_t\rangle\right]\dd t,
   &\text{if }\gamma\text{ is admissible},\\
 +\infty,&\text{otherwise}.
 \end{cases}
\end{equation}
When $m=0$, the formula above should be interpreted by ignoring the second term of the integrand. The functional $\widehat{\Ac}$ is lower semicontinuous with respect to uniform convergence, as a consequence of Lemma~\ref{kol:action-regularity} and the fact that the admissibility constraints are stable with respect to uniform convergence in $\widehat\Omega$. In particular, $\widehat{\Ac}$ is Borel measurable and bounded below by $-\psi(0)$. Given marginals $\widehat\mu_0,\widehat\mu_1\in \mathcal P(\R^{2+r+m})$, we study the dynamical optimal transport problem associated with $\widehat\Ac$, which consists in
\begin{equation}\label{kol:dynamical-problem-hat}
 \inf\left\{\int_{\widehat\Omega}\widehat\Ac\dd\widehat\Pi: \widehat\Pi\in\mathcal P(\widehat\Omega),\,(e_0)_\#\widehat\Pi=\widehat\mu_0,\,(e_1)_\#\widehat\Pi=\widehat\mu_1\right\}.
\end{equation}
In the sequel, with a slight abuse of notation, we denote by $e_t$ the evaluation at time $t\in[0,1]$ of curves belonging either to $\widetilde\Omega$ or to $\widehat\Omega$, whenever no ambiguity arises.

\begin{proposition}\label{kol:spectators}
Let $b\ne0$ and let $\psi:\R\to\R$ be a non-affine convex function. There are compactly supported and absolutely continuous probability measures $\widehat\mu_0,\widehat\mu_1\in \mathcal P(\R^{2+r+m})$, such that \eqref{kol:dynamical-problem-hat}, with marginals $\widehat\mu_0,\widehat\mu_1$, has a unique minimizer $\widehat\Pi^*\in \mathcal P(\widehat \Omega)$, with $\int_{\widehat\Omega} \widehat\Ac \dd \widehat\Pi^*<\infty$. Moreover, there exists $L>0$ such that, for $\widehat\Pi^*$-almost every $\Gamma=(s_t,w_t,\xi_t,\zeta_t)\in \widehat\Omega$, we have
\begin{equation}
\label{eq:properties_minimizer_plan}
    |\dot s_t|\le L,\quad \dot\xi_t=\dot\zeta_t=0,\qquad\text{for a.e.~}t\in[0,1].
\end{equation}
Finally, $\widehat\mu_t:= (e_t)_\# \widehat \Pi^*$ is compactly supported and absolutely continuous for all $t\in [0,1]$, and
\begin{equation}\label{eq:entinR2rm}
    \Ent_M(\widehat\mu_{1/2}\,|\, \Leb^{2+r+m})
    >
    \frac{\Ent_M(\widehat\mu_0\,|\, \Leb^{2+r+m})+\Ent_M(\widehat\mu_1\,|\, \Leb^{2+r+m})}{2},
    \qquad\text{for every }M>1.
\end{equation}
\end{proposition}

\begin{proof}
Consider the probability measures $\mu_0,\mu_1 \in \mathcal{P}(\R^2)$ and $\Pi^*\in \mathcal P (\widetilde\Omega)$ obtained by applying Proposition~\ref{kol:obstruction} to the given $b$ and $\psi$. If $r+m>0$, take a compact set $B\subset\R^{r+m}$ with $\Leb^{r+m}(B)=1$ and set $\sigma:=\mathbbm1_B\Leb^{r+m}$. In this case, we select the compactly supported and absolutely continuous marginals $\widehat\mu_0:=\mu_0\otimes\sigma,\,\widehat\mu_1:=\mu_1\otimes\sigma\in \mathcal P(\R^{2+r+m})$. If instead $r+m=0$, we simply set $\widehat\mu_0:=\mu_0$ and $\widehat\mu_1:=\mu_1$.

Define the continuous map $\iota:\widetilde\Omega\times\R^{r+m}\longrightarrow\widehat\Omega$ by
\[
\iota(\gamma,y)(t)=(\gamma(t),y),\qquad \forall\,t\in[0,1],\, (\gamma,y)\in \widetilde\Omega\times\R^{r+m},
\]
and set $\widehat\Pi^*:=\iota_\#(\Pi^*\otimes\sigma) \in \mathcal P(\widehat \Omega)$. Writing $\mu_t:=(e_t)_\#\Pi^*$, for every $t\in[0,1]$, we have
\[
 \widehat\mu_t=(e_t)_\#\widehat\Pi^*
 =\mu_t\otimes\sigma.
\]
In particular, $\widehat\Pi^*$ has marginals $\widehat\mu_0$, $\widehat\mu_0$ as required. We claim that $\widehat\Pi^*$ is the unique minimizer of \eqref{kol:dynamical-problem-hat} and has the desired properties. By definition of $\iota$, for every admissible curve $\gamma\in\widetilde\Omega$ and every $y\in\R^{r+m}$, the curve $\iota(\gamma,y)$ is admissible with $\widehat{\Ac}(\iota(\gamma,y))=\Ac(\gamma)$. Consequently,
\[
\int_{\widehat\Omega}\widehat{\Ac}\dd\widehat\Pi^*=\int_{\widetilde\Omega}\Ac\dd\Pi^*=:a_*<\infty.
\]
 Let $\widehat\Pi\in\mathcal P(\widehat\Omega)$ be a dynamical plan having $\widehat\mu_0$ and $\widehat\mu_1$ as marginals, and such that
\[
 \int_{\widehat\Omega}\widehat{\Ac}\dd\widehat\Pi\le a_*.
\]
We are going to prove that $\widehat\Pi=\widehat\Pi^*$. Since $\int_{\widehat\Omega}\widehat{\Ac}\dd\widehat\Pi<\infty$, the plan $\widehat\Pi$ is concentrated on admissible curves. When $r>0$, such admissibility constraint implies that $\dot\xi_t=0$ for a.e.~$t\in[0,1]$ and $\widehat\Pi$-a.e.~curve. Call $\mathscr P:\widehat \Omega \to \widetilde\Omega$ be the map which projects curves onto the first two coordinates of $\R^{2+r+m}$ and let $\Pi:=\mathscr P_\#\widehat\Pi$. Then, we have $(e_0)_\#\Pi=\mu_0$ and $(e_1)_\#\Pi=\mu_1$.
Thus, the optimality of $\Pi^*$ and the positive definiteness of $C$ give
\[
 \begin{aligned}
 0\ge\int_{\widehat\Omega}\widehat{\Ac}\dd\widehat\Pi-a_*=\left(\int_{\widetilde\Omega}\Ac\dd\Pi-a_*\right)+\frac12\int_{\widehat\Omega}\int_0^1\langle C\dot\zeta_t,\dot\zeta_t\rangle\dd t\dd\widehat\Pi(\Gamma)\ge0.
 \end{aligned}
\]
Note that, when $m=0$, the last equation must be interpreted by ignoring the term depending on $C$. Then, both terms in the last expression must vanish. On the one hand, we obtain 
\begin{equation}\label{eq:optforPi}
    \int_{\widetilde\Omega}\Ac\dd\Pi=a_*.
\end{equation}
On the other hand, when $m>0$, we deduce that $\dot\zeta_t=0$ for a.e.~$t\in[0,1]$ and $\widehat\Pi$-a.e.~curve. 

Consider the map 
\begin{equation}
    \mathscr Q: \widehat \Omega \to \R^{r+m}, \qquad \Gamma=(s_t,w_t,\xi_t,\zeta_t)\mapsto (\xi_0,\zeta_0).
\end{equation}
Observe that $\mathscr Q_\# \widehat\Pi = \sigma$ and consider the disintegration $(\widehat\Pi_y)_{y\in \R^{r+m}}$ of $\widehat\Pi$ with respect to $\mathscr Q$, so that $\widehat\Pi =\int \widehat\Pi_y \dd  \sigma(y)$. Calling $\Pi_y:= \mathscr P_\# \widehat\Pi_y\in \mathcal{P}(\widetilde\Omega)$ for every $y\in \R^{r+m}$, we observe that $\widehat\Pi_y=\iota(\cdot,y)_\#\Pi_y$, for $\sigma$-a.e.~$y\in\R^{r+m}$, since the conclusions of the previous paragraph ensure that, for $\sigma$-a.e.~$y$, $\widehat\Pi_y$ is concentrated on admissible curves $\Gamma = (\gamma_t,\xi_t,\zeta_t)\in\widehat\Omega$, with the property that $(\xi_t,\zeta_t)= y$, for every $t\in[0,1]$. Hence,
\[
 \widehat\Pi=\int_{\R^{r+m}}\iota(\,\cdot\,,y)_\#\Pi_y\dd\sigma(y)\qquad\text{and} \qquad\Pi=\int_{\R^{r+m}}\Pi_y\dd\sigma(y).
\]
Therefore, for $i=0,1$, the endpoint marginal constraints give
\[
 \mu_i\otimes\sigma=\int_{\R^{r+m}}\bigl((e_i)_\#\Pi_y\otimes\delta_y\bigr)\dd\sigma(y).
\]
By uniqueness of the disintegration, it follows that $(e_0)_\#\Pi_y=\mu_0$, $(e_1)_\#\Pi_y=\mu_1$ for $\sigma$-a.e.~$y\in\R^{r+m}$. Thus, almost every $\Pi_y$ is a competitor for the dynamical optimal transport problem \eqref{kol:dynamical-problem}, which has $\Pi^*$ as minimizer. Hence,
\begin{equation} \label{eq:projectopt}
 \int_{\widetilde\Omega}\Ac\dd\Pi_y\ge a_*, \qquad \text{for $\sigma$-a.e.~$y\in\R^{r+m}$}.
\end{equation}
Recalling \eqref{eq:optforPi}, we have
\[
 0=\int_{\widetilde\Omega}\Ac\dd\Pi-a_*=\int_{\R^{r+m}}\left[\int_{\widetilde\Omega}\Ac\dd\Pi_y-a_*\right]d\sigma(y).
\]
Note that the integrand is nonnegative by \eqref{eq:projectopt}, so it must vanish for $\sigma$-a.e.~$y\in\R^{r+m}$. By the uniqueness of the minimizer $\Pi^*$ given in Proposition~\ref{kol:obstruction}, we get that $\Pi_y=\Pi^*$ for $\sigma$-a.e.~$y$.
As a consequence, we obtain
\[
 \widehat\Pi=\int_{\R^{r+m}}\iota(\,\cdot\,,y)_\#\Pi^*\dd\sigma(y)=\iota_\#(\Pi^*\otimes\sigma)=\widehat\Pi^*.
\]
This concludes the proof of optimality and uniqueness for $\widehat\Pi^*$.

We now proceed to verify the remaining properties. By Proposition~\ref{kol:obstruction}, the measure $\mu_t$ is compactly supported and absolutely continuous for every $t\in[0,1]$. By definition, $\sigma$ is also compactly supported and absolutely continuous, thus the same holds for $\widehat\mu_t=\mu_t\otimes\sigma$, for every $t\in[0,1]$. In particular, calling $\rho_t$ the density of $\mu_t$ with respect to $\Leb^2$, we have
\[
 \widehat\mu_t=\rho_t(s,w)\mathbbm1_B(\xi,\zeta)\Leb^{2+r+m}.
\]
Then, for every $M>1$ we have
\begin{equation}\label{kol:product-entropy}
 \begin{aligned}
 \Ent_M(\widehat\mu_t\,|\, \Leb^{2+r+m})=-\int_{\R^2}\int_B\rho_t(s,w)^{1-1/M}\dd\Leb^{r+m}\dd\Leb^2=-\int_{\R^2}\rho_t^{\,1-1/M}\dd\Leb^2=\Ent_M(\mu_t\,|\, \Leb^{2}).
 \end{aligned}
\end{equation}
Combining this with the entropy inequality \eqref{eq:entinR2} of Proposition~\ref{kol:obstruction}, yields \eqref{eq:entinR2rm}.

 Finally, the properties \eqref{eq:properties_minimizer_plan} of $\widehat \Pi^*$ can be easily proven. On the one hand, we have shown that, for  $\widehat \Pi^*$-a.e.~$\Gamma=(s_t,w_t,\xi_t,\zeta_t)\in \widehat\Omega$, $\dot\xi_t=\dot\zeta_t=0$ for a.e.~$t\in[0,1]$, as $\widehat \Pi^*$ is a minimizer for \eqref{kol:dynamical-problem-hat}. On the other hand, by definition $\widehat\Pi^*=\iota_\#(\Pi^*\otimes\sigma)$, thus Proposition~\ref{kol:obstruction} ensures the existence of a constant $L>0$ such that, for $\widehat\Pi^*$-a.e.~curve, $|\dot s_t|\le L$ for a.e.~$t\in[0,1]$.
\end{proof}

\section{Failure of the CD condition in the \texorpdfstring{$n$}{n}-Heisenberg groups}
\label{sec:completion}

In this section we conclude the proof of Theorem~\ref{thm:main1}, combining the results of Sections \ref{sec:convex}, \ref{sec:action-tangent-transfer} and \ref{kol:section}. The blow-up system provided by Proposition~\ref{prop:tangent} determines a limit dynamical problem as in Section~\ref{sec:action-tangent-transfer}. We introduce the notion of admissible change of coordinates to relate this problem to the models studied in Section~\ref{kol:section} and obtain marginal measures admitting a unique optimal plan along which the R\'enyi entropy is not convex. Under the $\CD(0,N)$ assumption, this contradicts Corollary~\ref{cor:action-unique-minimizer}.

\bigskip

Set $d:=2n$, $D:=d+1$, $L:=\|\cdot\|^2/2$, $K:=L^*=\|\cdot\|_*^2/2$, where $\|\cdot\|$ is the reference norm on generating the sub-Finsler distance $\di_{SF}$ on $\mathbb H^n$. Let $(p,v,(r_j),(\delta_j))$ be a convergent blow-up system for $K$, with limit $(K_\infty,\delta_\infty)$. We consider the $\infty$-dynamical optimal transport problem as in Definition~\ref{def:associated-dynamical-problem}. For the reader's convenience, we recall
the problem and the related notation.

Call $\Omega:=C([0,1];\R^D)$, endowed with the uniform topology. For every $t\in[0,1]$, let $e_t:\Omega\to\R^D$ be the evaluation map $e_t(\gamma)=\gamma(t)$. A curve $\gamma=(X_t,W_t)\in\Omega$, with $X_t\in\R^d$ and $W_t\in\R$, is admissible if it is absolutely continuous and satisfies
\begin{equation}\label{eq:completion-dynamics}
 \dot W_t=-\omega(v,X_t)+\frac{\delta_\infty}{2}\omega(X_t,\dot X_t),\qquad\text{for a.e.~}t\in[0,1].
\end{equation}
Writing $L_\infty:=K_\infty^*$, we have that $\Ac_\infty:\Omega\to[0,+\infty]$
is given by
\[
 \Ac_\infty(\gamma)=
 \begin{cases}
 \displaystyle\int_0^1L_\infty(\dot X_t)\dd t, &\text{if }\gamma=(X_t,W_t)\text{ is admissible},\\
 +\infty,&\text{otherwise}.
 \end{cases}
\]
Given two probability measures $\nu_0,\nu_1\in\mathcal P(\R^D)$, the $\infty$-dynamical optimal transport problem between these marginals is
\begin{equation}\label{eq:completion-dynamical-problem}
 \inf\left\{ \int_\Omega\Ac_\infty\dd\Pi:\Pi\in\mathcal P(\Omega),\, (e_0)_\#\Pi=\nu_0,\,(e_1)_\#\Pi=\nu_1 \right\}.
\end{equation}
In this whole section, for $M>1$ we denote by $S_M(\cdot)=S_M(\,\cdot\,|\Leb^D)$ the R\'enyi entropy functional with respect to Lebesgue measure $\Leb^D$.

\subsection{Admissible change of coordinates}\label{sec:admissiblechange}

\begin{definition}\label{def:completion-coordinate-change}
Let $\widehat\Ac:\Omega\to\R\cup\{+\infty\}$ be a Borel action functional bounded below. A family $(\Theta_t)_{t\in[0,1]}$ is called an admissible change of coordinates from $\widehat\Ac$ to $\Ac_\infty$ if the following conditions hold:
\begin{enumerate}[label=\textup{(\roman*)}]
\item For every $t\in[0,1]$, the map $\Theta_t:\R^D\to\R^D$ is a $C^1$ diffeomorphism. Moreover, there exists a constant $a>0$ such that $|\det D\Theta_t(y)|=a$, for every $t\in[0,1]$ and $y\in\R^D$.
\item The maps $(t,y)\longmapsto\Theta_t(y)$ and $(t,z)\longmapsto\Theta_t^{-1}(z)$ are continuous.
\item The induced map on curves $\Theta:\Omega\to\Omega$, defined as $\Theta(\Gamma)(t):=\Theta_t(\Gamma(t))$, for every $t\in[0,1]$, $\Gamma\in\Omega$, satisfies $\Ac_\infty(\Theta(\Gamma))=\widehat\Ac(\Gamma)$ for every $\Gamma\in\Omega$.
\end{enumerate}
\end{definition}

\begin{lemma}\label{lem:completion-coordinates} 
Let $\widehat\Ac:\Omega\to\R\cup\{+\infty\}$ be a Borel action functional bounded below and let $(\Theta_t)_{t\in[0,1]}$ be an admissible change of coordinates from $\widehat\Ac$ to $\Ac_\infty$, with constant Jacobian determinant $a>0$ as in Definition \ref{def:completion-coordinate-change}(i).
Then $\Theta:\Omega\to\Omega$ is a homeomorphism.

Given $\widehat\nu_0,\widehat\nu_1\in\mathcal P(\R^D)$, a plan $\widehat\Pi \in \mathcal{P}(\Omega)$ is optimal for the dynamical problem
\begin{equation}\label{eq:completion-comparison-problem}
 \inf\left\{\int_{\Omega}\widehat\Ac\dd\widehat\Pi:\widehat\Pi\in\mathcal P(\Omega),\,(e_0)_\#\widehat\Pi=\widehat\nu_0,\, (e_1)_\#\widehat\Pi=\widehat\nu_1 \right\}.
\end{equation}
if and only if $\Pi:=\Theta_\#\widehat\Pi$ is optimal for the problem \eqref{eq:completion-dynamical-problem}, with marginals $\nu_0:=(\Theta_0)_\#\widehat\nu_0$ and $\nu_1:=(\Theta_1)_\#\widehat\nu_1$. Moreover, for every corresponding pair of plans $\widehat\Pi$ and $\Pi:=\Theta_\#\widehat\Pi$, we have 
\begin{equation}
\label{eq:equality_total_actions}
\int_{\Omega}\Ac_\infty\dd\Pi=\int_{\Omega}\widehat\Ac\dd\widehat\Pi.
\end{equation}
Finally, writing $\widehat\nu_t:=(e_t)_\#\widehat\Pi$ and $\nu_t:=(e_t)_\#\Pi$ for $t\in[0,1]$, we have $\nu_t=(\Theta_t)_\#\widehat\nu_t$ and $\Ent_M(\nu_t)=a^{1/M}\Ent_M(\widehat\nu_t)$, for every $M>1$.
\end{lemma}

\begin{proof}
Since $\Theta_t$ is a $C^1$ diffeomorphism at every time $t\in[0,1]$, $\Theta$ is invertible, with inverse $\Theta^{-1}(\gamma)(t)=\Theta_t^{-1}(\gamma(t))$, for every $\gamma\in\Omega$ and $t\in[0,1]$. Note that both $\Theta$ and $\Theta^{-1}$ take continuous curves to continuous curves by Definition~\ref{def:completion-coordinate-change}(ii). Now, let $(\Gamma_j)_{j\in \N} \subset \Omega$ be a sequence converging uniformly to $\Gamma_\infty\in \Omega$. Let $C\subset\R^D$ be a compact set containing $\Gamma_j([0,1])$ for every $j\in \N \cup \{\infty\}$, then the uniform continuity of $(t,y)\mapsto\Theta_t(y)$ on $[0,1]\times C$ gives
\[
 \|\Theta(\Gamma_j)-\Theta(\Gamma_\infty)\|_\infty=\sup_{t\in[0,1]}|\Theta_t(\Gamma_j(t))-\Theta_t(\Gamma_\infty(t))|\xrightarrow{j\to\infty}0.
\]
This shows the continuity of $\Theta$ in the uniform topology. An analogous argument proves continuity of $\Theta^{-1}$ in the uniform topology, thus $\Theta$ is a homeomorphism.

Let $\Pi,\widehat\Pi\in\mathcal P(\Omega)$ be a pair of plans such that $\Pi=\Theta_\#\widehat\Pi$. For all $t\in[0,1]$, by definition, we have $e_t\circ\Theta=\Theta_t\circ e_t$, thus the identity $\nu_t=(\Theta_t)_\#\widehat\nu_t$ is easily verified. Evaluating the latter identity at $t=0,1$ and since $\Theta$ is a homeomorphism, we see that $\widehat\Pi$ is a competitor for \eqref{eq:completion-comparison-problem}, if and only if $\Pi=\Theta_\#\widehat\Pi$ is a competitor for \eqref{eq:completion-dynamical-problem}. Moreover, by Definition~\ref{def:completion-coordinate-change}(iii), we obtain
\begin{align*}
 \int_{\Omega}\Ac_\infty\dd\Pi= \int_{\Omega}\Ac_\infty\dd\Theta_\#\widehat\Pi=\int_{\Omega} \Ac_\infty(\Theta(\Gamma))\dd\widehat\Pi(\Gamma)=\int_{\Omega}\widehat\Ac\dd\widehat\Pi.
\end{align*}
This shows that $\widehat\Pi$ is optimal for \eqref{eq:completion-comparison-problem} if and only if $\Pi$ is optimal for \eqref{eq:completion-dynamical-problem}, as well as \eqref{eq:equality_total_actions}.

For any $t\in[0,1]$, write $\widehat\nu_t=\widehat\rho_t\Leb^D+\widehat\nu_t^{\mathrm s}$ and $\nu_t=\rho_t\Leb^D+\nu_t^{\mathrm s}$, with $\widehat\nu_t^{\mathrm s}, \nu_t^{\mathrm s}\perp\Leb^D$. Recall that $\nu_t=(\Theta_t)_\#\widehat\nu_t$ and that $\Theta_t$ is a $C^1$ diffeomorphism with $|\det D\Theta_t|\equiv a>0$. In particular, $\Theta_t$ maps $\Leb^D$-null sets to $\Leb^D$-null sets, hence $\nu_t^{\mathrm s}=(\Theta_t)_\#\widehat\nu_t^{\mathrm s}$. Moreover, a change of variables gives $\widehat\rho_t(y)=a\,\rho_t(\Theta_t(y))$ for $\Leb^D$-a.e.~$y\in \R^D$.
Consequently, for every $M>1$ we have
\begin{multline}
S_M(\nu_t)=-\int_{\mathbb R^D}\rho_t(x)^{1-1/M}\dd x=-a\int_{\mathbb R^D}
       \rho_t(\Theta_t(y))^{1-1/M}\dd y\\
       =-a^{1/M}\int_{\mathbb R^D}
       \widehat\rho_t(y)^{1-1/M}\dd y=a^{1/M}S_M(\widehat\nu_t).
\end{multline}
\end{proof}

 Proposition~\ref{prop:tangent} finds a blow-up system converging to $(K_\infty,\delta_\infty)$ and identifies two possible behaviors. In each of these two cases, we build an admissible change of coordinates from the model problem of Section~\ref{kol:section} to the dynamical problem associated with the limit. Recall that $\omega$ is the bilinear form in the Heisenberg group law, i.e.~$\omega(x,y)=\langle Jx,y\rangle$ with $J(a,b)=(-b,a)$.

\begin{lemma}\label{lem:rankonecontradiction}
Let $\psi:\R\to\R$ be a convex and non-affine function. Suppose there exists a unit vector $e\in\R^d$ such that, $b:=\omega(v,e)\ne0$ and
\[
 K_\infty(\eta)=\psi(\langle e,\eta\rangle),\qquad\forall\, \eta\in\R^d.
\]
Let $\widehat\Ac$ be the action on $\Omega$, with the given $b,\psi$ and with $r:=d-1$, $m:=0$. Then, there exists an admissible change of coordinates $(\Theta_t)_{t\in[0,1]}$ from $\widehat\Ac$ to $\Ac_\infty$. Moreover, for every $\Gamma=(s_t,w_t,\xi_t)\in\Omega$ such that $\widehat\Ac(\Gamma)<\infty$, writing $\Theta(\Gamma)(t)=(X_t,W_t)$, it holds
\begin{equation}
    \label{eq:X-component_directional}\dot X_t=\dot s_t e \qquad\text{for a.e.~}t\in[0,1].
\end{equation}
\end{lemma}

\begin{proof}
Let $A:\R^{d-1}\to e^\perp\subset \R^d$ be a linear isomorphism that identifies $\R^{d-1}$ with $e^\perp$ through an orthonormal basis. For every $t\in[0,1]$, define $\Theta_t:\R^D\longrightarrow\R^D$ as
\begin{equation}\label{eq:expanded-rankoneinverse}
 \begin{aligned}
 \Theta_t(s,w,\xi):=\left(se+A\xi,\, w+\frac{\delta_\infty}{2}\omega(A\xi,e)s-t\omega(v,A\xi)\right)\in\R^d\times\R,
 \end{aligned}
\end{equation}
for every $s,w\in\R$ and $\xi\in\R^{d-1}$. For every $t\in[0,1]$, we can explicitly determine the inverse of $\Theta_t$ by observing that, given $(X,W)\in \R^d\times \R$, we have $\Theta_t^{-1}(X,W)=(s,w,\xi)$ with
\begin{equation}\label{eq:rankoneshearfinal}
 s:=\langle X,e\rangle, \qquad \xi:=A^{-1}(X-se),
 \qquad w:=W-\frac{\delta_\infty}{2}\omega(A\xi,e)s+t\omega(v,A\xi).
\end{equation}
In particular, $\Theta_t$ is a $C^1$ diffeomorphism, and both $(t,y)\mapsto\Theta_t(y)$ and $(t,z)\mapsto\Theta_t^{-1}(z)$ are smooth. To compute the Jacobian of $\Theta_t$, observe that the map $(s,\xi)\mapsto se+A\xi$ is orthogonal, the first $d$ coordinates in \eqref{eq:expanded-rankoneinverse} do not depend on $w$, and the derivative of the last component with respect to $w$ is equal to $1$. Consequently, we have
\[
 |\det D\Theta_t(y)|=1
 \qquad\forall\,t\in[0,1],\ y\in\R^D.
\]

We now explicitly compute $L_\infty=K_\infty^*$. Given $h\in\R^d$, write $h=\langle h,e\rangle e+h_\perp$, with $h_\perp\in e^\perp$. Decomposing the dual variable as $\eta=pe+\eta_\perp\in e\oplus e^\perp$, gives
\begin{equation}\label{eq:completion-rankone-conjugate}
 \begin{aligned}
 L_\infty(h)= \sup_{\substack{p\in\R\\ \eta_\perp\in e^\perp}} \left\{ p\langle h,e\rangle +\langle\eta_\perp,h_\perp\rangle-\psi(p)\right\}=
 \begin{cases}
 \psi^*(\langle h,e\rangle),& h_\perp=0,\\
 +\infty,& h_\perp\ne0.
 \end{cases}
 \end{aligned}
\end{equation}
Indeed, when $h_\perp=0$ the supremum is the definition of $\psi^*(\langle h,e\rangle)$, when instead $h_\perp\ne0$, one can fix $p$, take $\eta_\perp=R h_\perp$ and send $R\to+\infty$ to show that the supremum is infinite.

We proceed to prove the identity for the actions. Fix $\Gamma=(s_t,w_t,\xi_t)\in\Omega$, set $\gamma:=\Theta(\Gamma)$, and write $\gamma=(X_t,W_t)$. By the chain rule applied to the smooth maps $(t,y)\mapsto\Theta_t(y)$ and $(t,z)\mapsto\Theta_t^{-1}(z)$, the curve $\Gamma$ is absolutely continuous if and only if $\gamma$ is. If neither curve is absolutely continuous, both actions are $+\infty$. Assume therefore that $\Gamma$ is absolutely continuous. Differentiating the first component of \eqref{eq:expanded-rankoneinverse} gives
\[
 \dot X_t=\dot s_t e+A\dot\xi_t,
 \quad \text{with } A\dot\xi_t\in e^\perp,
 \qquad\text{for a.e.~}t\in[0,1].
\]
If $\dot\xi_t\ne0$ on a set $I\subset \R$ of positive measure, then $\Gamma$ is not admissible for $\widehat\Ac$, which means that $\widehat\Ac(\Gamma)=+\infty$ by definition. On the other hand, since $A$ is injective, the $e^\perp$-component $A\dot\xi_t$ of $\dot X_t$ is nonzero on $I$. Thus, \eqref{eq:completion-rankone-conjugate} gives $L_\infty(\dot X_t)=+\infty$ on $I$, and hence $\Ac_\infty(\gamma)=+\infty$ as well.

We are left with the case where $\dot\xi_t=0$ for a.e.~$t\in[0,1]$. Differentiating the second component of \eqref{eq:expanded-rankoneinverse} gives
\[
 \dot W_t=\dot w_t+\frac{\delta_\infty}{2}\omega(A\xi_t,e)\dot s_t -\omega(v,A\xi_t).
\]
Since $\dot\xi_t=0$ almost everywhere, we have $\dot X_t=\dot s_te$. Then, recalling that  $b=\omega(v,e)$,
\[
 -\omega(v,X_t)+\frac{\delta_\infty}{2}\omega(X_t,\dot X_t)=-bs_t-\omega(v,A\xi_t)+\frac{\delta_\infty}{2}\omega(A\xi_t,e)\dot s_t.
\]
Thus $\gamma$ satisfies \eqref{eq:completion-dynamics}, meaning that it is admissible for $\Ac_\infty$, if and only if $\dot w_t=-bs_t$ for a.e.~$t\in[0,1]$, which is the first identity of \eqref{eq:admissiblity}. Thus, if the latter condition fails, both curves are  not admissible for their respective actions, which are then $+\infty$.
Otherwise, \eqref{eq:completion-rankone-conjugate} yields
\begin{equation}\label{eq:rankoneproductfinal}
 \Ac_\infty(\Theta(\Gamma))
 =
 \int_0^1\psi^*(\dot s_t)\dd t
 =
 \widehat\Ac(\Gamma),
\end{equation}
with the equality holding also when the integral is $+\infty$.
Together with the preceding cases, this proves the identity for actions in Definition \ref{def:completion-coordinate-change}(iii), and hence $(\Theta_t)_{t\in[0,1]}$ is an admissible change of coordinates.

Finally, if $\widehat\Ac(\Gamma)<\infty$, then we know that $\dot\xi_t=0$ for almost every $t\in[0,1]$, so the formula for $\dot X_t$ proves \eqref{eq:X-component_directional}.
\end{proof}

\begin{lemma}\label{lem:quadraticcontradiction}
Let $B\in\R^{d\times d}$ be a symmetric nonnegative matrix such that $BJv\ne0$. Suppose that $\delta_\infty=0$ and that
\[
 K_\infty(\eta)=\frac12\langle B\eta,\eta\rangle, \qquad\forall\,\eta\in\R^d.
\]
Set $k:=\rank B \in \{1, \dots,d\}$ and $b:=\sqrt{\langle BJv,Jv\rangle}$. Let $\widehat\Ac$ be the action in \eqref{kol:actionhat} on $\Omega$, associated with the given $b$ and with $r:=d-k$, $m:=k-1$, $C:=\Id_{k-1}$ if $k>1$ and 
\[
    \psi:\R\to\R,\qquad \psi(p):=\frac{p^2}{2}.
\]
Then, $b>0$ and there exists an admissible change of coordinates $(\Theta_t)_{t\in[0,1]}$ from $\widehat\Ac$ to $\Ac_\infty$. Moreover, for any $\Gamma=(s_t,w_t,\xi_t,\zeta_t)\in\Omega$ with $\widehat\Ac(\Gamma)<\infty$, writing
$\Theta(\Gamma)(t)=(X_t,W_t)$, we have
\begin{equation}\label{eq:completion-quadratic-derivative}
 |\dot X_t| \le \|B\|^{1/2} \bigl(|\dot s_t|^2+|\dot\zeta_t|^2\bigr)^{1/2},\qquad\text{for a.e.~}t\in[0,1],
\end{equation}
where $\|B\|$ denotes the Euclidean operator norm.
\end{lemma}

\begin{remark}
When $k=1$, we have $m=0$, and the formulas should be interpreted by ignoring the $\zeta$-coordinate and the corresponding terms. Similarly, when $k=d$, we have $r=0$, and the formulas should be interpreted by ignoring the $\xi$-coordinate and the corresponding terms and constraints. This convention applies both to the statement and the proof of Lemma~\ref{lem:quadraticcontradiction}.
\end{remark}

\begin{proof}
Set $E:=\im B\subset\R^d$, so that $\dim E=k$, and let $P_E$ be the orthogonal projection on $E$. Denote by $B_E:E\to E$ the restriction of $B$ to $E$. Since $B$ is symmetric and nonnegative, $E^\perp=\ker B$ and $B_E$ is positive definite. Moreover, we have $B_EP_EJv= BJv\ne0$ and therefore $P_EJv\ne0$. Then, we can define $A_E:=B_E^{1/2}$ and $\beta:=A_EP_EJv$, so that
\[
 |\beta|^2 =\langle B_EP_EJv,P_EJv\rangle=\langle BJv,Jv\rangle=b^2.
\]
Since $A_E$ is positive definite, hence invertible, on $E$, we have $\beta\ne0$. The previous identity then shows that $b>0$ and, as  a consequence the action $\widehat\Ac$ is well defined. 

Choose now a linear isometry $O:\R^k\to E$ such that $Oe_1=\beta/b$, where $e_1$ is the first standard basis vector of $\R^k$, and let $O_\perp:\R^{d-k}\to E^\perp\subset\R^d$ be a linear isometry onto $E^\perp$. For every $t\in[0,1]$, define $\Theta_t:\R^D\longrightarrow\R^D$ as
\begin{equation}\label{eq:expanded-quadraticinverse}
 \Theta_t(s,w,\xi,\zeta):=\bigl(A_EO(s,\zeta)+O_\perp\xi,\, w-t\omega(v,O_\perp\xi) \bigr)\in\R^d\times\R,
\end{equation}
for every $s,w\in\R$, $\xi\in\R^{d-k}$ and $\zeta\in\R^{k-1}$. For each $t\in[0,1]$, we explicitly determine the inverse of $\Theta_t$, observing that, given $(X,W)\in\R^d\times\R$, we have $\Theta_t^{-1}(X,W)=(s,w,\xi,\zeta)$ with
\[
 (s,\zeta):=O^{-1}A_E^{-1}P_EX, \qquad \xi:=O_\perp^{-1}(X-P_EX), \qquad w:=W+t\omega(v,O_\perp\xi).
\]
From its definition, we see that $\Theta_t^{-1}$ is $C^1$ and thus $\Theta_t$ is a $C^1$ diffeomorphism. Additionally, both $(t,y)\mapsto\Theta_t(y)$ and $(t,z)\mapsto\Theta_t^{-1}(z)$ are smooth.

To compute the Jacobian of $\Theta_t$, observe that the linear map $(s,\zeta,\xi)\to O(s,\zeta)+O_\perp\xi$ is orthogonal, since $O$ and $O_\perp$ are isometries with orthogonal images. The first $d$ coordinates in \eqref{eq:expanded-quadraticinverse} are obtained by composing this map with the linear map $A_E\oplus \Id_{E^\perp}$, and they do not depend on $w$. The derivative of the last component with respect to $w$ is $1$, thus we have
\[
 |\det D\Theta_t(y)|=\det A_E=:a_E, \qquad\forall\,t\in[0,1],\ y\in\R^D.
\]
We now explicitly compute $L_\infty=K_\infty^*$. Let $h\in\R^d$ and write $h=h_E+h_\perp$, with $h_E\in E$ and $h_\perp\in E^\perp$. Decomposing the dual variable as $\eta=\eta_E+\eta_\perp\in\R^d$ gives
\begin{equation}\label{eq:expanded-quadraticconjugate}
 \begin{aligned}
 L_\infty(h)=\sup_{\substack{\eta_E\in E\\ \eta_\perp\in E^\perp}}\left\{\langle h_E,\eta_E\rangle+\langle h_\perp,\eta_\perp\rangle-\frac12\langle B_E\eta_E,\eta_E\rangle\right\}=
 \begin{cases}
 \displaystyle\frac12\langle B_E^{-1}h,h\rangle,&h\in E,\\[4pt]
 +\infty,&h\notin E.
 \end{cases}
 \end{aligned}
\end{equation}
Indeed, if $h\in E$, then $h_\perp=0$ and the maximum over $\eta_E$ is attained at $\eta_E=B_E^{-1}h$. Otherwise, if $h\notin E$, then $h_\perp\ne0$ and we can fix $\eta_E$, take $\eta_\perp=Rh_\perp$ and send $R\to+\infty$ to show that the supremum is infinite.

We proceed to prove the identity for the actions. Fix $\Gamma=(s_t,w_t,\xi_t,\zeta_t)\in\Omega$, and set $\gamma:=\Theta(\Gamma)$, with $\gamma(t)=(X_t,W_t)$. By the chain rule applied to the smooth maps $(t,y)\mapsto\Theta_t(y)$ and $(t,z)\mapsto\Theta_t^{-1}(z)$, the curve $\Gamma$ is absolutely continuous if and only if $\gamma$ is. If neither curve is absolutely continuous, both actions are $+\infty$. Assume therefore that $\Gamma$ is absolutely continuous. Differentiating the first component of \eqref{eq:expanded-quadraticinverse} gives
\begin{equation}
\label{eq:expression_X_der}
 \dot X_t = A_EO(\dot s_t,\dot\zeta_t)+O_\perp\dot\xi_t, \qquad O_\perp\dot\xi_t\in E^\perp,
\end{equation}
for almost every $t\in[0,1]$. If $\dot\xi_t\ne0$ on a set $I\subset[0,1]$ of positive measure, then $\widehat\Ac(\Gamma)=+\infty$ by definition. On the other hand, since $O_\perp$ is injective, the $E^\perp$-component $O_\perp\dot\xi_t$ of $\dot X_t$ is nonzero on $I$. Thus \eqref{eq:expanded-quadraticconjugate} gives $L_\infty(\dot X_t)=+\infty$ on $I$, and hence $\Ac_\infty(\gamma)=+\infty$ as well. Hence, we may assume $\dot\xi_t=0$ for a.e.~$t\in[0,1]$. Differentiating the second component of \eqref{eq:expanded-quadraticinverse} gives
\[
 \dot W_t=\dot w_t-\omega(v,O_\perp\xi_t).
\]
Moreover, by the definition of $\beta$ and the choice of $O$, we have
\[
 \begin{aligned}
 \omega(v,A_EO(s,\zeta))= \langle A_EP_EJv,O(s,\zeta)\rangle= \langle\beta,O(s,\zeta)\rangle = b\langle Oe_1,O(s,\zeta)\rangle = bs.
 \end{aligned}
\]
Consequently, it holds
\[
 -\omega(v,X_t)=-\omega(v,A_EO(s_t,\zeta_t)+O_\perp\xi_t)=-bs_t-\omega(v,O_\perp\xi_t).
\]
Since $\delta_\infty=0$, these identities show that $\gamma$ is admissible for $\Ac_\infty$, i.e., satisfies \eqref{eq:completion-dynamics}, if and only if $\dot w_t=-bs_t$ for almost every $t\in[0,1]$. If this condition fails, both curves are not admissible for their respective actions, and both actions are $+\infty$. Otherwise, combining \eqref{eq:expanded-quadraticconjugate},  \eqref{eq:expression_X_der}, the identity $A_EB_E^{-1}A_E=\Id_E$ and the fact that $O$ is an isometry, we obtain
\begin{equation*}
 \begin{aligned}
 \Ac_\infty(\Theta(\Gamma)) &= \frac12\int_0^1 \left\langle B_E^{-1}A_EO(\dot s_t,\dot\zeta_t),  A_EO(\dot s_t,\dot\zeta_t)\right\rangle\dd t= \frac12\int_0^1 \bigl(|\dot s_t|^2+|\dot\zeta_t|^2\bigr)\dd t = \widehat\Ac(\Gamma),
 \end{aligned}
\end{equation*}
having used that $\psi^*(q)=q^2/2$ and $C=\Id_{k-1}$, in the last identity. Note that the previous equality holds also when the integrals are $+\infty$. This finally completes the proof of the identity of the actions for every $\Gamma\in\Omega$, and hence $(\Theta_t)_{t\in[0,1]}$ is an admissible change of coordinates.

Finally, if $\Gamma=(s_t,w_t,\xi_t,\zeta_t)\in\Omega$ satisfies $\widehat\Ac(\Gamma)<\infty$, it is admissible, hence $\dot\xi_t=0$ for a.e.~$t\in[0,1]$. Therefore, \eqref{eq:expression_X_der} gives $\dot X_t=A_EO(\dot s_t,\dot\zeta_t)$ and, since $O$ is an isometry, we obtain
\[
 |\dot X_t| \le  \|A_E\|\,|O(\dot s_t,\dot\zeta_t)| = \|A_E\| \bigl(|\dot s_t|^2+|\dot\zeta_t|^2\bigr)^{1/2}
\]
for almost every $t\in[0,1]$. Since $A_E=B_E^{1/2}$ and $B$ vanishes on $E^\perp$, we have $\|A_E\|^2=\|B_E\|=\|B\|$.
This proves the last assertion.
\end{proof}

\subsection{Proof of Theorem~\ref{thm:main1}}

Using the admissible changes of coordinates obtained in Section~\ref{sec:admissiblechange}, the following proposition relates the construction of Section~\ref{kol:section} to the limit dynamical problem of Section~\ref{sec:action-tangent-transfer}.

\begin{proposition}\label{prop:completion-obstruction}
Assume that the hypotheses of either Lemma~\ref{lem:rankonecontradiction} or Lemma~\ref{lem:quadraticcontradiction} hold. Then there are compactly supported absolutely continuous probability measures $\nu_0,\nu_1\in\mathcal P(\R^D)$ such that the $\infty$-dynamical optimal transport problem \eqref{eq:completion-dynamical-problem} between the marginals $\nu_0,\nu_1$ has a unique minimizer $\Pi^*\in\mathcal P(\Omega)$, with
\[
 \int_\Omega \Ac_\infty\dd\Pi^*<\infty\qquad \text{and}\qquad  \|\dot X\|_{L^\infty(0,1)}\leq B \quad\text{for $\Pi^*$-a.e.~}\gamma=(X,W)\in\Omega,
\]
for some $B<\infty$.
Moreover, setting $\nu_t:=(e_t)_\#\Pi^*$ for $t\in[0,1]$, we have
\begin{equation}\label{eq:completion-entropy-violation}
 \Ent_M(\nu_{1/2})>\frac{\Ent_M(\nu_0)+\Ent_M(\nu_1)}{2},\qquad\text{for every }M>1.
\end{equation}
\end{proposition}

\begin{proof}
Consider the action $\widehat\Ac$ on $\Omega=C([0,1];\R^D)$ and the admissible change of coordinates $(\Theta_t)_{t\in[0,1]}$ from $\widehat\Ac$ to $\Ac_\infty$ given by either Lemma~\ref{lem:rankonecontradiction} or Lemma~\ref{lem:quadraticcontradiction}. By Proposition~\ref{kol:spectators}, there are compactly supported, absolutely continuous probability measures $\widehat\mu_0,\widehat\mu_1\in\mathcal P(\R^D)$ such that the dynamical optimal transport problem \eqref{kol:dynamical-problem-hat}, with marginals $\widehat\mu_0,\widehat\mu_1$, has a unique minimizer $\widehat\Pi^*\in\mathcal P(\Omega)$, with
\[
 \int_\Omega\widehat\Ac\dd\widehat\Pi^*<\infty.
\]
Moreover, there exists $L>0$ such that, for $\widehat\Pi^*$-almost every $\Gamma=(s_t,w_t,\xi_t,\zeta_t)\in \Omega$, we have
\begin{equation}\label{eq:completion-source-bounds}
    |\dot s_t|\le L \quad \text{ and } \quad\dot\xi_t=\dot\zeta_t=0, \qquad \text{for a.e.~}t\in [0,1].
\end{equation}
Furthermore, calling $\widehat\mu_t:= (e_t)_\# \widehat \Pi^*$ for $t\in [0,1]$, we have
\begin{equation}\label{eq:completion-source-entropy}
    \Ent_M(\widehat\mu_{1/2})>\frac{\Ent_M(\widehat\mu_0)+\Ent_M(\widehat\mu_1)}{2},\qquad\text{for every }M>1.
\end{equation}

Define $\Pi^*:=\Theta_\#\widehat\Pi^*$, and accordingly $\nu_0:=(e_0)_\# \Pi^* = (\Theta_0)_\#\widehat\mu_0$ and $\nu_1:= (e_1)_\# \Pi^* = (\Theta_1)_\#\widehat\mu_1$. By Lemma~\ref{lem:completion-coordinates}, $\Pi^*$ is the unique optimal plan for \eqref{eq:completion-dynamical-problem}, with marginals $\widehat\nu_0,\widehat\nu_1$, and 
\[
 \int_\Omega\Ac_\infty\dd\Pi^*
 =
 \int_\Omega\widehat\Ac\dd\widehat\Pi^*
 <\infty.
\]
Defining $\nu_t:=(e_t)_\#\Pi^*$, for every $t\in[0,1]$, Lemma~\ref{lem:completion-coordinates} also gives $\nu_t=(\Theta_t)_\#\widehat\mu_t$. Then, since $\widehat\mu_t$ is compactly supported and absolutely continuous and $\Theta_t$ is a $C^1$ diffeomorphism, the same holds for $\nu_t$. Moreover, calling $a>0$ the constant Jacobian of $(\Theta_t)_{t\in[0,1]}$, cf.~Definition~\ref{def:completion-coordinate-change}\textup{(i)}, Lemma~\ref{lem:completion-coordinates} and \eqref{eq:completion-source-entropy} yield
\[
 \begin{aligned}
 \Ent_M(\nu_{1/2})=
 a^{1/M}\Ent_M(\widehat\mu_{1/2})>
 \frac{a^{1/M}}{2}
 \bigl(\Ent_M(\widehat\mu_0)+\Ent_M(\widehat\mu_1)\bigr)=
 \frac{\Ent_M(\nu_0)+\Ent_M(\nu_1)}{2},
 \end{aligned}
\]
for every $M>1$. This proves \eqref{eq:completion-entropy-violation}.

We now prove the bound on $|\dot X_t|$. Since $\widehat\Ac$ is bounded below and $\int_\Omega\widehat\Ac\dd\widehat\Pi^*<\infty$, we have $\widehat\Ac(\Gamma)<\infty$ for $\widehat\Pi^*$-almost every $\Gamma\in\Omega$. For such a curve, let $\gamma:=\Theta(\Gamma)$ and write $\gamma=(X_t,W_t)$. Then, the last assertions of Lemmas~\ref{lem:rankonecontradiction} and~\ref{lem:quadraticcontradiction}, together with \eqref{eq:completion-source-bounds}, yield
\[
 \|\dot X\|_{L^\infty(0,1)} \le
 \begin{cases}
 L, &\text{in the case of Lemma~\ref{lem:rankonecontradiction}},\\[2pt]
 \|B\|^{1/2}L,  &\text{in the case of Lemma~\ref{lem:quadraticcontradiction}}.
 \end{cases}
\]
In the second case we used $\dot\zeta_t=0$ in the estimate of Lemma~\ref{lem:quadraticcontradiction}.
Since $\Pi^*=\Theta_\#\widehat\Pi^*$, we obtain the required bound for $\Pi^*$-almost every curve.
\end{proof}

\begin{proof}[Proof of Theorem~\ref{thm:main1}]
According to the notation used in this section, call $d=2n$, $D=d+1$ and take $K=\|\cdot\|_*^2/2$. Suppose by contradiction that the metric measure space $(\Hh^n,\di_{SF},\Haus^{D+1})$ satisfies the $\CD(0,N)$ condition for some $N\in(1,\infty)$.

By Proposition~\ref{prop:tangent}, there is a blow-up system $(p,v,(r_j),(\delta_j))$ for $K$, which converges to a limit $(K_\infty,\delta_\infty)$ satisfying one of the two alternatives in Proposition~\ref{prop:tangent}. We consider the $\infty$-dynamical optimal transport problem, as in Definition~\ref{def:associated-dynamical-problem}. In alternative \textup{(i)} of Proposition~\ref{prop:tangent}, the assumptions of Lemma~\ref{lem:quadraticcontradiction} hold; in alternative \textup{(ii)} of Proposition~\ref{prop:tangent}, those of Lemma~\ref{lem:rankonecontradiction} hold. Thus, Proposition~\ref{prop:completion-obstruction} provides compactly supported and absolutely continuous probability measures $\nu_0,\nu_1 \in \mathcal P (\R^D)$ for which this problem has a unique minimizer $\Pi^*\in\mathcal P(\Omega)$, satisfying 
\begin{equation}\label{eq:main-minimizer-bounds}
 \int_\Omega\Ac_\infty\dd\Pi^*<\infty, \qquad\|\dot X\|_{L^\infty(0,1)}\le B\quad\text{for }\Pi^*\text{-a.e.~}\gamma=(X,W)\in\Omega,
\end{equation}
for some $B<\infty$. Moreover, calling $\nu_t:=(e_t)_\#\Pi^*$, it holds
\begin{equation}\label{eq:contradiction}
 \Ent_M(\nu_{1/2})>\frac{\Ent_M(\nu_0)+\Ent_M(\nu_1)}{2},\qquad\text{for every }M>1.
\end{equation}

The conclusions of the previous paragraph also guarantee that the assumptions of Corollary~\ref{cor:action-unique-minimizer} are satisfied by the selected blow-up system and the selected marginals $\nu_0,\nu_1$. Then, for every $M>\max\{N,d+2\}$, Corollary~\ref{cor:action-unique-minimizer} gives 
\begin{equation}\label{eq:main-limit-entropy}
 \Ent_M(\nu_t) \le (1-t)\Ent_M(\nu_0)+t\Ent_M(\nu_1) \qquad\text{for every }t\in[0,1].
\end{equation}
Evaluating this at $t=\frac 12$, contradicts \eqref{eq:contradiction}. Hence $(\Hh^n,\di_{SF},\Haus^{D+1})$ cannot satisfy the $\CD(0,N)$ condition for any $N\in(1,\infty)$.
\end{proof}

\section{Failure of the CD condition in sub-Finsler Carnot groups}
\label{sec:central-quotients}

In this section, we prove Theorem~\ref{thm:main}, showing that a nonabelian sub-Finsler Carnot group, endowed with its Haar measure, cannot satisfy the $\CD(K,N)$ condition for any $K\in\R$ and $N\in(1,\infty)$. In Section~7.2 we show that the $\CD(0,N)$ condition passes to quotients by one-dimensional homogeneous central subgroups. We use this result to show that if a nonabelian sub-Finsler Carnot group satisfied the $\CD(0,N)$ condition, then a sub-Finsler $n$-Heisenberg group would do the same, contradicting Theorem~\ref{thm:main1}, proved in Section~\ref{sec:completion}.

\subsection{The quotient metric structure in exponential coordinates}

Let $(G,\di_{SF})$ be a sub-Finsler Carnot group of topological dimension $n+1$, with $n\ge1$, and let
\[
 \mathfrak g=V_1\oplus\cdots\oplus V_s
\]
be its stratified Lie algebra. We fix an element $Z\in\mathfrak g$ such that
\[
 0\ne Z\in V_j\cap\mathfrak z(\mathfrak g), \qquad \text{for some } j\in\{1,\ldots,s\},
\]
where $\mathfrak z(\mathfrak g)$ denotes the center of the Lie algebra,
and set
\[
 H:=\exp(\R Z),\qquad G':=G/H.
\]
Let $\pi:G\to G'$ be the quotient map, and denote by $\pi_*$ its differential at the identity. The subgroup $H$ is closed, invariant under the Carnot dilations and central by the Baker–Campbell–Hausdorff formula. In particular, $\R Z$ is a homogeneous ideal, and the quotient is a Carnot group with the induced stratification
\begin{equation}\label{eq:cq-quotient-stratification}
 \mathfrak g':=\mathfrak g/\R Z=V'_1\oplus\cdots\oplus V'_s, \qquad V'_i:=\pi_*V_i.
\end{equation}

Choose a basis $X_1,\ldots,X_n,Z$ of $\mathfrak g$ consisting of homogeneous vectors, and write $\overline X_i:=\pi_*X_i$. We use the exponential coordinates, which are well defined on Carnot groups,
\[
 (p,z)\longmapsto \exp_G\!\left(\sum_{i=1}^n p_iX_i+zZ\right), \qquad p\longmapsto \exp_{G'}\!\left(\sum_{i=1}^n p_i\overline X_i\right).
\]
Thus, we identify $G\cong\R^{n+1}$, $G'\cong\R^n$, and in these coordinates the quotient map is given by
\begin{equation}\label{eq:cq-projection}
 \pi:\R^{n+1}\longrightarrow\R^n,\qquad \pi(p,z)=p.
\end{equation}
Note that the basis vectors need not be ordered by degree: we place $Z$ last precisely to obtain \eqref{eq:cq-projection}. In the following, we distinguish the group operation, denoted by $\cdot$, from addition in exponential coordinates, denoted by $+$. Since $Z$ is in $\mathfrak z(\mathfrak g)$, the Baker--Campbell--Hausdorff formula gives
\[
 (p,z)\cdot(0,a)=(0,a)\cdot(p,z)=(p,z+a).
\]
Consequently, for every $a\in\R$, the translation $\tau_a(p,z):=(p,z+a)$ is an isometry, and
\begin{equation}\label{eq:cq-translation}
 \di_{SF}\bigl((p,z+a),(q,w+a)\bigr)=\di_{SF}\bigl((p,z),(q,w)\bigr).
\end{equation}
We remark that this identity does not imply that $G$ is a direct product of groups, or that $\di_{SF}$ is a product distance. 

The Lebesgue measure in exponential coordinates is a Haar measure on each of the two groups. We choose the normalizations $\Leb^{n+1}$ on $G$ and $\Leb^n$ on $G'$, so that
\begin{equation}\label{eq:cq-haar}
 \Leb^{n+1}=\Leb^n\otimes\Leb^1.
\end{equation}

The first part of the following lemma recalls the standard metric structure induced on the quotient. Its final assertion instead gives an important tool for the proof of the main theorem of this section.

\begin{lemma}\label{lem:cq-quotient}
Equip $G'$ with the sub-Finsler Carnot structure whose reference norm on $V'_1$ is
\begin{equation}\label{eq:cq-quotient-norm}
 \|v'\|' :=\min\{\|v\|:v\in V_1,\ \pi_*v=v'\}.
\end{equation}
Writing $\di'_{SF}$ for the corresponding distance, The projection $\pi:(G,\di_{SF})\to (G',\di'_{SF})$ is a submetry, and one has
\begin{equation}\label{eq:cq-quotient}
 \di'_{SF}(p,q)=\min_{a\in\R}\di_{SF}\bigl((p,0),(q,a)\bigr)=\di_{SF}\bigl(\pi^{-1}(p),\pi^{-1}(q)\bigr).
\end{equation}
Moreover, there is a Borel function $r:\R^n\times\R^n\to\R$, such that
\begin{equation}\label{eq:cq-shift}
 \di_{SF}\bigl((p,z),(q,z+r(p,q))\bigr)=\di'_{SF}(p,q) \qquad\text{for every }p,q\in\R^n,\ z\in\R.
\end{equation}
\end{lemma}

\begin{proof}
The identification of the sub-Finsler distance induced by \eqref{eq:cq-quotient-norm} with the quotient distance and the fact that $\pi$ is a submetry are proved in \cite[Prop.~7.1.9]{LD25}. The equalities in \eqref{eq:cq-quotient} are proved in \cite[Cor.~2.11]{LR16}. It remains to prove the last part of the statement. For every pair of points $p,q\in G'$, let
\[
 \mathcal M(p,q):=
 \{a\in\R:\di_{SF}((p,0),(q,a))=\di'_{SF}(p,q)\}.
\]
By \eqref{eq:cq-quotient} and properness of $G$, these sets are nonempty and compact. Similarly, these sets are locally uniformly bounded with respect their base points. Indeed, letting $K\subset G'$ be a compact set with diameter $D:=\operatorname{diam}_{\di'_{SF}}(K)$, then, if $p,q\in K$,
\[
    \di_{SF}((p,0),(q,a))=\di'_{SF}(p,q)\leq D,\qquad \forall\,a\in\mathcal M(p,q),
\]
meaning that $(q,a)$ is within $\di_{SF}$-distance $D$ from the set $K\times \{0\}\subset G$.

Define the function $r:\R^n\times\R^n\to\R$ as
\[
 r(p,q):=\min\mathcal M(p,q).
\]
We verify that $r$ is lower semicontinuous. Let $(p_k,q_k)\to(p,q) \in G'\times G'$ and choose a (not relabeled) subsequence along which $r(p_k,q_k)$ converges to $a:=\liminf r(p_k,q_k)\in\R\cup\{\pm\infty\}$. Note that this limit is finite by the local uniform boundedness of $\mathcal M(\cdot,\cdot)$. The continuity of $\di_{SF}$, $\di'_{SF}$ gives $a\in\mathcal M(p,q)$, therefore
\[
 r(p,q)\le a=\liminf_{k\to\infty}r(p_k,q_k).
\]
Thus $r$ is lower semicontinuous and thus Borel.  Its definition, together with \eqref{eq:cq-quotient} and \eqref{eq:cq-translation}, gives \eqref{eq:cq-shift}.
\end{proof}

\subsection{The quotient property of the CD condition}

To prove that the $\CD(0,N)$ condition passes to the quotient, we first establish a formula for the R\'enyi entropy of an absolutely continuous probability measure in terms of its disintegration with respect to $\pi$. To simplify the notation, for every $N> 1$, we will use the shorthands
\[
 S_N(\mu):=S_N(\mu\mid\Leb^{n+1}),\qquad
 S'_N(\nu):=S_N(\nu\mid\Leb^n).
\]
For every $q\in\R^n$, write $X_q:=\pi^{-1}(q)=\{q\}\times\R$ and
\begin{equation}\label{eq:defiota}
    \iota_q:\R\to X_q,\qquad \iota_q(z)=(q,z).
\end{equation}
For $\mu\in\mathcal P(G)= \mathcal P(\R^{n+1})$, let $\mu':=\pi_\#\mu\in\mathcal P(\R^n)$ and call $(\mu_q)_{q\in \R^n}\subset\mathcal P(G)$ the disintegration of $\mu$ with respect to $\pi$, so that 
\begin{equation}\label{eq:cq-disintegration-notation}
 \mu=\int_{\R^n}\mu_q\dd\mu'(q),\qquad \mu_q(X_q)=1 \quad\text{for $\mu'$-a.e.~}q\in\R^n.
\end{equation}
This disintegration is unique up to
a $\mu'$-null set. We denote the Lebesgue measure on $X_q$ by $\Leb_q^1:=(\iota_q)_\#\Leb^1$, so that $\Leb^{n+1}=\int_{\R^n}\Leb_q^1\dd\Leb^n(q)$.

\begin{lemma}\label{lem:cq-entropy}
Let $\mu\in \mathcal P(\R^{n+1})$ be absolutely continuous with respect to the Lebesgue measure $\Leb^{n+1}$ and call $\rho'$ the density of $\mu'$ with respect to $\Leb^n$, so that $\mu'=\rho'\Leb^n$.
Then, for every $N >1$, one has
\begin{equation}\label{eq:cq-entropy-fibres}
 S_N(\mu) =\int_{\{\rho'>0\}}\rho'(q)^{1-1/N}
        S_N(\mu_q\mid\Leb_q^1)\dd q =\int_{\{\rho'>0\}}\rho'(q)^{-1/N}
        S_N(\mu_q\mid\Leb_q^1)\dd\mu'(q).
\end{equation}
In addition, for $\mu'$-a.e.~$q\in\R^n$, there is a probability density $h_q:\R\to[0,\infty)$ such that $\mu_q=(\iota_q)_\#(h_q\Leb^1)$.
If, for $\mu'$-a.e.~$q\in\R^n$, the density $h_q$ is supported in an interval of length at most $L>0$, then
\begin{equation}\label{eq:cq-fibre-support}
 S_N(\mu)\ge L^{1/N}S'_N(\mu').
\end{equation}
If instead $h_q\le R^{-1}$ almost everywhere for $\mu'$-a.e.~$q\in\R^n$, for some $R>0$, then
\begin{equation}\label{eq:cq-fibre-density}
 S_N(\mu)\le R^{1/N}S'_N(\mu').
\end{equation}
If $\mu_q$ is a uniform probability on an interval of length $R$ for $\mu'$-a.e.~$q\in\R^n$, then the latter inequality is an equality.
\end{lemma}

\begin{proof}
Let $\rho$ be the density of $\mu$ with respect to $\Leb^{n+1}$, so that $\mu=\rho\Leb^{n+1}$. By Fubini's theorem,
\[
 \rho'(q)=\int_\R\rho(q,z)\dd z \qquad\text{for $\Leb^n$-a.e.~}q\in\R^n.
\]
For $\mu'$-a.e.~$q\in\R^n$, the density $\rho'(q)$ is finite and strictly positive: for these values, set
\[
 h_q(z):=\frac{\rho(q,z)}{\rho'(q)},\qquad\text{for $\Leb^1$-a.e.~}z\in\R.
\]
Since $\mu=\int_{\R^n}\mu_q\dd\mu'(q)$ and this disintegration is essentially unique, we deduce that $h_q$ is a probability density and that $\mu_q=(\iota_q)_\#(h_q\Leb^1)$ for $\mu'$-a.e.~$q\in\R^n$. By Tonelli's theorem we get
\begin{align*}
 S_N(\mu)=-\int_{\{\rho'>0\}}\int_\R\bigl(\rho'(q)h_q(z)\bigr)^{1-1/N}\dd z\dd q=\int_{\{\rho'>0\}}\rho'(q)^{1-1/N}\left(-\int_\R h_q(z)^{1-1/N}\dd z\right)\dd q.
\end{align*}
This is the first identity in \eqref{eq:cq-entropy-fibres}. The second one follows from $\mu'=\rho'\Leb^n$. 

Suppose that for $\mu'$-a.e.~$q\in\R^n$ the density $h_q$ is supported in an interval $I_q$ of length at most $L$. For such $q$, H\"older's inequality gives
\[
 \int_\R h_q^{1-1/N}\dd z\le \Leb^1(I_q)^{1/N}\left(\int_{I_q}h_q\dd z\right)^{1-1/N}\le L^{1/N}.
\]
Consequently $S_N(\mu_q\mid\Leb_q^1)\ge-L^{1/N}$ for $\mu'$-a.e.~$q\in\R^n$.
Substituting this inequality in \eqref{eq:cq-entropy-fibres}, we deduce \eqref{eq:cq-fibre-support}.
Suppose instead that for $\mu'$-a.e.~$q\in\R^n$ we have $h_q\le R^{-1}$ almost everywhere. Wherever $h_q>0$, we obtain $h_q^{1-1/N}=h_qh_q^{-1/N}\ge R^{1/N}h_q$. Integration gives $S_N(\mu_q\mid\Leb_q^1)\le-R^{1/N}$ for $\mu'$-a.e.~$q\in\R^n$, which proves \eqref{eq:cq-fibre-density}, again substituting the latter inequality in \eqref{eq:cq-entropy-fibres}. Finally, for the uniform density $h_q=R^{-1}\mathbbm 1_I$ on an interval $I$ of length $R$ we have $S_N(\mu_q\mid\Leb_q^1)=-R^{1/N}$. Then, the last assertion follows from \eqref{eq:cq-entropy-fibres}.
\end{proof}

 The next theorem shows that the $\CD$ condition is stable under central quotients. We recall that if $(G,\di_{SF})$ is a sub-Finsler Carnot group with stratified Lie algebra $\mathfrak g=V_1\oplus\cdots\oplus V_s$, and $0\ne Z\in V_j\cap\mathfrak z(\mathfrak g)$ for some $j\in\{1,\ldots,s\}$, then the quotient group $G'=G/\exp(\R Z)$ equipped with the
induced stratification and the distance $\di'_{SF}$ of Lemma~\ref{lem:cq-quotient} is a sub-Finsler Carnot group.

\begin{theorem}\label{thm:central-quotient}
Let $(G,\di_{SF})$ be a sub-Finsler Carnot group and let $(G',\di'_{SF})$ be a central quotient of $G$ by an element $0\ne Z\in V_j\cap\mathfrak z(\mathfrak g)$. Denote by $Q$ and $Q'$ the homogeneous dimensions of $G$ and $G'$, and by $\Haus^Q$ and $\Haus^{Q'}$ the corresponding Hausdorff measures on $(G,\di_{SF})$ and $(G',\di'_{SF})$, respectively. Then, for every $N>1$, we have
\begin{equation}\label{eq:cq-main}
 (G,\di_{SF},\Haus^Q)\text{ satisfies }\CD(0,N)\quad\Longrightarrow\quad (G',\di'_{SF},\Haus^{Q'})\text{ satisfies }\CD(0,N).
\end{equation}
In particular, the failure of the $\CD(0,N)$ condition on the quotient $(G',\di'_{SF},\Haus^{Q'})$ implies the failure of the $\CD(0,N)$ condition on $(G,\di_{SF},\Haus^Q)$, with the same parameter $N$.
\end{theorem}

\begin{proof}
Let $n$ be the topological dimension of $G'$, so that $G$ has topological dimension $n+1$. We use the exponential coordinates, introduced above, that allow to identify $G$ with $\R^{n+1}$ and $G'$ with $\R^n$, so that the quotient projection map $\pi$ has the form in \eqref{eq:cq-projection}. In these coordinates, the Hausdorff measures $\Haus^Q$ and $\Haus^{Q'}$ are multiples of the Lebesgue measures $\Leb^{n+1}$ and $\Leb^n$, respectively. In particular, \eqref{eq:cq-main} is equivalent to
\[
 (\R^{n+1},\di_{SF},\Leb^{n+1})\text{ satisfies }\CD(0,N) \quad\Longrightarrow\quad (\R^n,\di'_{SF},\Leb^n)\text{ satisfies }\CD(0,N).
\]

Assume that $(\R^{n+1},\di_{SF},\Leb^{n+1})$ satisfies the $\CD(0,N)$ condition. We consider compactly supported, absolutely continuous probability measures $\nu_0=\rho'_0\Leb^n,\nu_1=\rho'_1\Leb^n \in \mathcal P(\R^n)$. Fix a compact set $K\subset \R^n$ containing both $\supp(\nu_0)$ and $\supp(\nu_1)$, and put
\begin{equation}
 D:=\operatorname{diam}_{\di'_{SF}}(K),\qquad A:=\{x\in \R^{n+1}:\di_{SF}(x,K\times\{0\})\le D\},\qquad  \overline r:=\max_{(p,z)\in A}|z|.
\end{equation}
The properness of $(\R^{n+1},\di_{SF})$ guarantees that $A$ is compact, hence $\overline r<\infty$ and $K':=\pi(A)$ is compact as well. Let $r:\R^n\times\R^n\to\R$ be the Borel function of Lemma~\ref{lem:cq-quotient}. Then, by \eqref{eq:cq-shift}, 
\begin{equation}\label{eq:cq-r-bound}
 |r(p,q)|\le\overline r,\qquad\text{for every }p,q\in K.
\end{equation}

Choose any optimal coupling $\alpha\in\Opt(\nu_0,\nu_1)$ on $(\R^n,\di'_{SF})$. For any $R>0$, we introduce the probability measures on $\R^{n+1}$ defined by
\begin{align}
 \mu_0^R&:=\nu_0\otimes\frac1R\Leb^1|_{[0,R]},\label{eq:cq-mu0}\\
 \mu_1^R&:=\frac1R\int_{\R^n\times \R^n}\delta_q\otimes\Leb^1|_{[r(p,q),\,r(p,q)+R]}\dd\alpha(p,q).
       \label{eq:cq-mu1}
\end{align}
From the definition we immediately deduce that $\pi_\#\mu_0^R=\nu_0$ and $\pi_\#\mu_1^R=\nu_1$.
\medskip

\noindent We divide the argument into three claims.

\medskip
\noindent\textbf{Claim 1:}
The probability measures $\mu_0^R$ and $\mu_1^R$ are compactly supported and absolutely continuous with respect to $\Leb^{n+1}$, and
\begin{equation}\label{eq:cq-endpoint-entropies}
 S_{N'}(\mu_0^R)=R^{1/N'}S'_{N'}(\nu_0),\qquad S_{N'}(\mu_1^R)\le R^{1/N'}S'_{N'}(\nu_1), \qquad \text{for every $N'>1$}.
\end{equation}

\smallskip
\noindent \emph{Proof of Claim 1}.
The measure $\mu_0^R$ is compactly supported and
absolutely continuous by definition. To prove the same result for $\mu_1^R$, consider the disintegration of $\alpha$ with respect to its second marginal: 
\begin{equation}\label{eq:cq-coupling-disintegration}
 \alpha=\int_{\R^n}(\alpha_q\otimes\delta_q)\dd\nu_1(q), \qquad \alpha_q\in\mathcal P(\R^n).
\end{equation}
For $\nu_1$-a.e.~$q\in\R^n$, define
\begin{equation}\label{eq:cq-mixture-density}
 h_{1,q}^R(z):=\frac1R\int_{\R^n} \mathbbm 1_{[r(p,q),\,r(p,q)+R]}(z)\dd\alpha_q(p),\qquad\forall\,z\in\R.
\end{equation}
Then, by the definition \eqref{eq:cq-mu1} and Fubini's theorem, we find the disintegration
\[
 \mu_1^R=\int_{\R^n}\mu_{1,q}^R\dd\nu_1(q),\qquad \text{with }\mu_{1,q}^R=(\iota_q)_\#(h_{1,q}^R\Leb^1),
\]
where $\iota$ is defined in \eqref{eq:defiota}. For $\nu_1$-a.e.~$q\in\R^n$ we have $\int_\R h_{1,q}^R(z)\dd z=1$ and $0\le h_{1,q}^R\le R^{-1}$.
Moreover, \eqref{eq:cq-r-bound} guarantees that $h_{1,q}^R$ vanishes outside
$[-\overline r,R+\overline r]$. Consequently, we deduce
\[
\mu_1^R=\rho'_1(q)h_{1,q}^R(z)\Leb^{n+1},
 \qquad
 \supp(\mu_1^R)\subset K\times[-\overline r,R+\overline r].
\]
This proves that $\mu_1^R$ is absolutely continuous and has compact support. Lemma~\ref{lem:cq-entropy} now applies to both $\mu_0^R$ and $\mu_1^R$, and gives \eqref{eq:cq-endpoint-entropies}. \qed \medskip

Introduce the continuous map on path spaces:
\[
 \Pi:C([0,1],\R^{n+1})\longrightarrow C([0,1],\R^n),\qquad \Pi(\gamma):=\pi\circ\gamma,
\]

\medskip
\noindent\textbf{Claim 2:}
Given every optimal dynamical plan $\eta\in\mathcal P(\operatorname{Geo}(\R^{n+1},\di_{SF}))$ between $\mu_0^R$ and $\mu_1^R$, its projection $\Pi_\# \eta$ is an optimal dynamical plan between $\nu_0$ and $\nu_1$.
Moreover, if $(\mu_t^R)_{t\in[0,1]}$ is the Wasserstein geodesic induced by $\eta$, then
\begin{equation}\label{eq:cq-support}
 \supp(\mu_t^R)\subset K'\times[-\overline r,R+\overline r],
 \qquad\text{for every }t\in[0,1].
\end{equation}

\smallskip
\noindent \emph{Proof of Claim 2}.
 Let $\alpha\in\Opt(\nu_0,\nu_1)$. Consider the admissible coupling
\begin{equation}\label{eq:cq-lifted-plan}
 \overline\alpha_R:=\frac1R\int_{\R^n\times \R^n}\int_0^R
     \delta_{((p,z),\,(q,z+r(p,q)))}\dd z \dd\alpha(p,q)\in\mathcal P(\R^{n+1}\times\R^{n+1}).
\end{equation}
Its marginals are exactly $\mu_0^R$ and $\mu_1^R$. The definition of $r$ in Lemma~\ref{lem:cq-quotient} and optimality of $\alpha$ yield
\begin{align*}
 \int_{\R^{n+1}\times \R^{n+1}}\di_{SF}(x,y)^2\dd\overline\alpha_R(x,y)=\frac1R\int_{\R^n\times \R^n}\int_0^R\di'_{SF}(p,q)^2\dd z\dd\alpha(p,q)=W_{2}(\nu_0,\nu_1)^2.
\end{align*}
On the other hand, given any admissible coupling $\beta\in\Adm(\mu_0^R,\mu_1^R)$, its projection $(\pi\times\pi)_\#\beta$ is an admissible plan between $\nu_0$ and $\nu_1$. Using that $\pi$ is $1$-Lipschitz, we obtain
\begin{equation}
\label{eq:cq-cost-chain}
\begin{aligned}
 \int_{\R^{n+1}\times \R^{n+1}}\di_{SF}(x,y)^2\dd\beta(x,y) &\ge\int_{\R^{n+1}\times \R^{n+1}}\di'_{SF}(\pi(x),\pi(y))^2\dd\beta(x,y)\\
 &\ge W_{2}(\nu_0,\nu_1)^2 =\int_{\R^{n+1}\times \R^{n+1}}\di_{SF}(x,y)^2\dd\overline\alpha_R(x,y).
\end{aligned}
\end{equation}
Hence $\overline\alpha_R$ is optimal and
\[
 W_{2}(\mu_0^R,\mu_1^R)=W_{2}(\nu_0,\nu_1).
\]
If $\beta$ is any optimal coupling, both inequalities in \eqref{eq:cq-cost-chain} must be equalities. The second equality says that $(\pi\times\pi)_\#\beta$ is optimal, while the first guarantees that 
\begin{equation}\label{eq:cq-distance-rigidity}
 \di_{SF}(x,y)=\di'_{SF}(\pi(x),\pi(y)),\qquad\text{for $\beta$-a.e.~}(x,y)\in\R^{n+1}\times\R^{n+1}.
\end{equation}

Let $(x,y)\in\R^{n+1}\times\R^{n+1}$ satisfy \eqref{eq:cq-distance-rigidity} and let $\gamma\in\operatorname{Geo}(\R^{n+1},\di_{SF})$ be a geodesic connecting them. Call $\ell:=\di_{SF}(x,y)$. For
$0\le a\le b\le1$, the triangle inequality gives
\begin{align*}
 \ell&=\di'_{SF}\big(\pi(\gamma(0)),\pi(\gamma(1))\big)\\
 &\le\di'_{SF}\big(\pi(\gamma(0)),\pi(\gamma(a))\big) +\di'_{SF}\big(\pi(\gamma(a)),\pi(\gamma(b))\big) +\di'_{SF}\big(\pi(\gamma(b)),\pi(\gamma(1))\big)\\
 &\le a\ell+(b-a)\ell+(1-b)\ell=\ell.
\end{align*}
Thus, all inequalities must be equalities and in particular
\begin{equation}\label{eq:cq-geodesic-rigidity}
 \di'_{SF}\big(\pi(\gamma(a)),\pi(\gamma(b))\big)
   =(b-a)\ell=\di_{SF}(\gamma(a),\gamma(b)).
\end{equation}
This proves that $\pi\circ\gamma$ is a constant-speed minimizing geodesic in $(\R^{n},\di'_{SF})$, i.e.~$\pi\circ\gamma\in\operatorname{Geo}(\R^{n},\di'_{SF})$. 

Now, given every optimal dynamical plan $\eta\in\mathcal P(\operatorname{Geo}(\R^{n+1},\di_{SF}))$ between $\mu_0^R$ and $\mu_1^R$, consider the associated transport plan $\beta:=(e_0,e_1)_\# \eta \in \operatorname{Adm}(\mu_0^R,\mu_1^R)$. Since $\eta$ is optimal, $\beta$ is optimal as well, and thus satisfies \eqref{eq:cq-distance-rigidity}. Moreover, the result of the previous paragraph guarantees that the dynamical plan $\Pi_\# \eta$ is concentrated on $\operatorname{Geo}(\R^n,\di'_{SF})$ and $(e_0,e_1)_\# (\Pi_\# \eta) = (\pi\times\pi)_\#\beta$ is optimal. This implies that $\Pi_\# \eta$ is an optimal dynamical plan between $\nu_0$ and $\nu_1$, as claimed.

We proceed to prove the second part of the claim. Keeping in mind the first part of the proof, we know that $\eta$ is concentrated in a set of geodesics $\gamma\in \operatorname{Geo}(\R^{n+1},\di_{SF})$ starting from $K\times [0,R]$, ending in $K\times \R$ and such that $\di_{SF}(\gamma(0),\gamma(1))=\di'_{SF}\big(\pi(\gamma(0)),\pi(\gamma(1))\big)$. Consider any such geodesic and let $\gamma(0)=(p,z)$, with $p\in K$ and $z\in[0,R]$. We have $\ell(\gamma)=\di'_{SF}(p,\pi(\gamma(1)))\le D$. The translated curve $\widetilde\gamma:=\tau_{-z}\circ\gamma$ starts at $(p,0)$ and satisfies
\[
 \di_{SF}(\widetilde\gamma(t),(p,0))=t\ell\le D, \qquad \forall t\in[0,1],
\]
and therefore lies in $A$. Writing $\gamma(t)=(p_t,z_t)$, the definition of $A$ and $\overline r$ gives $p_t\in K'$ and $|z_t-z|\le\overline r$. Since this holds for $\eta$-a.e.~geodesic $\gamma$ and every $z\in[0,R]$, we deduce \eqref{eq:cq-support}. \qed

\medskip
\noindent\textbf{Claim 3:}
For every $R>0$ there is an optimal dynamical plan $\eta'_R \in\mathcal P(\operatorname{Geo}(\R^n,\di'_{SF}))$ between $\nu_0$ and $\nu_1$, such that every measure in the associated geodesic $(\nu_t^R)_{t\in[0,1]}:=\big((e_t)_\#\eta'_R\big)_{t\in[0,1]}$ is absolutely continuous and satisfies 
\begin{equation}\label{eq:cq-approximate-CD}
 S'_{N'}(\nu_t^R) \le\left(\frac{R}{R+2\overline r}\right)^{1/N'} \bigl[(1-t)S'_{N'}(\nu_0)+tS'_{N'}(\nu_1)\bigr], \qquad \forall\, t\in[0,1],\ N'\ge N.
\end{equation}

\smallskip
\noindent \emph{Proof of Claim 3}.
By Claim~1, we may apply the $\CD(0,N)$ condition on $(\R^{n+1},\di_{SF},\Leb^{n+1})$ to $\mu_0^R,\mu_1^R$. We find an optimal dynamical plan $\eta_R\in \mathcal P(\operatorname{Geo}(\R^{n+1},\di_{SF}))$ such that every measure in the associated geodesic $(\mu_t^R)_{t\in[0,1]}:=\big((e_t)_\#\eta_R\big)_{t\in[0,1]}$ is absolutely continuous and we have 
\begin{equation}\label{eq:CDineqsopra}
    \Ent_{N'}(\mu_t^R) \leq(1-t)\Ent_{N'}(\mu_0^R)+t\Ent_{N'}(\mu_1^R), \qquad \forall\, t\in[0,1],\ N'\ge N.
\end{equation}
 Setting $\eta'_R:=\Pi_\#\eta_R$, Claim~2 ensures that $\eta'_R$ is an optimal dynamic plan between $\nu_0$ and $\nu_1$. Every measure in the associated geodesic $(\nu_t^R)_{t\in[0,1]}:=\big((e_t)_\#\eta'_R\big)_{t\in[0,1]}$ is absolutely continuous with respect to $\Leb^n$ by Fubini's theorem. 

Disintegrating $\mu_t^R$ with respect to $\pi$, one can check that $\pi_\#\mu_t^R=\nu_t^R$. Moreover, by \eqref{eq:cq-support}, the conditional probabilities are supported in the interval $[-\overline r,R+\overline r]$, of length $R+2\overline r$. Combining Lemma~\ref{lem:cq-entropy}, inequality \eqref{eq:CDineqsopra} and Claim~1, we obtain
\begin{align*}
 (R+2\overline r)^{1/N'}S'_{N'}(\nu_t^R) &\le S_{N'}(\mu_t^R)\le(1-t)S_{N'}(\mu_0^R)+tS_{N'}(\mu_1^R)\\
 &\le R^{1/N'}\bigl[(1-t)S'_{N'}(\nu_0)+tS'_{N'}(\nu_1)\bigr].
\end{align*}
Dividing by $(R+2\overline r)^{1/N'}$ proves
\eqref{eq:cq-approximate-CD}. Note that the constant $\overline r$ depends only on the compact set $K$ containing the supports of $\nu_0,\nu_1$ not on $R$, $t$, or $N'$. \qed

\medskip
\noindent\textbf{Conclusion of the proof:} Observe that for every $R>0$ the optimal dynamical plan $\eta'_R$ obtained in Claim~3 is concentrated on the set $\Gamma_K:=\{\gamma\in\operatorname{Geo}(\R^n,\di'_{SF}):\gamma(0),\gamma(1)\in K\}$, which is compact by the Arzel\`a--Ascoli theorem. We can then choose a sequence $R_k\to\infty$ such that $\eta'_{R_k}\rightharpoonup\eta'$ in $\mathcal P(\Gamma_K) \subset \mathcal P (\operatorname{Geo}(\R^n,\di'_{SF}))$. The endpoint marginals of $\eta'$ are $(e_0)_\# \eta' =\nu_0$ and $(e_1)_\# \eta' =\nu_1$, moreover
\[
 \int\di'_{SF}(\gamma(0),\gamma(1))^2\dd\eta'(\gamma)= \lim_{k\to \infty}\int\di'_{SF}(\gamma(0),\gamma(1))^2\dd\eta_{R_k}'(\gamma) =W_{2}(\nu_0,\nu_1)^2.
\]
Hence $\eta'$ is an optimal dynamical plan between $\nu_0$ and $\nu_1$. Setting
$(\nu_t)_{t\in[0,1]}:=((e_t)_\#\eta')_{t\in[0,1]}$, we have
$\nu_t^{R_k}\rightharpoonup\nu_t$ for every $t\in[0,1]$. Moreover, \eqref{eq:cq-support} guarantees that all these marginals are supported in $K'$,
which has finite Lebesgue measure. Using the lower semicontinuity of the R\'enyi entropy in \cite[Lem.~1.1(i)]{sturm2006}, we can then pass \eqref{eq:cq-approximate-CD} to the limit and get
\begin{equation}\label{eq:cq-limit-CD}
 S'_{N'}(\nu_t) \le(1-t)S'_{N'}(\nu_0)+tS'_{N'}(\nu_1) \qquad\forall\,t\in[0,1],\ N'\ge N.
\end{equation}
 
It remains to check the absolute continuity of $\nu_t$, for every $t\in[0,1]$. Observe that, for any probability measure $\sigma=h\Leb^n+\sigma^{\mathrm{s}} = \sigma^{\mathrm{ac}}+\sigma^{\mathrm{s}}$ supported in $K'$, the dominated convergence theorem gives
\begin{equation}\label{eq:cq-ac-mass-limit}
 \lim_{N'\to\infty}S'_{N'}(\sigma)=-\int_{K'}h\dd\Leb^n=-\sigma^{\mathrm{ac}}(\R^n),
\end{equation}
because $h^{1-1/N'}\le1+h$ on $K'$. The endpoints $\nu_0,\nu_1$ are absolutely continuous probabilities, therefore letting $N'\to\infty$ in \eqref{eq:cq-limit-CD} we obtain
\[
 -\nu_t^{\mathrm{ac}}(\R^n)\le-(1-t)-t=-1,\qquad\forall\,t\in[0,1].
\]
Since $\nu_t$ has total mass one, its singular part must vanish. Thus $\nu_t\ll\Leb^n$ for every $t\in[0,1]$, and the proof is complete.
\end{proof}

\subsection{Proof of Theorem~\ref{thm:main}}

We conclude the proof of our main theorem, combining Theorem~\ref{thm:main1} and Theorem~\ref{thm:central-quotient}.

\begin{proof}[Proof of Theorem~\ref{thm:main}]
Let $(G,\di_{SF})$ be a nonabelian sub-Finsler Carnot group, denote by $\m$ its Haar measure and assume by contradiction that $(G,\di_{SF},\m)$ satisfies the $\CD(K,N)$ condition for some $K\in\R$ and $N\in(1,\infty)$. Letting $Q$ be the homogeneous dimension of $G$, the respective Hausdorff measure $\Haus^Q$ is a multiple of the Haar measure $\m$. From Remark~\ref{rmk:Homogeneity}, we deduce that $(G,\di_{SF},\Haus^Q)$ satisfies the $\CD(0,N)$ condition.

\medskip
\noindent\textbf{Step 1: Reduction to a two-step group.}
Let $\mathfrak g=V_1\oplus\cdots\oplus V_s$ be the stratified Lie algebra of $G$. Since $G$ is nonabelian, we have $s\ge2$ and $[V_1,V_1]=V_2\ne\{0\}$. Suppose that $s>2$ and choose $0\ne Z\in V_s$. By definition, we have $V_s\subset \mathfrak z(\mathfrak g)$, hence we can apply Theorem~\ref{thm:central-quotient} and deduce that $(G',\di'_{SF},\Haus^{Q'})$ satisfies the $\CD(0,N)$ condition, where $G':=G/\exp(\R Z)$, $\di'_{SF}$ is quotient sub-Finsler distance $\di'_{SF}$ of Lemma~\ref{lem:cq-quotient} and $Q'$ is the homogeneous dimension of $G'$.

Letting $\pi:G\to G/\exp(\R Z)$ be the quotient map and $\pi_*$ be its differential at the identity, the Lie algebra of $G'$ has the stratification
\[
 \mathfrak g/\R Z=\pi_*V_1\oplus\cdots\oplus\pi_*V_s.
\]
By definition, $\pi_*$ is injective on $V_i$ for every $i<s$, while $\dim\pi_*V_s=\dim V_s-1$. In particular, the quotient decreases the dimension of the last layer by one and leaves the dimensions of the other layers unchanged.

We can then repeat this procedure until we arrive at a sub-Finsler Carnot group $(G_1,\di^{(1)}_{SF})$ of step $2$, with homogeneous dimension $Q_1$. Applying Theorem~\ref{thm:central-quotient} at each step, we deduce that  $(G_1,\di^{(1)}_{SF},\Haus^{Q_1})$ satisfies the $\CD(0,N)$ condition. In the case where the original group $G$ has step $s=2$, we obtain the same conclusion simply by taking $G_1=G$.

\medskip
\noindent\textbf{Step 2: Reduction to a one-dimensional second layer.}
Let $(G_1,\di^{(1)}_{SF})$ be a sub-Finsler Carnot group of step $2$. Denoting by $\mathfrak g_1$ its Lie algebra, we have the stratification
\[
 \mathfrak g_1=W_1\oplus W_2, \qquad [W_1,W_1]=W_2\ne\{0\},\qquad [W_1,W_2]=\{0\}.
\]
Choose $0\ne Z\in W_2$ and a subspace $H\subset W_2$ such that $W_2=H\oplus\R Z$.

Let $Z_1,\ldots,Z_k$ be a basis of $H$. Since $H\subset W_2\subset\mathfrak z(\mathfrak g_1)$, we can quotient successively by the one-dimensional subgroups generated by the images of these vectors through the exponential map. At the end of this procedure, we obtain the Carnot group $G_2:=G_1/\exp(H)$, equipped with the sub-Finsler distance $\di_{SF}^{(2)}$ and having homogeneous dimension $Q_2$. Applying Theorem~\ref{thm:central-quotient} at each step, we deduce that $(G_2,\di_{SF}^{(2)},\Haus^{Q_2})$ satisfies the $\CD(0,N)$ condition. If $H=\{0\}$, we obtain the same conclusion simply by taking $G_2=G_1$. 

Denote by $\mathfrak g_2$ the Lie algebra of $G_2$. Let $\pi':G_1\to G_2$ be the quotient map and $\pi'_*:\mathfrak g_1\to\mathfrak g_2$ its differential at the identity. Set $W'_1:=\pi'_*W_1$ and $Z':=\pi'_*Z$. Since $\ker\pi'_*=H$ and $W_2=H\oplus\R Z$, then $Z'\ne0$ and $\pi'_*W_2=\R Z'$. Thus, the induced stratification of $\mathfrak g_2$ is
\[
 \mathfrak g_2=W'_1\oplus\R Z'.
\]
Moreover, since $\pi'_*$ is a Lie algebra homomorphism, we have
\[
 [W'_1,W'_1] =\pi'_*[W_1,W_1]  =\pi'_*W_2 =\R Z',  \qquad  [W'_1,\R Z']=\{0\}.
\]

\medskip
\noindent\textbf{Step 3: Quotient by the central directions of the first layer.}
Let $(G_2,\di^{(2)}_{SF})$ be a sub-Finsler Carnot group of step $2$, with stratified Lie algebra $\mathfrak g_2=W_1'\oplus\R Z'$, for a nonzero $Z'\in\mathfrak g_2$. For every $X,Y\in W'_1$, let $\beta(X,Y)\in\R$ be the unique scalar such that
\[
 [X,Y]_{\mathfrak g_2}=\beta(X,Y)Z'.
\]
This defines a bilinear alternating form $\beta:W'_1\times W'_1\to\R$, which is nonzero because $[W'_1,W'_1]=\R Z'\ne\{0\}$. Define $U\subset W'_1$ as
\[
 U:=\{X\in W'_1:\beta(X,Y)=0\text{ for every }Y\in W'_1\}.
\]
For every $X\in U$, $Y\in W'_1$ and $a\in\R$, we have $[X,Y+aZ']_{\mathfrak g_2}=\beta(X,Y)Z'=0$, therefore $U\subset\mathfrak z(\mathfrak g_2)$. Similarly to the previous step, we can choose a basis of $U$ and quotient successively by the one-dimensional subgroups generated by the images of these vectors through the exponential map. Applying Theorem~\ref{thm:central-quotient} at each step, we obtain the Carnot group
\[
 \overline G:=G_2/\exp(U),
\]
equipped with the quotient sub-Finsler distance $\overline\di_{SF}$ and having homogeneous dimension $\overline Q$, such that $(\overline G,\overline\di_{SF},\Haus^{\overline Q})$ satisfies the $\CD(0,N)$ condition. If $U=\{0\}$, we simply take $\overline G=G_2$.

We now describe the Lie algebra  $\overline{\mathfrak g}$ of $\overline G$. Let $\pi'':G_2\to\overline G$ be the quotient map and $\pi_*'':\mathfrak g_2\to\overline{\mathfrak g}$ its differential at the identity. Set $\overline V:=\pi_*''W'_1$ and $\overline Z:=\pi_*''Z'$. Since $\ker\pi_*''=U\subset W'_1$, we have $\overline Z\ne0$, and the induced stratification of $\overline{\mathfrak g}$ is
\[
 \overline{\mathfrak g}=\overline V\oplus\R \overline Z.
\]
Moreover, since $\pi_*''$ is a Lie algebra homomorphism,
\[
 [\overline V,\overline V] =\pi_*''[W'_1,W'_1] =\R \overline Z,  \qquad [\overline V,\R \overline Z]=\{0\}.
\]
For every $\xi,\eta\in \overline V$, let $\overline\beta(\xi,\eta)\in\R$ be the unique scalar such that
\[
 [\xi,\eta]_{\overline{\mathfrak g}} =\overline\beta(\xi,\eta)\overline Z.
\]
As before, this defines a bilinear alternating form $\overline\beta:\overline V\times \overline V\to\R$, which is nonzero because $[\overline V,\overline V]=\R \overline Z\ne\{0\}$. Moreover, for every $X,Y\in W'_1$, we have
\[
 \overline\beta(\pi_*''X,\pi_*''Y)\overline Z=[\pi_*''X,\pi_*''Y]_{\overline{\mathfrak g}}=\pi_*''([X,Y]_{\mathfrak g_2})=\beta(X,Y)\overline Z,
\]
and thus $\overline\beta(\pi_*''X,\pi_*''Y)=\beta(X,Y)$. Now, consider an element $\xi\in \overline V$ such that $\overline\beta(\xi,\eta)=0$, for every $\eta\in \overline V$. Choose $X\in W'_1$ such that $\pi_*''X=\xi$ and observe that for every $Y\in W'_1$ the previous identity gives
\[
 \beta(X,Y) =\overline\beta(\xi,\pi_*''Y) =0.
\]
Thus, we deduce that $X\in U=\ker\pi_*''$ and therefore $\xi=0$, proving that $\overline\beta$ is nondegenerate.

\medskip
\noindent\textbf{Step 4: Identification with a sub-Finsler Heisenberg group.} 
Let $(\overline G,\overline\di_{SF})$ be a sub-Finsler Carnot group with stratified Lie algebra $\overline {\mathfrak g}=\overline V\oplus\R \overline Z$, for a $0\neq\overline Z\in\overline{\mathfrak g}$, such that  
\[
    [\xi,\eta] = \overline \beta(\xi,\eta)\overline Z,\qquad\forall\,\xi,\eta\in\overline V,
\]
where $\overline\beta:\overline V\times\overline V\to\R$ is a nondegenerate alternating bilinear form. Then, $(\overline V,\overline{\beta})$ is a symplectic vector space. We then deduce that $\dim \overline V=2n$ for some integer $n\ge1$ and we can choose a symplectic basis $e_1,\ldots,e_n,f_1,\ldots,f_n$ of $(\overline V,\overline{\beta})$, i.e.~such that
\[
 \overline\beta(e_i,e_j)=\overline\beta(f_i,f_j)=0, \quad \overline\beta(e_i,f_j)=\delta_{ij}, \qquad \text{for }i,j= 1,\dots, n.
\]
Let $u_1,\ldots,u_n,v_1,\ldots,v_n$ be a symplectic basis of $(\R^{2n},\omega)$, where $\omega$ is the form in \eqref{eq:omegadef}. Define the linear isomorphism $A:\R^{2n}\to \overline V$ by imposing that
\[
 Au_i=e_i,\quad Av_i=f_i,\qquad \text{for } i= 1,\dots, n.
\]
By construction, for every $x,y\in\R^{2n}$, we have $\overline\beta(Ax,Ay)=\omega(x,y)$. We can then define the map $\Phi:\Hh^n\to\overline G$ as
\[
 \Phi(x,z):=\exp_{\overline G}(Ax+z\overline Z).
\]
Since $A$ is invertible and the exponential map of a Carnot group is a global diffeomorphism, $\Phi$ is a diffeomorphism. Moreover, applying the Baker--Campbell--Hausdorff formula we get
\[
 \begin{aligned}
 \Phi(x,z)\Phi(y,w)
 &= \exp_{\overline G}\!\left(A(x+y)+\left(z+w+\tfrac12\overline\beta(Ax,Ay)\right)\overline Z \right)\\
 &=\Phi\!\left(x+y,z+w+\tfrac12\omega(x,y)\right).
 \end{aligned}
\]
This identity proves that $\Phi$ is a group isomorphism. 

Finally, letting $\|\cdot\|$ be the norm on $\overline V$ inducing the sub-Finsler distance $\overline\di_{SF}$, set $\|\cdot\|^\circ$ to be the norm on $\R^{2n}$ defined as
\[
 \|v\|^\circ:=\|Av\|, \qquad \forall\,v\in\R^{2 n}.
\]
Equip $\Hh^n$ with the sub-Finsler distance $\di_{SF}^\circ$ induced by the norm $\|\cdot\|^\circ$. The differential of the group isomorphism $\Phi$ at the identity restricts to $A$ on the first layer, so its restriction is an isometry between $(\R^{2n},\|\cdot\|^\circ)$ and $(\overline V,\|\cdot\|)$. As a consequence $\Phi:(\Hh^n,\di_{SF}^\circ)\to(\overline G,\overline\di_{SF})$ is an isometry. In particular, we deduce that $\overline Q=2n+2$ and $(\Hh^n,\di_{FS}^\circ,\Haus_{\di_{SF}^\circ}^{2n+2})$ satisfies the $\CD(0,N)$ condition. This gives the desired contradiction to Theorem~\ref{thm:main1}.
\end{proof}

\bibliographystyle{alpha}
\bibliography{biblio}

\end{document}